\documentclass[11pt]{article}
\usepackage{bbm}
\usepackage{mathrsfs}
\usepackage{amsfonts}
\usepackage{amssymb}
\usepackage{amssymb,amsmath,amsthm, amsfonts}
\usepackage{indentfirst}
\usepackage{titlesec}
\usepackage{geometry}
\usepackage{cite}
\usepackage{verbatim}

\makeatletter
\@addtoreset{equation}{section}
\newtheorem{theorem}{Theorem}[section]

\newtheorem{lemma}[theorem]{Lemma}
\newtheorem{remark}[theorem]{Remark}
\newtheorem{definition}[theorem]{Definition}
\newtheorem{example}[theorem]{Example}

\makeatother

\titleformat*{\section}{\large\bfseries}
\titleformat*{\subsection}{\normalsize\bfseries}
\def\sqr#1#2{{\vcenter{\vbox{\hrule height.#2pt
              \hbox{\vrule width.#2pt height#1pt \kern#1pt \vrule width.#2pt}
              \hrule height.#2pt}}}}
\def\3n{\negthinspace \negthinspace \negthinspace }
\def\2n{\negthinspace \negthinspace }
\def\1n{\negthinspace }

\def\={\buildrel \triangle \over =}

\def\max{\mathop{\rm max}}

\def\sup{\mathop{\rm sup}}
\def\inf{\mathop{\rm inf}}

\def\({\Big (}
\def\){\Big )}
\def\[{\Big[}
\def\]{\Big]}
\def\be{\begin{equation}}

\def\ee{\end{equation}}

\def\square#1{\vbox{\hrule\hbox{\vrule height#1%
     \kern#1\vrule}\hrule}}
\def\rectangle#1#2{\vbox{\hrule\hbox{\vrule height#1%
     \kern#2\vrule}\hrule}}

\font\tenbb=msbm10 \font\sevenbb=msbm7 \font\fivebb=msbm5

\newfam\bbfam
\scriptscriptfont\bbfam=\fivebb \textfont\bbfam=\tenbb
\scriptfont\bbfam=\sevenbb

\begin{document}

\title{Maximum principle for  mean-field
forward-backward stochastic systems with jumps under model uncertainty}
 \author{Juan Li$^{1,2,\ast}$,\,\, Yanwei Li$^{3,\dagger}$,\,\,Wei Peng$^{1,\dagger}$ \\
{$^1$\small  Shandong Province Key Laboratory of Financial Risk, School of Mathematics and Statistics,}\\
	{\small Shandong University, Weihai, Weihai 264209, P. R. China.}\\
	{$^2$\small  Research Center for Mathematics and Interdisciplinary Sciences, Shandong University,}\\
	{\small Qingdao 266237, P. R. China.}\\
{$^3$\small School of Mathematical Sciences, Peking University,}
	{\small Beijing 100871, P. R. China.}\\	
 {\small{\it E-mails: juanli@sdu.edu.cn, liyanwei@math.pku.edu.cn, wei.peng@mail.sdu.edu.cn.}}
 \date{December 4, 2026}}
\renewcommand{\thefootnote}{\fnsymbol{footnote}}
\footnotetext[1]{Juan Li is supported by the Key R and D Program of Shandong Province, P.R.China [No. 2026CXPT234], and supported by the NSF of P.R.China [Nos. W2511002, 12031009], the NSF of Shandong province [No.ZR2023ZD35].
}
\footnotetext[2]{Corresponding authors.}
\maketitle
\noindent\textbf{Abstract.} In this paper we investigate mean-field optimal control problems  under model uncertainty, where the controlled system is described by  mean-field forward-backward stochastic differential equations (FBSDEs) with jumps,  whose coefficients depend not only on the control, and the controlled state process, but also on the  joint law of the controlled state process and the control process.
Due to the presence of model uncertainties in both the state equation and the cost functional, we derive a stochastic maximum principle by employing a weak convergence method.
Then,  we show that our optimality condition is not
only necessary but under usual convexity
assumptions,  also sufficient. Finally, as an application, we study a linear quadratic mean-field robust control problem with jumps.

\vskip 0.5cm



\vskip 1cm
\section{Introduction.}
The stochastic maximum principle (SMP, in short)  is one of the primary methods for addressing stochastic optimal control problems. Its main idea consists in providing a necessary condition that characterizes the optimal control.
The earliest contributions to SMP were made by Kushner \cite{Kushner1972} and Bismut \cite{Bismut1973}.
It is worth noting that Pardoux and Peng \cite{pp1990} were the first to introduce the nonlinear backward stochastic differential equation (BSDE for short), which provides a powerful tool for the research
of the stochastic control problem. For example, El Karoui, Peng, and Quenez \cite{EPQ1997} employed BSDEs to characterize the stochastic recursive optimal control problem. On the other hand, in his seminal paper \cite{Peng1990}, Peng established the global maximum principle for stochastic optimal control problems by using second-order Taylor expansion and second-order duality technique, opening up new directions for the development of stochastic optimal control theory.

Recently, the theory of BSDEs with jumps has attracted significant attention and experienced a remarkable development thanks to extensive applications of jump processes in different research fields such as financial mathematics and actuarial science.
Barles, Buckdahn and Pardoux \cite{BBP97} were the first to study BSDEs with jumps and their associated PDEs. They proved the solution of this class of BSDEs provides a viscosity solution of a system of parabolic
integral-partial differential equations. Li and Peng \cite{LP09} investigated a class of optimal control problems with jumps by employing the theory of BSDEs with jumps.
For more details, we refer the interested readers  to \cite{W99, LW2014, LW2015}, and the references therein.

Mean-field SDEs in form of McKean-Vlasov equations have attracted significant scholarly attention and research interest due to their extensive applications in research fields such as physics and finance.  Recently, in
their seminal paper  \cite{LL07}, Lasry and Lions  introduced mean-field games, which have given new impulses to this research topic and opened new directions for applications. Notably, Buckdahn, Li et al. \cite{BDLP2009, BLP2009}  introduced the theory of mean-field backward SDEs. Their work has significantly advanced the study and development of mean-field type stochastic control problems.
For example, Li \cite{L2012}  was the first to study the stochastic maximum principle for  mean-field SDEs and gave the necessary and the sufficient conditions for the optimal control, when the control state space is convex.
Subsequently, a more general SMP of mean-field type was given by Buckdahn, Li and Ma \cite{BLM1}.
For more research works on this topic, the reader is referred, among others, to \cite{BLM2,BJR2019, BLLX25}.
On the other hand, the theory of mean-field FBSDEs with jumps has developed very dynamically in the recent years because of its various applications. For instance,  Hao and Li \cite{HL2016} studied mean-field SDEs with jumps. They
showed that the unique solution $(X^{t,\xi},X^{t,x,\mathbb{P}_\xi})$ of the split mean-field SDE with jumps satisfies the flow property, and using a new approach the authors succeeded in proving the existence and
the uniqueness of classical solutions for the related nonlocal linear integral-PDEs. Li \cite{L2018} studied  a mean-field BSDE driven
by a Brownian motion and an independent Poisson random measure by using the splitting method. Hao and Meng \cite{HM2020} proved a global maximum principle of optimal control problem for a class of
general mean-field forward-backward stochastic systems with jumps.

Recently, inspired by  problems with  uncertainty in financial modeling,  Hu and Wang \cite{HW2020} studied the following forward-backward control system:
\begin{equation}
\left\{
\begin{aligned}
dx_\theta(t)&= b_\theta(t,x_\theta(t),u_t)dt+\sigma_\theta(t,x_\theta(t),u_t)dW_t,~ t\in[0,T],\\
           dy_\theta(t)&=-f_\theta(t,x_\theta(t),y_\theta(t),z_\theta(t),u_t)dt+z_\theta(t)dW_t,~ t\in[0,T],\\
           x_\theta(0)&=x_{0},\ y_\theta(T)=\varphi_\theta(x_\theta(T)),
\end{aligned}
\right.
\end{equation}
where the coefficients of the controlled FBSDEs depend on the market uncertainty
parameter $\theta.$ By assuming that $\mathcal{Q}$ is the set of all possible probability distributions of $\theta,$ the authors defined the  robust cost functional as follows:
$$
J(u(\cdot))=\sup\limits_{\mathbb{Q}\in\mathcal{Q}}\displaystyle\int_{\Theta} y_\theta(0) \mathbb{Q}(d\theta).
$$
With the help of linearization techniques and the weak convergence methods,
they derived the corresponding local form of the SMP. Subsequently, the problem of model uncertainty under similar settings has been further investigated and developed. For example,  He, Luo and  Wang \cite{HLW2023} studied
optimal control problem of mean-field type under model uncertainty, where the controlled system is described by  mean-field SDEs,  whose coefficients depend not only on the control, and the controlled state process, but also on the   expectation of functions of  the controlled state process. Hao, Wen and  Zhang \cite{HWZ2025} studied
robust  optimal  control  problems  associated  with  quadratic BSDEs.

Inspired by above works, in this paper we focus on the maximum principle for mean-field control problems with jumps under a similar setup. More precisely, we consider the following forward-backward control system:
\begin{equation}\label{1.2}
\left\{
\begin{aligned}
dx_\theta(t)&=b_\theta(t,x_\theta(t),u_t,\mathbb{P}_{(x_\theta(t),u_t)})dt+\sigma_\theta(t,x_\theta(t),u_t,\mathbb{P}_{(x_\theta(t),u_t)})dW_t\\
&\qquad+\displaystyle\int_{E_0}\gamma_\theta(t,x_\theta(t_-),u_t,\mathbb{P}_{(x_\theta(t),u_t)},e)
{N_\lambda}(dt,de),~t\in[0,T],\\
dy_\theta(t)&= -f_\theta(t,\Delta_\theta(t))dt+z_\theta(t)dW_t+\displaystyle\int_{E_0} \zeta_\theta(t,e){N_\lambda}(dt,de),~t\in[0,T],\\
x_\theta(0)&= x_{0},\ y_\theta(T)=\varphi_\theta(x_\theta(T),\mathbb{P}_{x_\theta(T)}),
\end{aligned}
\right.
\end{equation}
where $\Delta_\theta(t):=({x}_\theta(t),{y}_\theta(t),{z}_\theta(t),
\int_{E_0}\zeta_\theta(t,e)r(e)\lambda(de),{u}_t,
\mathbb{P}_{(x_\theta(t),y_\theta(t),u_t)})$ and
$b_\theta,$ $\sigma_\theta,$ $\gamma_\theta,$ $f_\theta,~\varphi_\theta$
are given functions.
 Here $\theta\in \Theta$ is used to represent different market conditions, and $u$ runs  the set of admissible controls $\mathcal{U}[0,T].$  The robust cost functional is defined by
\begin{equation}
\begin{aligned}
J(u(\cdot)):=\sup\limits_{\mathbb{Q}\in\mathcal{Q}}\displaystyle\int_{\Theta}\mathbb{E}\Big[\displaystyle\int_0^Tg_\theta(t,\Delta_\theta(t))dt+h_\theta(x_\theta(T),\mathbb{P}_{x_\theta(T)})+\phi_\theta(y_\theta(0))\Big]\mathbb{Q}(d\theta),
\end{aligned}
\end{equation}
provided that the integrals and expectations exist, where $g_\theta,~h_\theta,~\phi_\theta$  are given functions. Our  objective is to minimize $J(u)$ over $\mathcal{U}[0,T]$.

In order to ensure that the cost functional is well-posed, we establish under some suitable assumptions  the continuity with respect to $\theta$ of the controlled state processes and  the integrand in the cost functional (see Lemmas \ref{leB.1}-\ref{leB.2}).
Then, note that the robust cost is the upper limit of a series of probability laws. This implies that the classical convex variational method cannot be directly applied to this problem. In order to overcome this difficulty, we establish the convergence results for variational SDEs and BSDEs  uniformly with
respect to $\theta$ (see Lemmas \ref{le3.2}-\ref{le3.3}). It is noteworthy that the introduction of jump and mean-field terms significantly increases the computational complexity. These results are subsequently employed to obtain  the variational
inequality with a common reference probability for any admissible control through the application of the weak convergence method and the minimax theorem (see Theorem \ref{th3.1}). Then,  by using
the duality technique and Fubini theorem, we obtain a Pontryagin stochastic maximum principle (see Theorem \ref{th3.2}). Next, under the assumption of convexity of the Hamiltonian we show that our optimality condition is not only necessary but also sufficient (see Theorem \ref{th3.3}). Finally,  we apply the maximum principle to solve a linear quadratic mean-field robust control problem with jumps.

The paper is organized as follows. In Section 2, we recall some notations and spaces. In Section 3, we formulate the   mean-field optimal control problems with jumps under model uncertainty  and state the stochastic maximum principle. Section 4 is devoted to the study of a linear quadratic mean-field robust control problem with jumps.
\section{Preliminaries.}
Let $\mathcal{P}(\mathbb{R}^d)$ be the set of probability measures on $(\mathbb{R}^d,\mathcal{B}(\mathbb{R}^d))$ and $\mathcal{P}_2(\mathbb{R}^d):=\{\mu\in\mathcal{P}(\mathbb{R}^d)\mid \int_{\mathbb{R}^d}{|x|}^{2}\mu(dx)<+\infty\}$. Moreover, we endow
the space $\mathcal{P}_2(\mathbb{R}^d)$ with the 2-Wasserstein metric: for any $\mu,\ \nu\in\mathcal{P}_2(\mathbb{R}^d),$
\begin{equation}
\begin{split}
\noindent
W_2(\mu,\nu):= \inf\bigg\{ \Big(\int_{\mathbb{R}^d\times\mathbb{R}^d}|x-y|^2\rho(dxdy)\Big)^{\frac{1}{2}},\ \rho\in\mathcal{P}_2(\mathbb{R}^{2d}),\\\mbox{such that},\ \rho(\cdot\times\mathbb{R}^d)=\mu,\ \rho(\mathbb{R}^d\times\cdot)=\nu\bigg\}.
\end{split}
\end{equation}

We now introduce the concept of differentiability of functions defined on $\mathcal{P}_2(\mathbb{R}^d)$ with respect to probability measures. Here, we adopt for our approach that introduced by Lions \cite{Lions2013} in his lectures at $Coll\grave{e}ge\ de\ France$ in Paris and revised in the notes by Cardaliaguet \cite{P}.
Let $(\Omega,\mathcal{F},\mathbb{P})$ be a complete probability space, which we suppose to be rich enough, i.e., for every $\nu\in \mathcal{P}_2(\mathbb{R}^d)$, there exists a random variable
$\xi\in L^2(\Omega,\mathcal{F},\mathbb{P};\mathbb{R}^d)\ (L^2(\mathcal{F};\mathbb{R}^d)$ for short) such that $\mathbb{P}_\xi=\nu.$ Following the approach introduced by Cardaliaguet \cite{P}, we call the function $f:\mathcal{P}_2(\mathbb{R}^d)\rightarrow\mathbb{R}$ differentiable in $\mu \in \mathcal{P}_2(\mathbb{R}^d)$, if for the lifted function $\widetilde{f}(\xi):=f(\mathbb{P}_{\xi}),\ \xi\in L^{2}(\mathcal{F};\mathbb{R}^{d}),$ there exists a $\xi_0\in L^{2}(\mathcal{F};\mathbb{R}^{d})$ with $\mathbb{P}_{\xi_0}=\mu,$ such that $\widetilde{f}:L^2(\mathcal{F};\mathbb{R}^d)\rightarrow\mathbb{R}$ is Fr\'echet differentiable in $\xi_0.$  In other words, there exists a continuous linear functional $D\widetilde{f}(\xi_0):L^{2}(\mathcal{F};\mathbb{R}^{d})\rightarrow \mathbb{R}$ (i.e., $D\widetilde{f}(\xi_0)\in L(L^{2}(\mathcal{F};\mathbb{R}^d);\mathbb{R})$) such that
\begin{equation}
\begin{split}
\widetilde{f}(\xi_0+\eta)-\widetilde{f}(\xi_0)=D\widetilde{f}(\xi_0)(\eta)+o(|\eta|_{L^2}),
\end{split}
\end{equation}
for $\eta\in L^2(\mathcal{F},\mathbb{R}^d)$ with $|\eta|_{L^2}\rightarrow0$. From Riesz representation theorem, there exists a unique $\theta\in L^2(\mathcal{F},\mathbb{R}^d)$ such that $D\widetilde{f}(\xi_0)(\eta)=\mathbb{E}[\theta\cdot\eta],\ \eta\in L^2(\mathcal{F},\mathbb{R}^d).$ From Cardaliaguet \cite{P}  there exists a Borel measurable function $ h:\mathbb{R}^{d}\rightarrow \mathbb{R}^d$ depending only the law of $\xi_0,$  but not the random variable $\xi_0$ itself, such that $\theta=h(\xi_0),\ \mathbb{P}$-a.s. Hence, (2.2) can be rewritten as
\begin{equation}
\begin{split}
f(\mathbb{P}_{\xi_0+\eta})-f(\mathbb{P}_{\xi_0})=\mathbb{E}[h(\xi_0)\cdot\eta]+o(|\eta|_{L^2}).
\end{split}
\end{equation}
Then, we define $\partial_\mu f(\mathbb{P}_{\xi_0},y):=h(y),\ y\in\mathbb{R}^d$, to be the derivative of $f:\mathcal{P}_2(\mathbb{R}^d)\rightarrow\mathbb{R}$ at $\mathbb{P}_{\xi_0}.$ Observe that the function $\partial_\mu f(\mathbb{P}_{\xi_0},y):=h(y),\ y\in\mathbb{R}^d$, is only $\mathbb{P}_{\xi_0}(dy)$-a.e. uniquely determined.

Using the above definition, we define the differentiability of a
function $f:\mathcal{P}_2(\mathbb{R}^d)\rightarrow\mathbb{R}$ over $\mathcal{P}_2(\mathbb{R}^d)$ by assuming that $\widetilde{f}:L^2(\mathcal{F};\mathbb{R}^d)\rightarrow\mathbb{R}$ is Fr\'echet differentiable  over the whole space $L^2(\mathcal{F},\mathbb{R}^d)$. Having introduced differentiability with respect to a probability measure in the sense of Lions, we now specify the notion of convexity in the measure variable used in the sufficient stochastic maximum principle. 
\begin{definition}\label{Def2-1}
	Let $f: \mathbb{R}^m \times \mathcal{P}_2(\mathbb{R}^d) \to \mathbb{R}$, and define its lifting by
	$
	\widetilde{f}(x, \xi) := f(x, \mathbb{P}_\xi), ~ (x, \xi) \in \mathbb{R}^m \times L^2( \mathcal{F},  \mathbb{R}^d).
	$
	We say that $f$ is jointly convex in $(x, \mu)$ in the lifted sense if $\widetilde{f}$ is convex on $\mathbb{R}^m \times L^2( \mathcal{F},  \mathbb{R}^d)$, that is, for all $x,~ x' \in \mathbb{R}^m$, $\xi, ~\xi' \in L^2( \mathcal{F},  \mathbb{R}^d)$ and $a \in [0, 1]$,
	\begin{equation}\label{P-convex}
		\begin{aligned}
			f((1-a)x + ax', \mathbb{P}_{(1-a)\xi + a\xi'}) 
			 \leq (1-a)f(x, \mathbb{P}_\xi) + af(x', \mathbb{P}_{\xi'}).
		\end{aligned}
	\end{equation}
\end{definition}

Let $T>0$ be a fixed time horizon, $(\Omega,\mathcal{F},\mathbb{P})$ a complete probability space, $W=\{W(t),\ 0\le t\le T\}$ a $d$-dimensional Brownian motion and $N$ a Poisson random measure on $\mathbb{R}^+\times {E_0}$, independent of $W$, where ${E_0}\subset\mathbb{R}^l\setminus\{\boldsymbol0\}$ is a nonempty open set equipped with its Borel field $\mathcal{B}({E_0})$, and the compensator $\widehat{N}(dt,de)=\lambda(de)dt$ is such that the compensated measure $\displaystyle{N_\lambda}((0,t],A)=(N-\widehat{N})((0,t],A)$ is a Poisson martingale measure for all $A\in\mathcal{B}({E_0})$ satisfying $\lambda(A)<+\infty.$ Here $\lambda$ is a given $\sigma$-finite L\'{e}vy measure on
$(E_0,\mathcal{B}({E_0}))$,  i.e., a measure on $(E_0,\mathcal{B}({E_0}))$ with the
property that $\int_{E_0}(1\wedge |e|^2)\lambda(de)<+\infty$. Let ${\mathcal G}_0\subset \mathcal F$ be a $\sigma$-field satisfying the following properties:\\
(i) The Brownian motion $W$ and the Poisson random measure $N$ are independent of ${\mathcal G}_0$;\\
(ii) ${\mathcal G}_0$ is rich enough, i.e., $\mathcal{P}_2(\mathbb{R}^d)=\{\mathbb{P}_\vartheta,\ \vartheta\in L^{2}(\mathcal{G}_0;\mathbb{R}^{d})\};$\\
(iii) $\mathcal{G}_0\supset\mathcal{N}_{\mathbb{P}}$, where $\mathcal{N}_{\mathbb{P}}$ is the set of all $\mathbb{P}$-null subsets.

Let $\mathbb{F}=\{\mathcal{F}_t\}_{t\in [0,T]}$ be the filtration generated by the above introduced mutually independent processes $W$ and $N$, completed and augmented by $\mathcal{G}_0$, i.e.,
\begin{center}
$\mathcal{F}_t^{0}=\sigma\{W_s,\ N([0,s]\times A)|\ s\leq t,\ A\in\mathcal{B}(E_0)\},\ \mathcal{F}_t:=\mathcal{F}_{t+}^{0}\vee\mathcal{G}_0,\ t\in[0,T].$
\end{center}

Next, we introduce several commonly used spaces in this article: For any $p\geq 1$,
\begin{itemize}
\setlength{\leftmargin}{2.5em}
\item ${L^p}(\mathcal{F}_T;\mathbb{R}^n)$ is the set of $\mathbb{R}^n$-valued $\mathcal{F}_T$-measurable random variables $\xi$ satisfying $\mathbb{E}[{|\xi|}^p]<+\infty$;

\item $\displaystyle \mathcal{M}^p_{\mathbb{F}}(0,T;\mathbb{R}^n)$ is the set of $\mathbb{R}^n$-valued $\mathbb{F}$-progressively measurable processes $z_t$ on $[0,T]$ satisfying $\mathbb{E}\bigl[\int_0^T|z_t|^pdt\bigr]<+\infty$;

\item $\displaystyle \mathcal{M}_{\mathbb{F}}^\infty(0,T;\mathbb{R}^n)$ is the set of $\mathbb{R}^n$-valued $\mathbb{F}$-progressively measurable processes $z_t$ on $[0,T]$ satisfying $\operatorname{ess\,sup}\limits_{(t,\omega)}|z_t|<+\infty$;

\item $\displaystyle \mathcal{H}_{\mathbb{F}}^{p}(0,T;\mathbb{R}^n)$ is the set of $\mathbb{R}^n$-valued $\mathbb{F}$-predictable processes $z(t)$ on $[0,T]$ satisfying

$\mathbb{E}\bigl[\bigl(\int_0^T |z(t)|^2 dt\bigr)^{\frac{p}{2}}\bigr] <+\infty$;


\item $\displaystyle \mathcal{S}_{\mathbb{F}}^{p}(0,T;\mathbb{R}^n)$ is the set of $\mathbb{R}^n$-valued $\mathbb{F}$-adapted c\`adl\`ag processes $y(t)$ on $[0,T]$ satisfying $\mathbb{E}\bigl[\sup_{t\in[0,T]}|y(t)|^p \bigr]<+\infty$;

\item $\displaystyle \mathcal{K}_{\lambda}^{p}(0,T;E_0;\mathbb{R}^n)$ is the set of $\mathbb{R}^n$-valued $\mathcal{P}^0\otimes \mathcal{B}(E_0)$ measurable processes $K(t,e)$ on $[0,T]\times E_0$, where $\mathcal{P}^0$ is the $\sigma$-field of $\mathbb{F}$-predictable subsets of $\Omega\times[0,T]$, satisfying $\mathbb{E}\bigl[\bigl(\int_0^T \int_{E_0} |K(t,e)|^2 \lambda(de)dt\bigr)^{\frac{p}{2}}\bigr]<+\infty$;

\item $\displaystyle L_\lambda^p(E_0,\mathcal{B}(E_0);\mathbb{R}^n)$ is the set of $\mathbb{R}^n$-valued $\mathcal{B}(E_0)$-measurable functions $K(e)$ on $E_0$ satisfying $\int_{E_0} |K(e)|^p \lambda(de)<+\infty$.
\end{itemize}

At the end of this section, we introduce the concept of independent replication. Let $(\widetilde\Omega,\widetilde{\mathcal{F}},\widetilde{\mathbb{P}})$ be a copy of our probability space $(\Omega,\mathcal{F},\mathbb{P})$. The pair $(\widetilde{W},\widetilde{N_\lambda})$  denotes on $(\widetilde\Omega,\widetilde{\mathcal{F}},\widetilde{\mathbb{P}})$ an independent copy of $(W,N_\lambda)$,  i.e., $(\widetilde{W},\widetilde{N_\lambda})$ under $\widetilde{\mathbb{P}}$ has the same law as $(W,N_\lambda)$ under ${\mathbb{P}}$. By $(\widetilde{x}_\theta,\widetilde{y}_\theta,\widetilde{z}_\theta,\widetilde{\zeta}_\theta)$
we denote the corresponding state trajectory but driven
by $(\widetilde{W},\widetilde{N_\lambda})$ instead of $(W,N_\lambda)$ in \eqref{1.2}. Moreover, the expectation $\widetilde {\mathbb{E}} [\cdot]$ over $(\widetilde\Omega,\widetilde{\mathcal{F}},\widetilde{\mathbb{P}})$ only acts on the random variables and the stochastic processes endowed with ``\ $\sim$\ ".

Throughout this paper, vectors are regarded as column vectors, and the derivatives of real-valued functions with respect to vector variables are regarded as row vectors.
In what follows, for a given set of parameters $\alpha$, $C(\alpha)$ will denote a positive
constant only depending on these parameters and may change from line to line.
Generic constants may also depend on the fixed quantity $\int_{E_0}(1\wedge |e|^2)\lambda(de).$
 Moreover, for simplicity,
we denote $\mathcal{S}_{\mathbb{F}}^{p}(0,T;\mathbb{R}),~ \mathcal{H}_{\mathbb{F}}^{p}(0,T;\mathbb{R}),~\mathcal{K}^{p}_{\lambda}(0,T;E_0;\mathbb{R})$  by $\mathcal{S}_{\mathbb{F}}^{p}(0,T),$ $ \mathcal{H}_{\mathbb{F}}^{p}(0,T),$ and
$ \mathcal{K}^{p}_{\lambda}(0,T),$  respectively.
\section{ Stochastic maximum principle.}
This section is devoted to the study of mean-field optimal control problems with jumps under model uncertainty.
To simplify the notation, we only consider the one-dimensional case $d=1.$ We emphasize that the higher
dimensional case can be handled a similar way, without substantial difficulties, except for the price of heavier notation.
\subsection{Problem formulation.}
Let the control domain $U$ be a given nonempty
convex subset of $\mathbb{R}^k$ and $p>2.$ We define the admissible control set
$$
\mathcal{U}[0,T]:=\{u:\Omega\times[0,T]\rightarrow U:u \mbox{ is } \mathbb{F}\mbox{-predictable and }\mathbb{E}[\sup_{t\in[0,T]}|u(t)|^p ]<+\infty\}.
$$
For any $u \in \mathcal{U}[0,T]$, we consider the following forward-backward control system with jumps:
\begin{equation}\label{FBSDE}
\left\{
       \begin{aligned}
       	dx_\theta(t)&=b_\theta(t,x_\theta(t),u_t,
       	\mathbb{P}_{(x_\theta(t),u_t)})dt+\sigma_\theta(t,x_\theta(t),u_t,\mathbb{P}_{(x_\theta(t),u_t)})dW_t\\
       	&\qquad+\displaystyle\int_{E_0}\gamma_\theta(t,x_\theta(t_-),u_t,\mathbb{P}_{(x_\theta(t),u_t)},e)
       	{N_\lambda}(dt,de),~t\in[0,T],\\
       	dy_\theta(t)&= -f_\theta(t,{x}_\theta(t),{y}_\theta(t),{z}_\theta(t),{\zeta}_\theta(t),{u}_t,
       	\mathbb{P}_{(x_\theta(t),y_\theta(t),u_t)})dt\\
       	&\qquad+z_\theta(t)dW_t+\displaystyle\int_{E_0} \zeta_\theta(t,e){N_\lambda}(dt,de),~t\in[0,T],\\
       	x_\theta(0)&= x_{0},\ y_\theta(T)=\varphi_\theta(x_\theta(T),\mathbb{P}_{x_\theta(T)}),
       \end{aligned}
\right.
\end{equation}
where $\zeta_\theta(t):=\int_{E_0} \zeta_\theta(t,e)r(e)\lambda(de)$, $\theta\in \Theta$ and $\Theta$ is a locally compact Polish space equipped with the distance $\rho.$ Considering the model uncertainty, the cost function is defined by
\begin{equation}\label{cost}
\begin{aligned}
J(u):=\sup\limits_{\mathbb{Q}\in\mathcal{Q}}\displaystyle\int_{\Theta}m_\theta \mathbb{Q}(d\theta),
\end{aligned}
\end{equation}
where $\mathbb{Q}$ belongs to the set $\mathcal{Q}$ of probability measures on $(\Theta,\mathcal{B}(\Theta))$, and
\begin{equation*}
\begin{split}
    m_\theta:=\mathbb{E}\[\displaystyle\int_0^T
g_\theta(t,{x}_\theta(t),{y}_\theta(t),{z}_\theta(t),{\zeta}_\theta(t),{u}_t,
\mathbb{P}_{(x_\theta(t),y_\theta(t),u_t)})dt
+h_\theta(x_\theta(T),\mathbb{P}_{x_\theta(T)})+\phi_\theta(y_\theta(0))\].
\end{split}
 \end{equation*}
It is worth noting that we can even not guarantee the measurability of $\theta\rightarrow m_\theta$  at this point. In addition, in the above equations,
\begin{equation*}
\begin{aligned}
    &b_\theta,~\sigma_\theta:[0,T]\times\mathbb{R}\times\mathbb{R}^k\times\mathcal{P}_2(\mathbb{R}^{1+k})\rightarrow \mathbb{R},\ \gamma_\theta:[0,T]\times\mathbb{R}\times\mathbb{R}^{k}\times\mathcal{P}_2(\mathbb{R}^{1+k})\times E_0\rightarrow \mathbb{R},\\
    &f_\theta,~g_\theta:[0,T]\times\mathbb{R}^{4}\times\mathbb{R}^{k}
    \times\mathcal{P}_2(\mathbb{R}^{2+k})\rightarrow \mathbb{R},~\varphi_\theta,~h_\theta:\mathbb{R}\times\mathcal{P}_2(\mathbb{R})\rightarrow \mathbb{R},\ \phi_\theta:\mathbb{R}\rightarrow \mathbb{R},~r:E_0\rightarrow \mathbb{R},
\end{aligned}
 \end{equation*}
are Borel measurable functions. Note that the process $(x_\theta(\cdot),y_\theta(\cdot),z_\theta(\cdot),\zeta_\theta(\cdot,\cdot))$ depends on $u$, but for simplicity of notation we omit the superscript $u$ unless otherwise specified.

Next, we introduce some basic assumptions which will be in force throughout
the paper.
\begin{itemize}
\item[\bf{(H1)}]
There exists some constant $L>0$ such that for all $t\in [0,T],~\pi=(x,y,z,\zeta,u),~\pi'=(x',y',z',\zeta',u')\in \mathbb{R}^{4+k},$  
$\theta\in \Theta,\ e\in{E_0},$ ${\mu,~ \mu'}\in{\mathcal{P}_2(\mathbb{R}^d)}$, $d=1,$ $1+k$, $2+k$,
\begin{equation*}
\begin{split}
&|\psi_\theta(t,x,u,\mu)-\psi_\theta(t,x',u',\mu')|\le L(|x-x'|+|u-u'|+W_2(\mu,\mu')),~\psi=b,~\sigma,\\
&|\gamma_\theta(t,x,u,\mu,e)-\gamma_\theta(t,x',u',\mu',e)|\le L(1\wedge|e|)(|x-x'|+|u-u'|+W_2(\mu,\mu')),\\
&|\varphi_\theta(x,\mu)-\varphi_\theta(x',\mu')|\le{L}(|x-x'|+W_2(\mu,\mu')),\\
&|f_\theta(t,\pi,\mu)-f_\theta(t,\pi',\mu')|
    \leq {L}(|x-x'|+|y-y'|+|z-z'|+|\zeta-\zeta'|+|u-u'|+W_2(\mu,\mu')),
\end{split}
 \end{equation*}
and $|\phi_\theta(y)-\phi_\theta(y')|\le{L}(1+|y|+|y'|)|y-y'|,$
\begin{equation*}
\begin{split}
&|h_\theta(x,\mu)-h_\theta(x',\mu')|\le L(1+|x|+|x'|+W_2(\mu,\delta_0)+W_2(\mu',\delta_0))(|x-x'|+W_2(\mu,\mu')),\\
&|g_\theta(t,\pi,\mu)-g_\theta(t,\pi',\mu')|
    \leq{L}(1+|x|+|y|+|u|+|x'|+|y'|+|u'|+W_2(\mu,\delta_0^{2+k})\\
    &\qquad\qquad\qquad\qquad\qquad\qquad\quad+W_2(\mu',\delta_0^{2+k}))(|\pi-\pi'|+W_2(\mu,\mu')).
\end{split}
 \end{equation*}
Moreover, $|(b_\theta,\sigma_\theta)(t,0,0,\delta^{1+k}_0)|$,
$|(f_\theta,g_\theta)(t,0,0,0,0,0,{\delta^{2+k}_0})|$, $|\varphi_\theta(0,\delta_0)|$,
$|h_\theta(0,\delta_0)|$, $|\phi_\theta(0)|$,  are bounded by $L$ and
 $|\gamma_\theta(t,0,0,\delta^{1+k}_0,e)|$, $|r(e)|$ are bounded by $L(1\wedge|e|)$,
where ${\delta^l_0}$ is the Dirac measures at ${\bf0}\in\mathbb{R}^l.$

\item[\bf{(H2)}]
For all $\theta\in \Theta,$ $b_\theta,~\sigma_\theta,\ \gamma_\theta,\ f_\theta,\ \varphi_\theta,\ g_\theta,\ h_\theta,\ \phi_\theta$ are continuously differentiable
in $(x,y,z,\zeta,u,$ $\mu)$, and $\partial_\mu l_\theta$ is bounded by $L$, for $l=b,~\sigma,~f,~\varphi,$ respectively, and the derivatives $\partial_\mu \gamma_\theta$ is bounded by $L(1\wedge|e|).$
For all $\mu\in{\mathcal{P}_2(\mathbb{R}^{2+k})}$ the derivatives of $g_\theta$ with respect to $(x,y,z,\zeta,u,\mu)$ are bounded by $L(1+|x|+|y|+|u|+W_2(\mu,\delta_0^{2+k})).$
The derivatives of $h_\theta$ with respect to $(x,\mu)$ are bounded by $L(1+|x|+W_2(\mu,\delta_0)),$
and the derivatives of $\phi_\theta$ with respect to $y$ are bounded by $L(1+|y|).$

\item[\bf{(H3)}]
There exists a modulus of continuity $\bar{\omega}:[0,\infty)\longrightarrow [0,\infty)$ such that,
for all $t\in [0,T],~\pi=(x,y,z,\zeta,u),~\pi'=(x',y',z',\zeta',u'),$
$(\tilde{x},\tilde{y},\tilde{u}),~(\tilde{x}',\tilde{y}',\tilde{u}')$ $\in \mathbb{R}^{2+k},$ 
$\theta\in \Theta,\ e\in{E_0},$ 
${\mu,~ \mu'}\in{\mathcal{P}_2(\mathbb{R}^d)}$, $d=1,$ $1+k$, $2+k$,
\begin{equation*}
\begin{split}
|l_\theta(t,\pi,\mu;\tilde{\pi})
    -l_\theta(t,\pi',\mu';\tilde{\pi}')|
\leq \bar{\omega}(|\pi-\pi'|+W_2(\mu,\mu')
    +|\tilde{x}-\tilde{x}'|+|\tilde{y}-\tilde{y}'|+|\tilde{u}-\tilde{u}'|),
\end{split}
 \end{equation*}
and
 \begin{equation*}
\begin{split}
    &|\partial_k\gamma_\theta(t,x,u,\mu,e;(\tilde{x},\tilde{u}))
    -\partial_k\gamma_\theta(t,x',u',\mu',e;(\tilde{x}',\tilde{u}'))| \\
    \le~& (1\wedge|e|)\bar{\omega}(|x-x'|+|u-u'|+W_2(\mu,\mu')+|\tilde{x}-\tilde{x}'|+|\tilde{u}-\tilde{u}'|),\, k=x,\, \mu,\, u,
\end{split}
 \end{equation*}
where $l_\theta$\ is the derivative of $f_\theta$ with respect to $(x,y,z,\zeta,u,\mu)$,  and $\partial_k \gamma_\theta$ denotes the derivative of $\gamma_\theta$ with respect $k$. The relevant derivatives of $b_\theta,~\sigma_\theta,\ \varphi_\theta,\ g_\theta,\ h_\theta,\ \phi_\theta$ also satisfy the same modulus of continuity
 conditions.
\end{itemize}
\begin{itemize}
\item[\bf{(H4)}]
For every $N>0,$  there exists a modulus of continuity $\bar{\omega}_N:[0,\infty)\longrightarrow [0,\infty)$\ such that for all
$t\in [0,T],~\pi=(x,y,z,\zeta,u)\in \mathbb{R}^{4+k},$ $(\tilde{x},\tilde{y},\tilde{u})\in \mathbb{R}^{2+k},$ 
 $e\in{E_0},$ $\theta,\ \theta'\in \Theta,$
 ${\mu,~ \mu'}\in{\mathcal{P}_2(\mathbb{R}^{1+k})}$,
\begin{equation*}
\begin{split}
    &|l_\theta(t,\pi,\mu;(\tilde{x},\tilde{y},\tilde{u}))
    -l_{\theta'}(t,\pi,\mu;(\tilde{x},\tilde{y},\tilde{u}))|\leq \bar{\omega}_N(\rho(\theta,\theta')),\\
    &|\gamma_\theta(t,x,u,\mu,e)-\gamma_{\theta'}(t,x,u,\mu,e)|\le (1\wedge|e|)\bar{\omega}_N(\rho(\theta,\theta')),\\
    &|\partial_k\gamma_\theta(t,x,u,\mu,e;(\tilde{x},\tilde{u}))
    -\partial_k\gamma_{\theta'}(t,x,u,\mu,e;(\tilde{x},\tilde{u}))|\le (1\wedge|e|)\bar{\omega}_N(\rho(\theta,\theta')),\ k=x,\, \mu,\, u,
\end{split}
 \end{equation*}
whenever $|x|,$ $|y|,$ $|z|,$ $|\zeta|,$ $|u|,$
$ |\tilde{x}|,$ $|\tilde{y}|,$ $|\tilde{u}|,$
$W_2(\mu,\delta_0^{1+k})\le{N},$
where $l_\theta$ stands for $f_\theta$ and their derivatives with respect to $(x,y,z,\zeta,u,\mu)$, respectively. $b_\theta,~\sigma_\theta,$ $\varphi_\theta,$ $g_\theta,$ $h_\theta,$ $\phi_\theta$ and their relevant derivatives also satisfy the same modulus of continuity conditions.

\item[\bf{(H5)}]
$\mathcal{Q}$ is a nonempty, weakly compact and convex set of probability measures on $(\Theta,\mathcal{B}(\Theta))$.
\end{itemize}
\begin{example}\label{ex3.1}\rm
Let $\Theta$ be a countable set equipped with the discrete metric $\rho(\theta,\theta')=\mathbb{I}_{\{\theta\ne\theta'\}}$. Thus, under the assumptions (H1)-(H3), for all $N>0,\ t\in[0,T],\ |x|,\ |y|,$
 $|z|,\ |\zeta|,\ |u|,\ |\tilde{x}|,\ |\tilde{y}|,\  |\tilde{u}|,$ $W_2(\mu,\delta_0^{2+k})\le{N},$
$\theta,\ \theta'\in \Theta,$ we have
\begin{equation*}
\begin{aligned}
    &|g_\theta(t,x,y,z,\zeta,u,\mu)
    -g_{\theta'}(t,x,y,z,\zeta,u,\mu)|\\
    \le~&(|g_\theta(t,x,y,z,\zeta,u,\mu)|
    +|g_{\theta'}(t,x,y,z,\zeta,u,\mu)|)
    \mathbb{I}_{\{\theta\ne\theta'\}}
    \le{C}(L,N)\mathbb{I}_{\{\theta\ne\theta'\}},
\end{aligned}
 \end{equation*}
and the above inequality also holds for $b_\theta,$ $\sigma_\theta,$ $\varphi_\theta,$ $f_\theta,$ $g_\theta,$ $h_\theta,$ $\phi_\theta$ and their derivatives. By a similar argument, we also obtain that
\begin{equation*}
\begin{split}
    &|\gamma_\theta(t,x,u,\mu,e)-\gamma_{\theta'}(t,x,u,\mu,e)|\le (1\wedge|e|)C(L,N)\mathbb{I}_{\{\theta\ne\theta'\}},\\
    &|\partial_k\gamma_\theta(t,x,u,\mu,e;(\tilde{x},\tilde{u}))
    -\partial_k\gamma_{\theta'}(t,x,u,\mu,e;(\tilde{x},\tilde{u}))|\le (1\wedge|e|)C(L,N)\mathbb{I}_{\{\theta\ne\theta'\}},\ k=x,\ \mu,\ u.
\end{split}
 \end{equation*}
Thus, (H4) is naturally satisfied if we take $\bar{\omega}_N(x) = C(L,N)x$, for $x\in [0,+\infty)$.
\end{example}

\begin{lemma} \label{le3.1}
Suppose that {\rm{(H1)}} holds. Then for any given $u \in \mathcal{U}[0,T]$,  the  mean-field FBSDEs \eqref{FBSDE} with jumps  has a
unique solution $(x_\theta(\cdot),y_\theta(\cdot),z_\theta(\cdot),\zeta_\theta(\cdot,\cdot))\in \mathcal{S}_{\mathbb{F}}^{p}(0,T)\times \mathcal{S}_{\mathbb{F}}^{p}(0,T)\times \mathcal{H}_{\mathbb{F}}^{p}(0,T)\times \mathcal{K}^{p}_{\lambda}(0,T).$  Moreover, for all $q\in [2,p],$
\begin{equation}\label{LP}
 \begin{aligned}
 &\mathbb{E}\[\sup_{0\leq t\leq T}(|x_\theta(t)|^q+|y_\theta(t)|^{q})+\Big( \displaystyle\int_0^T |z_\theta(t)|^2 dt\Big)^{\frac{q}{2}}+\Big( \displaystyle\int_0^T\displaystyle\int_{E_0} |\zeta_\theta(t,e)|^2 \lambda(de)dt\Big)^{\frac{q}{2}}\]\\
 \leq~& C(L,T,q,u,x_0).
 \end{aligned}
\end{equation}
\end{lemma}
\begin{proof}
The proof is an immediate consequence of the Theorems \ref{thA.1}-\ref{thA.2} (see the Appendix).
\end{proof}

Assume that (H1),  (H2) and (H4) hold.  It follows from Lemma \ref{leB.2} that $\theta\longrightarrow m_\theta$ is continuous and bounded. This implies that $J(u)$ is well-defined. Thus, the control system is constructed completely. Our optimal control
problem consists in minimizing the robust functional $J(u)$ over $\mathcal{U}[0,T]$.
\subsection{Variational equation.}
Let $\bar{u}\in \mathcal{U}[0,T]$ be an optimal control and $(\bar{x}_\theta,\bar{y}_\theta,\bar{z}_\theta,\bar{\zeta}_\theta)$ the
corresponding state process of \eqref{FBSDE}, for $\theta\in \Theta.$ For an arbitrary but fixed $u\in \mathcal{U}[0,T]$, we set
$u^{\varepsilon}:=(1-\varepsilon)\bar{u}+\varepsilon u=\bar{u}+\varepsilon
(u-\bar{u}),~\varepsilon \in [0,1].$ Since $U$ is convex, we have $u^{\varepsilon}\in \mathcal{U}[0,T].$
For every $\theta\in \Theta$, we denote by $({x}_\theta^\varepsilon,{y}_\theta^\varepsilon,{z}_\theta^\varepsilon,{\zeta}_\theta^\varepsilon)$ the state process
corresponding to $u^\varepsilon$. For simplicity, let $v_t:=u_t -\bar{u}_t$, $t\in[0,T],$ and introduce the following notations:
\begin{equation*}
 \begin{aligned}
 	&\psi^{\ell,\varepsilon}_\theta(t):=\bar{\psi}_\theta(t)+\ell(\psi^\varepsilon_\theta(t)-\bar{\psi}_\theta(t)),~\psi^\ell_{\theta,\theta'}(t):=\psi_{\theta'}(t)+\ell(\psi_\theta(t)
 	-\psi_{\theta'}(t)),~\psi=x,y,z,\zeta,\\
 	&u^{\ell,\varepsilon}_t:=\bar{u}_t+\ell\varepsilon{v_t},~
 	\bar\pi_\theta(t):=(\bar{x}_\theta(t),\bar{u}_t),\ \bar\delta_\theta(t):=(\bar\pi_\theta(t),\mathbb{P}_{\bar\pi_\theta(t)}),\,
 	\pi^{\ell,\varepsilon}_\theta(t):=(x^{\ell,\varepsilon}_\theta(t),u^{\ell,\varepsilon}_t),\\
 	&\delta^{\ell,\varepsilon}_\theta(t):=(\pi^{\ell,\varepsilon}_\theta(t),
 	\mathbb{P}_{\pi^{\ell,\varepsilon}_\theta(t)}),~\bar\vartheta_\theta(t):=(\bar{x}_\theta(t),\bar{y}_\theta(t),\bar{u}_t),~
 	\bar{\Delta}_\theta(t):=(\bar{x}_\theta(t),\bar{y}_\theta(t),\bar{z}_\theta(t),\bar{\zeta}_\theta(t),\bar{u}_t,\mathbb{P}_{\bar\vartheta_\theta(t)}),\\
 	&\vartheta^{\ell,\varepsilon}_\theta(t):=(x^{\ell,\varepsilon}_\theta(t),y^{\ell,\varepsilon}_\theta(t),u^{\ell,\varepsilon}_t),~
 	\Delta^{\ell,\varepsilon}_\theta(t):=(x^{\ell,\varepsilon}_\theta(t),y^{\ell,\varepsilon}_\theta(t),z^{\ell,\varepsilon}_\theta(t),\zeta^{\ell,\varepsilon}_\theta(t),u^{\ell,\varepsilon}_t,
 	\mathbb{P}_{\vartheta^{\ell,\varepsilon}_\theta(t)}),\\
 	&\delta^\ell_{\theta,\theta'}(t):=(x^\ell_{\theta,\theta'}(t),u_t,\mathbb{P}_{(x^\ell_{\theta,\theta'}(t),u_t)}),~\vartheta^\ell_{\theta,\theta'}(t):=(x^\ell_{\theta,\theta'}(t),
 	y^\ell_{\theta,\theta'}(t),u_t),\\
 	&\Delta^\ell_{\theta,\theta'}(t):=(x^\ell_{\theta,\theta'}(t),
 	y^\ell_{\theta,\theta'}(t),
 	z^\ell_{\theta,\theta'}(t),
 	\zeta^\ell_{\theta,\theta'}(t),u_t,\mathbb{P}_{\vartheta^\ell_{\theta,\theta'}(t)}).
 \end{aligned}
\end{equation*}

First, we introduce the following variational SDE:
\begin{equation}\label{varsde}
\setlength{\parindent}{-5pt}
\left\{
 \begin{aligned}
{d}{\hat{x}_\theta(t)}&=\Big(\partial_x b_\theta(t,\bar\delta_\theta(t))\hat{x}_\theta(t)+
\widetilde{\mathbb{E}} [(\partial_{\mu} b_\theta)_1(t,\bar\delta_\theta(t);\widetilde{\bar\pi_\theta}(t))\widetilde{\hat{x}_\theta}(t)]
+\partial_u b_\theta(t,\bar\delta_\theta(t)){v}_t\\
&~   +\widetilde{\mathbb{E}} [(\partial_{\mu} b_\theta)_2(t,\bar\delta_\theta(t);\widetilde{\bar\pi_\theta}(t))\widetilde{v}_t]\Big)dt
+\Big(\partial_x \sigma_\theta(t,\bar\delta_\theta(t))\hat{x}_\theta(t)+\partial_u \sigma_\theta(t,\bar\delta_\theta(t)){v}_t
\\
&~
+\widetilde{\mathbb{E}}[(\partial_{\mu} \sigma_\theta)_1(t,\bar\delta_\theta(t);\widetilde{\bar\pi_\theta}(t))\widetilde{\hat{x}_\theta}(t)]
+\widetilde{\mathbb{E}}[(\partial_{\mu} \sigma_\theta)_2(t,\bar\delta_\theta(t);\widetilde{\bar\pi_\theta}(t))\widetilde{v}_t]
\Big)dW_t
\\
&~
 +\displaystyle\int_{E_0}\Big(\partial_x\gamma_\theta(t,\bar\delta_\theta(t_-),e)\hat{x}_\theta(t_-)
 +\widetilde{\mathbb{E}}[(\partial_{\mu} \gamma_\theta)_1(t,\bar\delta_\theta(t_-),e;\widetilde{\bar\pi_\theta}(t))\widetilde{\hat{x}_\theta}(t)]\\
& ~
+\partial_u\gamma_\theta(t,\bar\delta_\theta(t_-),e){v}_t
+\widetilde{\mathbb{E}}[(\partial_{\mu} \gamma_\theta)_2(t,\bar\delta_\theta(t_-),e;
\widetilde{\bar\pi_\theta}(t))\widetilde{v}_t]\Big)
           {N_\lambda}(dt,de),\ t\in[0,T],\\
 \hat{x}_\theta(0)&=0,
\end{aligned}
\right.
\end{equation}
where  $\bar\delta_\theta(t_-):=(\bar{x}_\theta(t_-),\bar{u}_t,\mathbb{P}_{(\bar{x}_\theta(t),\bar{u}_t)})$.
It follows from {(H1)}-{(H2)} and Theorem \ref{thA.1} that the mean-field SDE \eqref{varsde} with jumps  admits a unique solution $\hat{x}_\theta \in {\mathcal{S}}_{\mathbb{F}}^p(0,T).$ Moreover, for any $q\in[2,p],$ we have
\begin{equation}\label{varsdelq}
\begin{aligned}
\mathbb{E}\Big[\sup_{0\leq t\leq T} |\hat{x}_\theta(t)|^q\Big]
\leq C(L,T,q,u,\bar{u}).
 \end{aligned}
\end{equation}
\begin{lemma}\label{le3.2}
Assume that {\rm(H1)-(H3)} hold. Then, for every $\theta\in \Theta$, with the notation,
$
\breve{x}_\theta^\varepsilon(t):= \frac{x^\varepsilon_\theta(t)-\bar{x}_\theta(t)}{\varepsilon}-\hat{x}_\theta(t),~t\in[0,T],
$
we have

\medskip\noindent{\rm(1)}
$
\mathbb{E}\Big[\sup\limits_{0\leq t\leq T} |\breve{x}_\theta^\varepsilon(t)|^2\Big]\leq C(L,T,u,\bar{u});
$

\medskip\noindent{\rm(2)}
$
\lim\limits_{\varepsilon\rightarrow0}\sup\limits_{\theta\in \Theta} \mathbb{E}\Big[\sup\limits_{0\leq t\leq T} |\breve{x}_\theta^\varepsilon(t)|^2\Big]=0.
$
\end{lemma}
\begin{proof}
 By the definition of $\breve{x}_\theta^\varepsilon(t)$ we obtain
\begin{equation*}
             \begin{aligned}
             \breve{x}_\theta^\varepsilon(t)=&\displaystyle\int_0^t \big(A^\varepsilon_\theta(s)\breve{x}_\theta^\varepsilon(s)+
             \widetilde{\mathbb{E}}[D^{\varepsilon,1}_\theta(s)\widetilde{\breve{x}_\theta^\varepsilon}(s)]+G^\varepsilon_\theta(s)\big)ds
             +\displaystyle\int_0^t \big(B^\varepsilon_\theta(s)\breve{x}_\theta^\varepsilon(s)+
             \widetilde {\mathbb{E}}[E^{\varepsilon,1}_\theta(s)\widetilde{\breve{x}_\theta^\varepsilon}(s)]\\
             &+H^\varepsilon_\theta(s)\big)dW_s+\displaystyle\int_0^t \displaystyle\int_{E_0} \big(C^\varepsilon_\theta(s_-,e)\breve{x}_\theta^\varepsilon(s_-)+\widetilde {\mathbb{E}}[F^{\varepsilon,1}_\theta(s_-,e)\widetilde{\breve{x}_\theta^\varepsilon}(s)]
             +I^\varepsilon_\theta(s_-,e)\big)  {N_\lambda}(ds,de),
            \end{aligned}
\end{equation*}
where $A^\varepsilon_\theta(t):=\displaystyle\int_0^1 \partial_x b_\theta(t,\delta^{\ell,\varepsilon}_\theta(t))d\ell,$
             $B^\varepsilon_\theta(t):=\displaystyle\int_0^1 \partial_x\sigma_\theta(t,\delta^{\ell,\varepsilon}_\theta(t))d\ell,$ 
\begin{equation*}
             \begin{aligned}
            &C^\varepsilon_\theta(t_-,e):=\displaystyle\int_0^1 \partial_x \gamma_\theta(t,\delta^{\ell,\varepsilon}_\theta(t_-),e)d\ell,~\delta^{\ell,\varepsilon}_\theta(t_-):=(x^{\ell,\varepsilon}_\theta(t_-),u^{\ell,\varepsilon}_t,
            \mathbb{P}_{(x^{\ell,\varepsilon}_\theta(t),u^{\ell,\varepsilon}_t)}),\\
            &
             D^{\varepsilon,i}_\theta(t):=\displaystyle\int_0^1 (\partial_{\mu} b_\theta)_i(t,\delta^{\ell,\varepsilon}_\theta(t);\widetilde{\pi^{\ell,\varepsilon}_\theta}(t))d\ell,~E^{\varepsilon,i}_\theta(t):=\displaystyle\int_0^1 (\partial_{\mu} \sigma_\theta)_i(t,\delta^{\ell,\varepsilon}_\theta(t);\widetilde{\pi^{\ell,\varepsilon}_\theta}
             (t))d\ell,\\
		&F^{\varepsilon,i}_\theta(t_-,e):=\displaystyle\int_0^1 (\partial_{\mu} \gamma_\theta)_i(t,\delta^{\ell,\varepsilon}_\theta(t_-),e;\widetilde{\pi^{\ell,\varepsilon}_\theta}(t))d\ell,~ i=1,2,\\
             &G^\varepsilon_\theta(t):=\displaystyle\int_0^1 [\partial_u b_\theta(t,\delta^{\ell,\varepsilon}_\theta(t))-\partial_u b_\theta(t,\bar\delta_\theta(t))]{v}_td\ell+[A^\varepsilon_\theta(t)-\partial_x b_\theta(t,\bar\delta_\theta(t))]\hat{x}_\theta(t)\\
            &\qquad \qquad +\widetilde {\mathbb{E}}[(D^{\varepsilon,1}_\theta(t)-(\partial_{\mu} b_\theta)_1(t,\bar\delta_\theta(t);
            \widetilde{\bar\pi_\theta}(t)))\widetilde{\hat{x}_\theta}(t)
           +(D^{\varepsilon,2}_\theta(t)-(\partial_{\mu} b_\theta)_2(t,\bar\delta_\theta(t);\widetilde{\bar\pi_\theta}(t)))
           \widetilde{v}_t],\\
            &H^\varepsilon_\theta(t):=\displaystyle\int_0^1 [\partial_u \sigma_\theta(t,\delta^{\ell,\varepsilon}_\theta(t))-\partial_u \sigma_\theta(t,\bar\delta_\theta(t))]{v}_td\ell+[B^\varepsilon_\theta(t)-\partial_x \sigma_\theta(t,\bar\delta_\theta(t))]\hat{x}_\theta(t)\\
            &\qquad \qquad +\widetilde {\mathbb{E}} [(E^{\varepsilon,1}_\theta(t)-(\partial_{\mu} \sigma_\theta)_1(t,\bar\delta_\theta(t);
            \widetilde{\bar\pi_\theta}(t)))\widetilde{\hat{x}_\theta}(t)+
            (E^{\varepsilon,2}_\theta(t)-(\partial_{\mu} \sigma_\theta)_2(t,\bar\delta_\theta(t);
            \widetilde{\bar\pi_\theta}(t)))\widetilde{v}_t],\\
            &I^\varepsilon_\theta(t_-,e):=\displaystyle\int_0^1 \![\partial_u \gamma_\theta(t,\delta^{\ell,\varepsilon}_\theta(t_-),e)\!-\!\partial_u \gamma_\theta(t,\bar\delta_\theta(t_-),e)]{v}_td\ell\!+\![C^\varepsilon_\theta(t_-,e)\!-\!\partial_x \gamma_\theta(t,\bar\delta_\theta(t_-),e)]\hat{x}_\theta(t_-)\\
            &~
            +\widetilde {\mathbb{E}} [(F^{\varepsilon,1}_\theta(t_-,e)\!-\!(\partial_{\mu} \gamma_\theta)_1(t,\bar\delta_\theta(t_-),e;
            \widetilde{\bar\pi_\theta}(t)))\widetilde{\hat{x}_\theta}(t)]
             \!+\!\widetilde {\mathbb{E}} [(F^{\varepsilon,2}_\theta(t_-,e)\!-\!(\partial_{\mu} \gamma_\theta)_2(t,\bar\delta_\theta(t_-),e;
            \widetilde{\bar\pi_\theta}(t)))\widetilde{v}_t].
            \end{aligned}
\end{equation*}
 It follows from the assumptions (H1)-(H2) that
\begin{equation*}
\begin{aligned}
&|G^\varepsilon_\theta(t)|+|H^\varepsilon_\theta(t)|
\le{C(L)}(|\hat{x}_\theta(t)|+|v_t|+\mathbb{E}[|\hat{x}_\theta(t)|+|v_t|]),\\
&|I^\varepsilon_\theta(t,e)|
\le{C(L)}(1\wedge|e|)(|\hat{x}_\theta(t)|+|v_t|+\mathbb{E}[|\hat{x}_\theta(t)|+|v_t|]),
 \end{aligned}
\end{equation*}
where $I^\varepsilon_\theta(t,e)$ is defined like $I^\varepsilon_\theta(t_-,e)$,  but with $t$ instead of $t_-.$
Thanks to Theorem \ref{thA.1} and inequality \eqref{varsdelq}, we obtain that
\begin{equation}\label{v-sde-1}
\begin{aligned}
\mathbb{E}\Big[\sup\limits_{0\leq t\leq T} |\breve{x}_\theta^\varepsilon(t)|^2\Big]
&\leq C(L,T)\mathbb{E}\[ \displaystyle\int_0^T \Big(|G^\varepsilon_\theta(t)|^2+|H^\varepsilon_\theta(t)|^2+\displaystyle\int_{E_0} |I^\varepsilon_\theta(t,e)|^2\lambda(de)\Big) dt  \]\\
&\leq C(L,T)\(1+\int_{E_0}(1\wedge |e|^2)\lambda(de)\)\mathbb{E}\Big[\sup_{0\leq t\leq T} |\hat{x}_\theta(t)|^2+\displaystyle\int_0^T |v_t|^2 dt  \Big]\\
&\leq C(L,T,u,\bar{u}).
 \end{aligned}
\end{equation}
Next, we prove statement (2) of the lemma. Thanks to \eqref{v-sde-1} we only need to prove
\begin{equation*}
\lim_{\varepsilon\rightarrow0}\sup_{\theta\in \Theta} \mathbb{E}\[\displaystyle\int_0^T \int_{E_0}|I^\varepsilon_\theta(t,e)|^2 \lambda(de)dt\]=0,
\end{equation*}
since the proof for the other terms appearing in \eqref{v-sde-1} is similar.
Note that $x^\varepsilon_\theta(t)-\bar{x}_\theta(t)=\varepsilon(\breve{x}_\theta^\varepsilon(t)+\hat{x}_\theta(t)).$ Hence, it follows from (H3)  that, for every $N>0$, when $|\breve{x}_\theta^\varepsilon(t)+\hat{x}_\theta(t)|\leq N$, $|v_t|\leq N$, $|\widetilde{\breve{x}_\theta^\varepsilon}(t)+\widetilde{\hat{x}_\theta}(t)|\leq N$ and $|\widetilde{v}_t|\leq N$, we have
\begin{equation*}
\begin{aligned}
&|(\partial_{\mu} \gamma_\theta)_i(t,\delta^{\ell,\varepsilon}_\theta(t),e;\widetilde{\pi^{\ell,\varepsilon}_\theta}(t))
             -(\partial_{\mu} \gamma_\theta)_i(t,\bar\delta_\theta(t),e;\widetilde{\bar\pi_\theta}(t))|\\
\leq~&(1\wedge|e|)\bar\omega(\varepsilon|\breve{x}_\theta^\varepsilon(t)+\hat{x}_\theta(t)|+\varepsilon|v_t|+W_2(\mathbb{P}_{\pi^{\ell,\varepsilon}_\theta(t)},\mathbb{P}_{\bar\pi
	_\theta(t)})+\varepsilon|\widetilde{\breve{x}_\theta^\varepsilon}(t)+\widetilde{\hat{x}_\theta}(t)|+\varepsilon|\widetilde{v}_t|
)\\
\leq~&(1\wedge|e|)\bar\omega(4\varepsilon N
+(\mathbb{E}[\varepsilon^2|\breve{x}_\theta^\varepsilon(t)+\hat{x}_\theta(t)|^2+\varepsilon^2|v_t|^2])^\frac{1}{2})\\
\leq~&(1\wedge|e|)\bar\omega(4N\varepsilon+C(L,T,u,\bar{u})\varepsilon),\ i=1,2,
\end{aligned}
\end{equation*}
and
\begin{equation*}
\begin{aligned}
 |\partial_k \gamma_\theta(t,\delta^{\ell,\varepsilon}_\theta(t),e)-\partial_k \gamma_\theta(t,\bar\delta_\theta(t),e)|
 &\leq(1\wedge|e|)
 \bar\omega(2N\varepsilon+C(L,T,u,\bar{u})\varepsilon)\\
 &\leq(1\wedge|e|)\bar\omega(4N\varepsilon+C(L,T,u,\bar{u})\varepsilon),\ k=x,\ u.
\end{aligned}
\end{equation*}
Let $A(t,N):=\{|\breve{x}_\theta^\varepsilon(t)+\hat{x}_\theta(t)|\leq N,|v_t|\leq N,|\widetilde{\breve{x}_\theta^\varepsilon}(t)+\widetilde{\hat{x}_\theta}(t)|\leq N,|\widetilde{v}_t|\leq N\}$, by the De Morgan's laws, 
$$
\mathbb{I}_{A^c(t,N)}\leq\mathbb{I}_{\{|\breve{x}_\theta^\varepsilon(t)+\hat{x}_\theta(t)|\geq N\}}+\mathbb{I}_{\{|v_t|\geq N\}}+\mathbb{I}_{\{|\widetilde{\breve{x}_\theta^\varepsilon}(t)+\widetilde{\hat{x}_\theta}(t)|\geq N\}}+\mathbb{I}_{\{|\widetilde{v}_t|\geq N\}},
$$
which together with (H1)-(H2) implies that
\begin{equation*}
\begin{aligned}
&|(\partial_{\mu} \gamma_\theta)_i(t,\delta^{\ell,\varepsilon}_\theta(t),e;\widetilde{\pi^{\ell,\varepsilon}_\theta}(t))
             -(\partial_{\mu} \gamma_\theta)_i(t,\bar\delta_\theta(t),e;\widetilde{\bar\pi_\theta}(t))|\\
\le~&(1\wedge|e|)\bar\omega(4N\varepsilon+C(L,T,u,\bar{u})\varepsilon)+|(\partial_{\mu} \gamma_\theta)_i(t,\delta^{\ell,\varepsilon}_\theta(t),e;\widetilde{\pi^{\ell,\varepsilon}_\theta}(t))
             -(\partial_{\mu} \gamma_\theta)_i(t,\bar\delta_\theta(t),e;\widetilde{\bar\pi_\theta}(t))|\\
             &\qquad\qquad\qquad\qquad\times(\mathbb{I}_{\{|\breve{x}_\theta^\varepsilon(t)+\hat{x}_\theta(t)|\geq N\}}+\mathbb{I}_{\{|v_t|\geq N\}}+\mathbb{I}_{\{|\widetilde{\breve{x}_\theta^\varepsilon}(t)+\widetilde{\hat{x}_\theta}(t)|\geq N\}}+\mathbb{I}_{\{|\widetilde{v}_t|\geq N\}})\\
\le~&(1\wedge|e|)\bar\omega(4N\varepsilon+C(L,T,u,\bar{u})\varepsilon)\\
&\qquad+C(L)(1\wedge|e|)(\mathbb{I}_{\{|\breve{x}_\theta^\varepsilon(t)+\hat{x}_\theta(t)|\geq N\}}+\mathbb{I}_{\{|v_t|\geq N\}}+\mathbb{I}_{\{|\widetilde{\breve{x}_\theta^\varepsilon}(t)+\widetilde{\hat{x}_\theta}(t)|\geq N\}}+\mathbb{I}_{\{|\widetilde{v}_t|\geq N\}}),
\end{aligned}
\end{equation*}
for $i=1,2$. From here we deduce that
\begin{equation}\label{v-sde-2}
	\begin{aligned}
		&\mathbb{E}\[\int_0^T\int_{E_0}|\widetilde {\mathbb{E}} [(F^{\varepsilon,1}_\theta(t,e)-(\partial_{\mu} \gamma_\theta)_1(t,\bar\delta_\theta(t),e;
		\widetilde{\bar\pi_\theta}(t)))\widetilde{\hat{x}_\theta}(t)]|^2\lambda(de)dt\]\\
		\le~&\mathbb{E}\Big[\int_0^T\int_{E_0}\widetilde {\mathbb{E}} \[
		\int_0^1
		|(\partial_{\mu} \gamma_\theta)_1(t,\delta^{\ell,\varepsilon}_\theta(t),e;\widetilde{\pi^{\ell,\varepsilon}_\theta}(t))-(\partial_{\mu} \gamma_\theta)_1(t,\bar\delta_\theta(t),e;
		\widetilde{\bar\pi_\theta}(t))|^2|\widetilde{\hat{x}_\theta}(t)|^2d\ell\]
		\lambda(de)dt\Big]\\
		\leq~&\int_{E_0}(1\wedge |e|^2)\lambda(de)(\bar\omega(4N\varepsilon+C(L,T,u,\bar{u})\varepsilon))^2\int_0^T \mathbb{E}[|\hat{x}_\theta(t)|^2]dt\\
		&+C(L)\mathbb{E}\[\int_0^T
		\widetilde {\mathbb{E}}[|\widetilde{\hat{x}_\theta}(t)|^2
		(\mathbb{I}_{\{|\breve{x}_\theta^\varepsilon(t)+\hat{x}_\theta(t)|\ge N\}}+\mathbb{I}_{\{|v_t|\ge N\}}+\mathbb{I}_{\{|\widetilde{\breve{x}_\theta^\varepsilon}(t)+\widetilde{\hat{x}_\theta}(t)|\ge N\}}+\mathbb{I}_{\{|\widetilde{v}_t|\ge N\}})]dt\].
	\end{aligned}
\end{equation}
On the other hand, applying H\"older's inequality,  \eqref{varsdelq} and \eqref{v-sde-1} yield that
\begin{equation*}
             \begin{aligned}
&\mathbb{E}\[\int_0^T\widetilde {\mathbb{E}}[|\widetilde{\hat{x}_\theta}(t)|^2
\mathbb{I}_{\{|\breve{x}_\theta^\varepsilon(t)+\hat{x}_\theta(t)|\ge N\}}]dt\]
=\mathbb{E}\[\int_0^T \mathbb{E}[|\hat{x}_\theta(t)|^2]
\mathbb{I}_{\{|\breve{x}_\theta^\varepsilon(t)+\hat{x}_\theta(t)|\ge N\}}dt\]\\
\leq~&\(\mathbb{E}\[\int_0^T |\mathbb{E}[|\hat{x}_\theta(t)|^2]|^\frac{p}{2}dt\]\)^\frac{2}{p}\(\mathbb{E}\[\int_0^T \mathbb{I}_{\{|\breve{x}_\theta^\varepsilon(t)+\hat{x}_\theta(t)|\ge N\}}dt\]\)^\frac{p-2}{p}\\
\leq~&\(\mathbb{E}\[\int_0^T |\hat{x}_\theta(t)|^pdt\]\)^\frac{2}{p}\(\mathbb{E}\[\int_0^T \frac{|\breve{x}_\theta^\varepsilon(t)+\hat{x}_\theta(t)|}{N}dt\]\)^\frac{p-2}{p}
\leq{C}(L,T,p,u,\bar{u})N^{\frac{2-p}{p}},
            \end{aligned}
\end{equation*}
for all $\theta\in \Theta$. Similarly, we have
\begin{equation*}
\begin{aligned}
&\mathbb{E}\[\int_0^T
\widetilde {\mathbb{E}}[|\widetilde{\hat{x}_\theta}(t)|^2
(\mathbb{I}_{\{|\breve{x}_\theta^\varepsilon(t)+\hat{x}_\theta(t)|\ge N\}}+\mathbb{I}_{\{|v_t|\ge N\}}+\mathbb{I}_{\{|\widetilde{\breve{x}_\theta^\varepsilon}(t)+\widetilde{\hat{x}_\theta}(t)|\ge N\}}+\mathbb{I}_{\{|\widetilde{v}_t|\ge N\}})]dt\]\\
\leq~ &C(L,T,p,u,\bar{u})N^{\frac{2-p}{p}},
\end{aligned}
\end{equation*}
for all $\theta\in \Theta$. Combining with \eqref{v-sde-2}, we see that
\begin{equation*}
\begin{aligned}
&\sup_{\theta\in \Theta} \mathbb{E}\[\int_0^T\int_{E_0}|\widetilde {\mathbb{E}} [(F^{\varepsilon,1}_\theta(t,e)-(\partial_{\mu} \gamma_\theta)_1(t,\bar\delta_\theta(t),e;
\widetilde{\bar\pi_\theta}(t)))\widetilde{\hat{x}_\theta}(t)]|^2\lambda(de)dt\]\\
\leq~& C(L,T,p,u,\bar{u})\{(\bar\omega(4N\varepsilon+C(L,T,u,\bar{u})\varepsilon))^2+N^{\frac{2-p}{p}}\}.
\end{aligned}
\end{equation*}
By the definition of $I^\varepsilon_\theta(t,e)$ and a similar argument,
 we get
\begin{equation*}
\sup\limits_{\theta\in \Theta} \mathbb{E}\[\displaystyle\int_0^T \int_{E_0}|I^\varepsilon_\theta(t,e)|^2 \lambda(de)dt\] \leq C(L,T,p,u,\bar{u})\{(\bar\omega(4N\varepsilon+C(L,T,u,\bar{u})\varepsilon))^2+N^{\frac{2-p}{p}}\}.
\end{equation*}
Note that $p>2$. First letting $\varepsilon\to 0$ and then $N\to \infty$ in the above inequality yields the stated result. The proof is complete
now.
\end{proof}

Next, we introduce the following variational BSDE:
\begin{equation}\label{varbsde}
\setlength{\parindent}{-5pt}
\left\{
\begin{aligned}
{d}{\hat{y}_\theta(t)}&=-\Big(\partial_x f_\theta(t,\bar{\Delta}_\theta(t))\hat{x}_\theta(t)+
\partial_y f_\theta(t,\bar{\Delta}_\theta(t))\hat{y}_\theta(t)+
\partial_z f_\theta(t,\bar{\Delta}_\theta(t))\hat{z}_\theta(t)\\
&\quad
+\partial_\zeta f_\theta(t,\bar{\Delta}_\theta(t))\hat{\zeta}_\theta(t)
 +\partial_u f_\theta(t,\bar{\Delta}_\theta(t))v_t +\widetilde{\mathbb{E}}[(\partial_{\nu} f_\theta)_1(t,\bar{\Delta}_\theta(t);\widetilde{\bar{\vartheta}_\theta}(t))\widetilde{\hat{x}_\theta}(t)]\\
 &\quad
+\widetilde{\mathbb{E}}[ (\partial_{\nu} f_\theta)_2(t,\bar{\Delta}_\theta(t);\widetilde{\bar{\vartheta}_\theta}(t))\widetilde{\hat{y}_\theta}(t)]
+\widetilde{\mathbb{E}}[(\partial_{\nu} f_\theta)_3(t,\bar{\Delta}_\theta(t);\widetilde{\bar{\vartheta}_\theta}(t))
\widetilde{v}_t] \Big)dt\\
&\quad+\hat{z}_\theta(t)dW_t+
\displaystyle\int_{E_0}\hat{\zeta}_\theta(t,e){N_\lambda}(dt,de),\ t\in[0,T],
\\
  \hat{y}_\theta(T)&=\partial_x \varphi_\theta(\bar{x}_\theta(T),\mathbb{P}_{\bar{x}_\theta(T)})\hat{x}_\theta(T)
+\widetilde{\mathbb{E}}[\partial_\mu\varphi_\theta(\bar{x}_\theta(T),\mathbb{P}_{\bar{x}_\theta(T)};
\widetilde{\bar{x}_\theta}(T))\widetilde{\hat{x}_\theta}(T)],
\end{aligned}
\right.
\end{equation}
where $\hat{\zeta}_\theta(t):=\int_{E_0}\hat{\zeta}_\theta(t,e)r(e)\lambda(de).$
It follows from {(H1)}-{(H2)}, Lemma \ref{le3.1}, inequality \eqref{varsdelq} and Theorem \ref{thA.2}  that the mean-field BSDE \eqref{varbsde} with jumps  admits a unique solution  $(\hat{y}_\theta,\hat{z}_\theta,\hat{\zeta}_\theta) \in {\mathcal{S}}_{\mathbb{F}}^p(0,T)
\times{\mathcal{H}}_{\mathbb{F}}^p(0,T)
\times{\mathcal{K}}_{\lambda}^p(0,T).$ Moreover,  for all  $q\in[2,p],~ \theta\in\Theta$,
\begin{equation}\label{varbsdelq}
\begin{aligned}
\mathbb{E}\[\sup_{0\leq t\leq T} |\hat{y}_\theta(t)|^q+\Big(\displaystyle\int_0^T |\hat{z}_\theta(t)|^2 dt\Big)^{\frac{q}{2}}+\Big(\displaystyle\int_0^T\displaystyle\int_{E_0} |\hat{\zeta}_\theta(t,e)|^2 \lambda(de)dt\Big)^{\frac{q}{2}}\]
\leq C(L,T,q,u,\bar{u}).
 \end{aligned}
\end{equation}
\begin{lemma}\label{le3.3} Assume that {\rm(H1)-(H3)}  hold. Then, for every $\theta\in \Theta$, with the notations,
$\breve{y}_\theta^\varepsilon(t):= \frac{y^\varepsilon_\theta(t)-\bar{y}_\theta(t)}{\varepsilon}-\hat{y}_\theta(t),$
$
\breve{z}_\theta^\varepsilon(t):= \frac{z^\varepsilon_\theta(t)-\bar{z}_\theta(t)}{\varepsilon}-\hat{z}_\theta(t),
$
and
$
\breve{\zeta}_\theta^\varepsilon(t,e):= \frac{\zeta^\varepsilon_\theta(t,e)-\bar{\zeta}_\theta(t,e)}{\varepsilon}-\hat{\zeta}_\theta(t,e),\ t\in[0,T],\ e\in{E_0},
$
we have

\medskip\noindent{\rm(1)}
$
\mathbb{E}\[\sup\limits_{0\leq t\leq T} |\breve{y}_\theta^\varepsilon(t)|^2+\displaystyle\int_0^T |\breve{z}_\theta^\varepsilon(t)|^2 dt+\displaystyle\int_0^T\displaystyle\int_{E_0} |\breve{\zeta}^\varepsilon_\theta(t,e)|^2 \lambda(de)dt\]
\le C(L,T,u,\bar{u});
$

\medskip\noindent{\rm(2)}
$
\lim\limits_{\varepsilon\rightarrow0}\sup\limits_{\theta\in \Theta} \mathbb{E}\[\sup\limits_{0\leq t\leq T} |\breve{y}_\theta^\varepsilon(t)|^2+\displaystyle\int_0^T |\breve{z}_\theta^\varepsilon(t)|^2 dt+\displaystyle\int_0^T\displaystyle\int_{E_0} |\breve{\zeta}_\theta^\varepsilon(t,e)|^2\lambda(de)dt\]=0.
$

\end{lemma}
\begin{proof}
From the definition of $(\breve{x}_\theta^\varepsilon(t),\breve{y}_\theta^\varepsilon(t),\breve{z}_\theta^\varepsilon(t),
\breve{\zeta}_\theta^\varepsilon(t,e))$  we obtain that
\begin{equation*}
             \begin{aligned}
             \breve{y}_\theta^\varepsilon(t)&=
             J^{1,\varepsilon}_\theta+J^{2,\varepsilon}_\theta+
             \displaystyle\int_t^T  \Big(A^{\varepsilon}_\theta(s)\breve{x}_\theta^\varepsilon(s)
             +B^{\varepsilon}_\theta(s)\breve{y}_\theta^\varepsilon(s)+
             C^{\varepsilon}_\theta(s)\breve{z}_\theta^\varepsilon(s)
             +D^{\varepsilon}_\theta(s)\breve{\zeta}_\theta^\varepsilon(s)
             +\widetilde{\mathbb{E}}[ F^{1,\varepsilon}_\theta(s)\widetilde{\breve{x}_\theta^\varepsilon}(s)]\\
             &\quad+\widetilde{\mathbb{E}}[  {F^{2,\varepsilon}_\theta}(s)\widetilde{\breve{y}_\theta^\varepsilon}(s)]
             +H^\varepsilon_\theta(s)\Big)ds
             -\displaystyle\int_t^T \breve{z}_\theta^\varepsilon(s)dW_s-\displaystyle\int_t^T  \displaystyle\int_{E_0}\breve{\zeta}_\theta^\varepsilon(s,e){N_\lambda}(ds,de),~t\in[0,T],
            \end{aligned}
\end{equation*}
where $\breve{\zeta}_\theta^\varepsilon(t):=\int_{E_0}\breve{\zeta}_\theta^\varepsilon(t,e)r(e)\lambda(de)$ and
\begin{equation*}
             \begin{aligned}
             &J^{1,\varepsilon}_\theta:=\displaystyle\int_0^1 \partial_x \varphi_\theta(x^{\ell,\varepsilon}_\theta(T),\mathbb{P}_{x^{\ell,\varepsilon}_\theta(T)})\breve{x}_\theta^\varepsilon(T)
             d\ell +\displaystyle\int_0^1 \widetilde {\mathbb{E}}[\partial_\mu\varphi_\theta(x^{\ell,\varepsilon}_\theta(T),\mathbb{P}_{x^{\ell,\varepsilon}_\theta(T)};
             \widetilde{x^{\ell,\varepsilon}_\theta}(T) )\widetilde{\breve{x}_\theta^\varepsilon}(T)]d\ell,\\
             &J^{2,\varepsilon}_\theta:=\displaystyle\int_0^1\Big(\partial_x \varphi_\theta(x^{\ell,\varepsilon}_\theta(T),\mathbb{P}_{x^{\ell,\varepsilon}_\theta(T)})-\partial_x \varphi_\theta(\bar{x}_\theta(T),\mathbb{P}_{\bar{x}_\theta(T)})\Big)\hat{x}_\theta(T)d\ell \\
            &\qquad\qquad+\displaystyle\int_0^1
            \widetilde {\mathbb{E}}[\big( \partial_\mu\varphi_\theta(x^{\ell,\varepsilon}_\theta(T),\mathbb{P}_{x^{\ell,\varepsilon}_\theta(T)};
            \widetilde{x^{\ell,\varepsilon}_\theta}(T)))
            -\partial_\mu\varphi_\theta(\bar{x}_\theta(T),\mathbb{P}_{\bar{x}_\theta(T)};
            \widetilde{\bar{x}_\theta}(T))\big)\widetilde{\hat{x}_\theta}(T)]d\ell,
        \end{aligned}
\end{equation*}            
\begin{equation*}
	\begin{aligned}
             &A^{\varepsilon}_\theta(t):=\displaystyle\int_0^1 \partial_x f_\theta(t,\Delta^{\ell,\varepsilon}_\theta(t))d\ell,~ B^{\varepsilon}_\theta(t):=\displaystyle\int_0^1 \partial_y f_\theta(t,\Delta^{\ell,\varepsilon}_\theta(t))d\ell,~
             C^{\varepsilon}_\theta(t):=\displaystyle\int_0^1 \partial_z f_\theta(t,\Delta^{\ell,\varepsilon}_\theta(t))d\ell,\\
             &D^{\varepsilon}_\theta(t):=\displaystyle\int_0^1 \partial_{\zeta} f_\theta(t,\Delta^{\ell,\varepsilon}_\theta(t))d\ell,~
            F^{j,\varepsilon}_\theta(t):=\displaystyle\int_0^1 (\partial_{\nu} f_\theta)_j(t,\Delta^{\ell,\varepsilon}_\theta(t);
            \widetilde{\vartheta^{\ell,\varepsilon}_\theta}(t))d\ell,~j=1,2,3,\\
            &H^\varepsilon_\theta(t):=\displaystyle\int_0^1 (\partial_u f_\theta(t,\Delta^{\ell,\varepsilon}_\theta(t))-\partial_u f_\theta(t,\bar{\Delta}_\theta(t)))v_td\ell+[A^{\varepsilon}_\theta(t)-\partial_x f_\theta(t,\bar{\Delta}_\theta(t))]\hat{x}_\theta(t)\\
            &\qquad\quad
            +[B^{\varepsilon}_\theta(t)\!-\!\partial_y f_\theta(t,\bar{\Delta}_\theta(t))]\hat{y}_\theta(t)
            +[C^{\varepsilon}_\theta(t)\!-\!\partial_z f_\theta(t,\bar{\Delta}_\theta(t))]\hat{z}_\theta(t)
            +[D^{\varepsilon}_\theta(t)\!-\!\partial_{\zeta} f_\theta(t,\bar{\Delta}_\theta(t))]\hat{\zeta}_\theta(t)\\
            &\qquad\quad
            +\widetilde  {\mathbb{E}}[(F^{1,\varepsilon}_\theta(t)-(\partial_{\nu} f_\theta)_1(t,\bar{\Delta}_\theta(t);\widetilde{\bar{\vartheta}_\theta}(t)))\widetilde{\hat{x}_\theta}(t)]
            +\widetilde  {\mathbb{E}}[(F^{2,\varepsilon}_\theta(t)-(\partial_{\nu} f_\theta)_2(t,\bar{\Delta}_\theta(t);\widetilde{\bar{\vartheta}_\theta}(t)))\widetilde{\hat{y}_\theta}(t)]
            ,\\
            &\qquad\quad
            +\widetilde  {\mathbb{E}}[(F^{3,\varepsilon}_\theta(t)-(\partial_{\nu} f_\theta)_3(t,\bar{\Delta}_\theta(t);\widetilde{\bar{\vartheta}_\theta}(t)))
            \widetilde{v}_t].
            \end{aligned}
\end{equation*}
It follows from {(H1)}-{(H2)} that
\begin{equation*}
\begin{aligned}
     &|J^{1,\varepsilon}_\theta|\le L(|\breve{x}_\theta^\varepsilon(T)|+ {\mathbb{E}}[|\breve{x}_\theta^\varepsilon(T)|]),~
     |J^{2,\varepsilon}_\theta|\le C(L)(|\hat{x}_\theta(T)|+ {\mathbb{E}}[|{\hat{x}_\theta}(T)|]),~|A^{\varepsilon}_\theta(t)|\le L,~|F^{1,\varepsilon}_\theta(t)|\le L,\\
     &|H^{\varepsilon}_\theta(t)|\le C(L)\big(|\hat{x}_\theta(t)|+|\hat{y}_\theta(t)|+|\hat{z}_\theta(t)|
     +|\hat{\zeta}_\theta(t)|+|v_t|+{\mathbb{E}} [|{\hat{x}_\theta}(t)|+ |{\hat{y}_\theta}(t)|+|{v}_t|]\big),
\end{aligned}
\end{equation*}
which together with Theorem \ref{thA.2}, inequalities \eqref{varsdelq}, \eqref{v-sde-1} and \eqref{varbsdelq} implies that
\begin{equation}\label{v-bsde-1}
\begin{aligned}
&{\mathbb{E}}\[\sup_{0\leq t\leq T} |\breve{y}_\theta^\varepsilon(t)|^2+\displaystyle\int_0^T |\breve{z}_\theta^\varepsilon(t)|^2 dt+\displaystyle\int_0^T\displaystyle\int_{E_0} |\breve{\zeta}^\varepsilon_\theta(t,e)|^2 \lambda(de)dt\]\\
\leq~& C(L,T) {\mathbb{E}}\[ |J^{1,\varepsilon}_\theta+J^{2,\varepsilon}_\theta|^2 +
\( \displaystyle\int_0^T |A^{\varepsilon}_\theta(t)\breve{x}_\theta^\varepsilon(t)+
             \widetilde {\mathbb{E}}[F^{1,\varepsilon}_\theta(t)\widetilde{\breve{x}_\theta^\varepsilon}(t)]
             +H^\varepsilon_\theta(t)|dt\)^{2}\]
\leq C(L,T,u,\bar{u}).
 \end{aligned}
\end{equation}
Next, we prove the term (2).  It follows from  Lemma \ref{le3.2} that
\begin{equation}\label{v-bsde-2}
\begin{aligned}
&\sup\limits_{\theta\in \Theta}{\mathbb{E}}\[ |J^{1,\varepsilon}_\theta|^2 +
\( \displaystyle\int_0^T |A^{\varepsilon}_\theta(t)\breve{x}_\theta^\varepsilon(t)+
\widetilde {\mathbb{E}}[F^{1,\varepsilon}_\theta(t)\widetilde{\breve{x}_\theta^\varepsilon}(t)]|dt\)^{2}\]\\
\le~& C(L,T) \sup\limits_{\theta\in \Theta} \mathbb{E}\Big[\sup\limits_{0\leq t\leq T} |\breve{x}_\theta^\varepsilon(t)|^2\Big]\to0,\mbox{ as }\varepsilon\to0.
\end{aligned}
\end{equation}
On the other hand,  by a similar argument  as that used for the proof of (2) in Lemma \ref{le3.2}, we obtain that
\begin{equation}\label{v-bsde-3}
	\begin{aligned}
		\lim_{\varepsilon\rightarrow0}\sup\limits_{\theta\in \Theta}{\mathbb{E}}[ |J^{2,\varepsilon}_\theta|^2]=0.
\end{aligned}
\end{equation}
Now, we prove 
\begin{equation}\label{v-bsde-4}
	\begin{aligned}
		\lim_{\varepsilon\rightarrow0}\sup_{\theta\in \Theta} {\mathbb{E}}\[
		\( \int_0^T |H^\varepsilon_\theta(t)|dt\)^{2}\]=0.
	\end{aligned}
\end{equation}
By the definition of $H^\varepsilon_\theta(t),$  it suffices to show that
\begin{equation}\label{v-bsde-5}
\lim_{\varepsilon\rightarrow0}\sup_{\theta\in \Theta} \mathbb{E}\[
            \Big( \displaystyle\int_0^T |\widetilde{\mathbb{E}}[(F^{1,\varepsilon}_\theta(t)-(\partial_{\nu} f_\theta)_1(t,\bar{\Delta}_\theta(t);\widetilde{\bar{\vartheta}_\theta}(t)))\widetilde{\hat{x}_\theta}(t)]|dt\Big)^{2}\]=0,
\end{equation}
since the proof for the other terms are similar.
From {(H3)} we have
\begin{equation*}
             \begin{aligned}
            &|(\partial_{\nu} f_\theta)_1(t,\Delta^{\ell,\varepsilon}_\theta(t);\widetilde{\vartheta^{\ell,\varepsilon}_\theta}(t))-(\partial_{\nu} f_\theta)_1(t,\bar{\Delta}_\theta(t);\widetilde{\bar\vartheta_\theta}(t))|\\
            \leq~&\bar\omega(\varepsilon|\breve{x}_\theta^\varepsilon(t)+\hat{x}_\theta(t)|+\varepsilon|\breve{y}_\theta^\varepsilon(t)+\hat{y}_\theta(t)|+\varepsilon|\breve{z}_\theta^\varepsilon(t)+\hat{z}_\theta(t)|+\varepsilon|\breve{\zeta}_\theta^\varepsilon(t)+\hat{\zeta}_\theta(t)|+
            \varepsilon|v_t|\\
            &\qquad+W_2(\mathbb{P}_{\vartheta^{\ell,\varepsilon}_\theta(t)},\mathbb{P}_{\bar\vartheta
            	_\theta(t)})+\varepsilon|\widetilde{\breve{x}_\theta^\varepsilon}(t)+\widetilde{\hat{x}_\theta}(t)|+\varepsilon|\widetilde{\breve{y}_\theta^\varepsilon}(t)+\widetilde{\hat{y}_\theta}(t)|+\varepsilon|\widetilde{v}_t|
            )\\
            \leq~&\bar\omega(8\varepsilon N
            +(\mathbb{E}[\varepsilon^2|\breve{x}_\theta^\varepsilon(t)+\hat{x}_\theta(t)|^2+\varepsilon^2|\breve{y}_\theta^\varepsilon(t)+\hat{y}_\theta(t)|^2+\varepsilon^2|v_t|^2])^\frac{1}{2})
            \leq\bar\omega(8N\varepsilon+C(L,T,u,\bar{u})\varepsilon),
            \end{aligned}
\end{equation*}
whenever $|\breve{x}_\theta^\varepsilon(t)+\hat{x}_\theta(t)|\leq N,~|\breve{y}_\theta^\varepsilon(t)+\hat{y}_\theta(t)|\leq N,~|\breve{z}_\theta^\varepsilon(t)+\hat{z}_\theta(t)|\leq N,~|\breve{\zeta}_\theta^\varepsilon(t)+\hat{\zeta}_\theta(t)|\leq N,~|v_t|\leq N$,\ $|\widetilde{\breve{x}_\theta^\varepsilon}(t)+\widetilde{\hat{x}_\theta}(t)|\leq N,~|\widetilde{\breve{y}_\theta^\varepsilon}(t)+\widetilde{\hat{y}_\theta}(t)|\leq N,~|\widetilde{v}_t|\leq N$ for every $N>0.$
Thus, by using $|(\partial_{\nu} f_\theta)_1|\leq L$, we deduce that
\begin{equation*}
             \begin{aligned}
             &\mathbb{E}\[
            \Big( \displaystyle\int_0^T |\widetilde{\mathbb{E}}[(F^{1,\varepsilon}_\theta(t)-(\partial_{\nu} f_\theta)_1(t,\bar{\Delta}_\theta(t);\widetilde{\bar{\vartheta}_\theta}(t)))\widetilde{\hat{x}_\theta}(t)]|dt\Big)^{2}\]\\
            \leq~&\mathbb{E}\[
            \Big( \displaystyle\int_0^T\int_0^1 \widetilde{\mathbb{E}}[|(\partial_{\nu} f_\theta)_1(t,\Delta^{\ell,\varepsilon}_\theta(t);\widetilde{\vartheta^{\ell,\varepsilon}_\theta}(t))-(\partial_{\nu} f_\theta)_1(t,\bar{\Delta}_\theta(t);\widetilde{\bar\vartheta_\theta}(t))||\widetilde{\hat{x}_\theta}(t)|]d\ell dt\Big)^{2}\]\\
            \leq~&2(\bar\omega(8N\varepsilon+C(L,T,u,\bar{u})\varepsilon))^2\(\int_0^T\!\!\mathbb{E}[|\hat{x}_\theta(t)|]dt\)^2+C(L)\mathbb{E}\[
            \Big( \displaystyle\int_0^T\!\widetilde{\mathbb{E}}[|\widetilde{\hat{x}_\theta}(t)|(\mathbb{I}_\theta^N(t)+\widetilde{\mathbb{J}}_\theta^N(t))] dt\Big)^{2}\],
            \end{aligned}
\end{equation*}
 where $\mathbb{J}_\theta^N(t):=\mathbb{I}_{\{|\breve{x}_\theta^\varepsilon(t)+\hat{x}_\theta(t)|\ge N\}}+\mathbb{I}_{\{|\breve{y}_\theta^\varepsilon(t)+\hat{y}_\theta(t)|\ge N\}}+\mathbb{I}_{\{|v_t|\ge N\}},$ and
 \begin{equation*}
 	\begin{aligned}
 		&\mathbb{I}_\theta^N(t):=\mathbb{I}_{\{|\breve{x}_\theta^\varepsilon(t)+\hat{x}_\theta(t)|\ge N\}}+\mathbb{I}_{\{|\breve{y}_\theta^\varepsilon(t)+\hat{y}_\theta(t)|\ge N\}}+\mathbb{I}_{\{|\breve{z}_\theta^\varepsilon(t)+\hat{z}_\theta(t)|\ge N\}}+\mathbb{I}_{\{|\breve{\zeta}_\theta^\varepsilon(t)+\hat{\zeta}_\theta(t)|\ge N\}}+\mathbb{I}_{\{|v_t|\ge N\}}.
 	\end{aligned}
 \end{equation*}
 By using \eqref{varsdelq} and H\"older's inequality, we get
\begin{equation*}
\begin{aligned}
&\mathbb{E}\[\Big( \displaystyle\int_0^T |\widetilde{\mathbb{E}}[(F^{1,\varepsilon}_\theta(t)-(\partial_{\nu}
f_\theta)_1(t,\bar{\Delta}_\theta(t);\widetilde{\bar{\vartheta}_\theta}(t)))\widetilde{\hat{x}_\theta}(t)]|dt\Big)^{2}\]\\
\leq~ &C(L,T,u,\bar{u})(\bar\omega(8N\varepsilon+C(L,T,u,\bar{u})\varepsilon))^2+C(L)\mathbb{E}\[\Big( \displaystyle\int_0^T\widetilde{\mathbb{E}}[|\widetilde{\hat{x}_\theta}(t)|(\mathbb{I}_\theta^N(t)+\widetilde{\mathbb{J}}_\theta^N(t))] dt\Big)^{2}\]\\
\leq ~&C(L,T,u,\bar{u})(\bar\omega(8N\varepsilon+C(L,T,u,\bar{u})\varepsilon))^2+C(L,T)\mathbb{E}\[\(\int_0^T\mathbb{E}[|{\hat{x}_\theta}(t)|]\mathbb{I}_\theta^N(t)dt\)^2\]\\
&+C(L,T)\(\int_0^T\mathbb{E}[|{\hat{x}_\theta}(t)|\mathbb{J}_\theta^N(t)]dt\)^2\\
\leq~&C(L,T,u,\bar{u})(\bar\omega(8N\varepsilon\!+\!C(L,T,u,\bar{u})\varepsilon))^2\!+\!C(L,T,p)\(\int_0^T\!\!\mathbb{E}[|{\hat{x}_\theta}(t)|^p]dt\)^\frac{2}{p}\(\mathbb{E}\[\int_0^T\!\!\mathbb{I}_\theta^N(t)dt\]\)^\frac{p-2}{p}\\
&+C(L,T,p)\(\mathbb{E}\[\(\int_0^T|{\hat{x}_\theta}(t)|^2dt\)^{\frac{p}{2}}\]\)^\frac{2}{p}\(\mathbb{E}\[\int_0^T\mathbb{J}_\theta^N(t)dt\]\)^\frac{p-2}{p}\\
\leq~ &C(L,T,p,u,\bar{u})\((\bar\omega(8N\varepsilon+C(L,T,u,\bar{u})\varepsilon))^2+\(\mathbb{E}\[\int_0^T\!\!\mathbb{I}_\theta^N(t)dt\]\)^\frac{p-2}{p}+\(\mathbb{E}\[\int_0^T\!\!\mathbb{J}_\theta^N(t)dt\]\)^\frac{p-2}{p}\)
\end{aligned}
\end{equation*}
\begin{equation*}
	\begin{aligned}
\le~&C(L,T,p,u,\bar{u})\Big( (\bar\omega(8N\varepsilon+C(L,T,u,\bar{u})\varepsilon))^2+N^\frac{2-p}{p}\\
&
\times\(\mathbb{E}\[\int_0^T\{|\breve{x}_\theta^\varepsilon(t)+\hat{x}_\theta(t)|+|\breve{y}_\theta^\varepsilon(t)+\hat{y}_\theta(t)|+|\breve{z}_\theta^\varepsilon(t)+\hat{z}_\theta(t)|+|\breve{\zeta}_\theta^\varepsilon(t)+\hat{\zeta}_\theta(t)|+|v_t|\}dt\]\)^\frac{p-2}{p}\Big)\\
\leq ~&C(L,T,p,u,\bar{u})\((\bar\omega(8N\varepsilon+C(L,T,u,\bar{u})\varepsilon))^2+N^\frac{2-p}{p}\),
\end{aligned}
\end{equation*}
for all $\theta\in\Theta.$ Hence,
\begin{equation*}
	\begin{aligned}
		&\sup_{\theta\in\Theta}\mathbb{E}\[\Big( \displaystyle\int_0^T |\widetilde{\mathbb{E}}[(F^{1,\varepsilon}_\theta(t)-(\partial_{\nu}
		f_\theta)_1(t,\bar{\Delta}_\theta(t);\widetilde{\bar{\vartheta}_\theta}(t)))\widetilde{\hat{x}_\theta}(t)]|dt\Big)^{2}\]\\
		\leq ~&C(L,T,p,u,\bar{u})\((\bar\omega(8N\varepsilon+C(L,T,u,\bar{u})\varepsilon))^2+N^\frac{2-p}{p}\)\to0,
	\end{aligned}
\end{equation*}
as first $\varepsilon\to 0$ and then $N\to \infty$.
Consequently, by combining \eqref{v-bsde-2}, \eqref{v-bsde-3} and \eqref{v-bsde-4}, we get the stated results. The proof is complete
now.
\end{proof}

\begin{lemma}\label{le3.4}
Assume that {\rm(H1)-(H3)} hold. Then,
\begin{equation*}
\lim\limits_{\varepsilon\rightarrow0}\sup\limits_{\theta\in \Theta} |\breve{m}_\theta^\varepsilon|=0,
\end{equation*}
where
$
\breve{m}_\theta^\varepsilon:=\displaystyle \frac{m^\varepsilon_\theta-\bar{m}_\theta}{\varepsilon}-\hat{m}_\theta,\
$
$m^\varepsilon$ and $\bar{m}_\theta$\ are the integrands of the cost functional associated with\ $u^\varepsilon$ and $\bar u$ respectively, and
\begin{equation*}
\begin{split}
    \hat{m}_\theta&:=\mathbb{E}\[\displaystyle\int_0^T\Big(\partial_x g_\theta(t,\bar{\Delta}_\theta(t))\hat{x}_\theta(t)+
\partial_y g_\theta(t,\bar{\Delta}_\theta(t))\hat{y}_\theta(t)+
\partial_z g_\theta(t,\bar{\Delta}_\theta(t))\hat{z}_\theta(t)\\
&\qquad
+\partial_\zeta g_\theta(t,\bar{\Delta}_\theta(t))\hat{\zeta}_\theta(t)+\partial_u g_\theta(t,\bar{\Delta}_\theta(t))v_t
+\widetilde{\mathbb{E}}[(\partial_{\nu} g_\theta)_1(t,\bar{\Delta}_\theta(t);\widetilde{\bar{\vartheta}_\theta}(t))\widetilde{\hat{x}_\theta}(t)]\\
&\qquad
+\widetilde{\mathbb{E}}[(\partial_{\nu} g_\theta)_2(t,\bar{\Delta}_\theta(t);\widetilde{\bar{\vartheta}_\theta}(t))\widetilde{\hat{y}_\theta}(t)]+\widetilde{\mathbb{E}}[(\partial_{\nu} g_\theta)_3(t,\bar{\Delta}_\theta(t);\widetilde{\bar{\vartheta}_\theta}(t))\widetilde{v}_t]\Big)dt\\
&\qquad
+\partial_x h_\theta(\bar{x}_\theta(T),\mathbb{P}_{\bar{x}_\theta(T)})\hat{x}_\theta(T)
+\widetilde{\mathbb{E}}[\partial_\mu h_\theta(\bar{x}_\theta(T),\mathbb{P}_{\bar{x}_\theta(T)};
\widetilde{\bar{x}_\theta}(T))\widetilde{\hat{x}_\theta}(T)]
+\partial_y\phi_\theta(\bar{y}_\theta(0))\hat{y}_\theta(0)\].
\end{split}
 \end{equation*}
\end{lemma}
\begin{proof}
From the definition of $\breve{m}_\theta^\varepsilon$ we obtain that
\begin{equation*}
\begin{split}
   \breve{m}_\theta^\varepsilon= \mathbb{E}\[\displaystyle\int_0^T\Big(&{A}^{\varepsilon}_\theta(t)\breve{x}_\theta^\varepsilon(t)
   + B^{\varepsilon}_\theta(t)\breve{y}_\theta^\varepsilon(t)+
              C^{\varepsilon}_\theta(t)\breve{z}_\theta^\varepsilon(t)
             + D^{\varepsilon}_\theta(t)
             \breve{\zeta}_\theta^\varepsilon(t)+\widetilde {\mathbb{E}}[ F^{1,\varepsilon}_\theta(t)\widetilde{\breve{x}_\theta^\varepsilon}(t)]\\
             &
             +\widetilde {\mathbb{E}}[{F}^{2,\varepsilon}_\theta(t)\widetilde{\breve{y}_\theta^\varepsilon}(t)]+
             H^\varepsilon_\theta(t)\Big)dt
           +J^{1,\varepsilon}_\theta+J^{2,\varepsilon}_\theta+I^{1,\varepsilon}_\theta+I^{2,\varepsilon}_\theta\],
\end{split}
 \end{equation*}
where $\breve{\zeta}_\theta^\varepsilon(t):=\int_{E_0}\breve{\zeta}_\theta^\varepsilon(t,e)r(e)\lambda(de)$ and
\begin{equation*}
             \begin{aligned}
             &J^{1,\varepsilon}_\theta:=\int_0^1 \partial_x h_\theta(x^{\ell,\varepsilon}_\theta(T),\mathbb{P}_{x^{\ell,\varepsilon}_\theta(T)})\breve{x}_\theta^\varepsilon(T)d\ell
            +\int_0^1 \widetilde {\mathbb{E}}[\partial_\mu h_\theta(x^{\ell,\varepsilon}_\theta(T),\mathbb{P}_{x^{\ell,\varepsilon}_\theta(T)};
            \widetilde{x^{\ell,\varepsilon}_\theta}(T))
            \widetilde{\breve{x}_\theta^\varepsilon}(T)]d\ell,\\
             &J^{2,\varepsilon}_\theta:=\displaystyle\int_0^1\{\partial_x h_\theta(x^{\ell,\varepsilon}_\theta(T),\mathbb{P}_{x^{\ell,\varepsilon}_\theta(T)})-\partial_x h_\theta(\bar{x}_\theta(T),\mathbb{P}_{\bar{x}_\theta(T)})\}\hat{x}_\theta(T) d\ell
            \\
            & \qquad\qquad+\displaystyle\int_0^1
            \widetilde {\mathbb{E}}[\{ \partial_\mu h_\theta(x^{\ell,\varepsilon}_\theta(T),\mathbb{P}_{x^{\ell,\varepsilon}_\theta(T)};
            \widetilde{x^{\ell,\varepsilon}_\theta}(T))
            -\partial_\mu h_\theta(\bar{x}_\theta(T),\mathbb{P}_{\bar{x}_\theta(T)};
            \widetilde{\bar{x}_\theta}(T))\}\widetilde{\hat{x}_\theta}(T)]d\ell,\\
            &I^{1,\varepsilon}_\theta:=\displaystyle\int_0^1  \partial_y \phi_\theta(y^{\ell,\varepsilon}_\theta(0))
            \breve{y}_\theta^\varepsilon(0) d\ell,\,
            I^{2,\varepsilon}_\theta:=\displaystyle\int_0^1 \{\partial_y \phi_\theta(y^{\ell,\varepsilon}_\theta(0))
             -\partial_y \phi_\theta(\bar{y}_\theta(0))\}\hat{y}_\theta(0) d\ell ,\\
             &A^{\varepsilon}_\theta(t):=\displaystyle\int_0^1 \partial_x g_\theta(t,\Delta^{\ell,\varepsilon}_\theta(t))d\ell,\ B^{\varepsilon}_\theta(t):=\displaystyle\int_0^1 \partial_y g_\theta(t,\Delta^{\ell,\varepsilon}_\theta(t))d\ell,\ C^{\varepsilon}_\theta(t):=\displaystyle\int_0^1 \partial_z g_\theta(t,\Delta^{\ell,\varepsilon}_\theta(t))d\ell,\\
            &D^{\varepsilon}_\theta(t):=\displaystyle\int_0^1 \partial_{\zeta} g_\theta(t,\Delta^{\ell,\varepsilon}_\theta(t))d\ell,\
            F^{j,\varepsilon}_\theta(t):=\displaystyle\int_0^1 (\partial_{\nu} g_\theta)_j(t,\Delta^{\ell,\varepsilon}_\theta(t);\widetilde{\vartheta^{\ell,\varepsilon}_\theta}(t))d\ell,~j=1,2,3,\\
            \end{aligned}
\end{equation*}
\begin{equation*}
             \begin{aligned}
            &H^\varepsilon_\theta(t):=\displaystyle\int_0^1 (\partial_u g_\theta(t,\Delta^{\ell,\varepsilon}_\theta(t))-\partial_u g_\theta(t,\bar{\Delta}_\theta(t)))v_td\ell+[A^{\varepsilon}_\theta(t)-\partial_x g_\theta(t,\bar{\Delta}_\theta(t))]\hat{x}_\theta(t)\\
            &\quad\qquad
            +[B^{\varepsilon}_\theta(t)\!-\!\partial_y g_\theta(t,\bar{\Delta}_\theta(t))]\hat{y}_\theta(t)
            \!+\![C^{\varepsilon}_\theta(t)\!-\!\partial_z g_\theta(t,\bar{\Delta}_\theta(t))]\hat{z}_\theta(t)
            \!+\![D^{\varepsilon}_\theta(t)\!-\!\partial_{\zeta} g_\theta(t,\bar{\Delta}_\theta(t))]\hat{\zeta}_\theta(t)\\
            &\quad\qquad
            +\widetilde {\mathbb{E}}[(F^{1,\varepsilon}_\theta(t)-(\partial_{\nu} g_\theta)_1(t,\bar{\Delta}_\theta(t);\widetilde{\bar{\vartheta}_\theta}(t)))\widetilde{\hat{x}_\theta}(t)]
            +\widetilde {\mathbb{E}}[(F^{2,\varepsilon}_\theta(t)-(\partial_{\nu} g_\theta)_2(t,\bar{\Delta}_\theta(t);\widetilde{\bar{\vartheta}_\theta}(t)))
            \widetilde{\hat{y}_\theta}(t)]\\
            &\quad\qquad
            +\widetilde {\mathbb{E}}[(F^{3,\varepsilon}_\theta(t)-(\partial_{\nu} g_\theta)_3(t,\bar{\Delta}_\theta(t);\widetilde{\bar{\vartheta}_\theta}(t)))\widetilde{v}_t].
\end{aligned}
\end{equation*}
Thanks to (H2), we deduce that
\begin{equation*}
\begin{aligned}
|D^{\varepsilon}_\theta(t)|\leq \int_0^1|\partial_\zeta g_\theta(t,\Delta_\theta^{\ell,\varepsilon}(t))|d\ell
\le C(L)\Lambda_\theta(t),
\end{aligned}
\end{equation*}
where
\begin{equation*}
\begin{aligned}
\Lambda_\theta(t)&:=1+|\bar{x}_\theta(t)|
               +|{x}_\theta^\varepsilon(t)|+|\bar{y}_\theta(t)|
               +|{y}_\theta^\varepsilon(t)|+|u_t|+|\bar{u}_t|
               \\
               &\quad
               +\big(\mathbb{E}[|\bar{x}_\theta(t)|^2
               +|{x}_\theta^\varepsilon(t)|^2+|\bar{y}_\theta(t)|^2
               +|{y}_\theta^\varepsilon(t)|^2
               +|u_t|^2+|\bar{u}_t|^2]\big)^\frac{1}{2}.
\end{aligned}
\end{equation*}
This together with Lemmas \ref{le3.1} and \ref{le3.3} implies that
\begin{equation*}
\begin{aligned}
&\sup_{\theta\in\Theta}\mathbb{E}\[\int_0^T|D^{\varepsilon}_\theta(t)\breve{\zeta}^{\varepsilon}_\theta(t)|dt\]
\le\sup_{\theta\in\Theta}\(\mathbb{E}\[\int_0^T|D^{\varepsilon}_\theta(t)|^2dt\]\)^\frac{1}{2}\sup_{\theta\in\Theta}\(\mathbb{E}\[\int_0^T|\breve{\zeta}^{\varepsilon}_\theta(t)|^2dt\]\)^\frac{1}{2}\\
\le~& C(L)\sup_{\theta\in\Theta}\(\mathbb{E}\[\int_0^T|\Lambda_\theta(t)|^2dt\]\)^\frac{1}{2}\sup_{\theta\in\Theta}\(\mathbb{E}\[\int_0^T\int_{E_0}|\breve{\zeta}^{\varepsilon}_\theta(t,e)|^2\lambda(de)dt\]\)^\frac{1}{2}\\
\le~& C(L,T,u,\bar{u})\sup_{\theta\in\Theta}\(\mathbb{E}\[\int_0^T\int_{E_0}|\breve{\zeta}^{\varepsilon}_\theta(t,e)|^2\lambda(de)dt\]\)^\frac{1}{2}\to 0,\ \ \text{as\ }\varepsilon\to 0.
\end{aligned}
\end{equation*}
By a similar argument, we also obtain that
\begin{equation}\label{v-cost-1}
\begin{split}
   \lim\limits_{\varepsilon\rightarrow0}\sup\limits_{\theta\in \Theta} \mathbb{E}\[\int_0^T\Big|&{A}^{\varepsilon}_\theta(t)\breve{x}_\theta^\varepsilon(t)
   + B^{\varepsilon}_\theta(t)\breve{y}_\theta^\varepsilon(t)+
              C^{\varepsilon}_\theta(t)\breve{z}_\theta^\varepsilon(t)
             + D^{\varepsilon}_\theta(t)
             \breve{\zeta}_\theta^\varepsilon(t)\\
             &+\widetilde {\mathbb{E}}[ F^{1,\varepsilon}_\theta(t)\widetilde{\breve{x}_\theta^\varepsilon}(t)+{F}^{2,\varepsilon}_\theta(t)\widetilde{\breve{y}_\theta^\varepsilon}(t)]\Big|dt
           +|J^{1,\varepsilon}_\theta|+|I^{1,\varepsilon}_\theta|\]=0.
\end{split}
 \end{equation}
Next, we prove
\begin{equation}\label{v-cost-2}
\lim\limits_{\varepsilon\rightarrow0}\sup\limits_{\theta\in \Theta} {\mathbb{E}}\[|J^{2,\varepsilon}_\theta|+|I^{2,\varepsilon}_\theta|+\int_0^T
|H^\varepsilon_\theta(t)|dt\]=0.
\end{equation}
It suffices to show that
\begin{equation*}
\lim_{\varepsilon\rightarrow0}\sup_{\theta\in \Theta} \mathbb{E}\[
             \int_0^T |\widetilde {\mathbb{E}}[(F^{1,\varepsilon}_\theta(t)-(\partial_{\nu} g_\theta)_1(t,\bar{\Delta}_\theta(t);\widetilde{\bar{\vartheta}_\theta}(t)))\widetilde{\hat{x}_\theta}(t)]|dt\]=0,
\end{equation*}
since the proof for the other terms is analogous.
By a similar argument as that used for the proof of \eqref{v-bsde-5}, we get
\begin{equation}\label{v-cost-3}
\begin{aligned}
&\sup_{\theta\in\Theta}\mathbb{E}\[\int_0^T|\widetilde{\mathbb{E}}[(F^{1,\varepsilon}_\theta(t)-(\partial_\nu g_\theta)_1(t,\bar{\Delta}_\theta(t);\widetilde{\bar{\vartheta}_\theta}(t)))\widetilde{\hat{x}_\theta}(t)]|dt\]\\
\leq~&\sup_{\theta\in\Theta}\bigg\{\bar\omega(8N\varepsilon+C(L,T,u,\bar{u})\varepsilon)\int_0^T\!\!\mathbb{E}[|\hat{x}_\theta(t)|]dt
\!+\!C(L)\mathbb{E}\[\int_0^T\!\widetilde{\mathbb{E}}[\Lambda_\theta(t)
|\widetilde{\hat{x}_\theta}(t)|(\mathbb{I}^N_\theta(t)+\widetilde{\mathbb{J}}^N_\theta(t))] dt\]\bigg\}\\
\leq~&C(L,T,u,\bar{u})\bar\omega(8N\varepsilon+C(L,T,u,\bar{u})\varepsilon)
+C(L)\sup_{\theta\in\Theta}\mathbb{E}\[\int_0^T\mathbb{E}[|\hat{x}_\theta(t)|]\Lambda_\theta(t)\mathbb{I}^N_\theta(t)dt\]\\
&+C(L)\sup_{\theta\in\Theta}\mathbb{E}\[\int_0^T\mathbb{E}[|\hat{x}_\theta(t)|\mathbb{J}^N_\theta(t)]\Lambda_\theta(t)dt\],
\end{aligned}
\end{equation}
where $\mathbb{I}_\theta^N(t)$ and ${\mathbb{J}}_\theta^N(t)$ are defined in Lemma \ref{le3.3}.
Note that
\begin{equation*}
\begin{aligned}
&\sup_{\theta\in\Theta}\mathbb{E}\[\int_0^T\mathbb{E}[|\hat{x}_\theta(t)|]\Lambda_\theta(t)I^N_\theta(t)dt\]
\le{C}(L,T,u,\bar{u})\sup_{\theta\in\Theta}\(\mathbb{E}\[\int_0^T|\Lambda_\theta(t)|^2\mathbb{I}^N_\theta(t)dt\]\)^\frac{1}{2}\\
\le~&{C}(L,T,p,u,\bar{u})\sup_{\theta\in\Theta}\(\mathbb{E}\[\int_0^T|\Lambda_\theta(t)|^pdt\]\)^\frac{1}{p}\(\mathbb{E}\[\int_0^T\mathbb{I}^N_\theta(t)dt\]\)^\frac{p-2}{2p}
\le {C}(L,T,p,u,\bar{u})N^{\frac{2-p}{2p}},
\end{aligned}
\end{equation*}
and
\begin{equation*}
	\begin{aligned}
		&\sup_{\theta\in\Theta}\mathbb{E}\[\int_0^T\mathbb{E}[|\hat{x}_\theta(t)|\mathbb{J}^N_\theta(t)]\Lambda_\theta(t)dt\]
		\le\sup_{\theta\in\Theta}\mathbb{E}\[\int_0^T(\mathbb{E}[|\hat{x}_\theta(t)|^2])^\frac{1}{2}
		(\mathbb{E}[|\mathbb{J}^N_\theta(t)|^2])^\frac{1}{2}\Lambda_\theta(t)dt\]\\
		\le~&{C}(L,T,u,\bar{u})\sup_{\theta\in\Theta}\(\mathbb{E}\[\int_0^T|\Lambda_\theta(t)|^2\mathbb{E}[\mathbb{J}^N_\theta(t)]dt\]\)^\frac{1}{2}\\
		\le~&{C}(L,T,p,u,\bar{u})\sup_{\theta\in\Theta}\(\mathbb{E}\[\int_0^T|\Lambda_\theta(t)|^pdt\]\)^\frac{1}{p}\(\mathbb{E}\[\int_0^T\mathbb{J}^N_\theta(t)dt\]\)^\frac{p-2}{2p}
		\le {C}(L,T,p,u,\bar{u})N^{\frac{2-p}{2p}}.
	\end{aligned}
\end{equation*}
These together with  \eqref{v-cost-3} implies that
\begin{equation*}
	\begin{aligned}
&\sup_{\theta\in\Theta}\mathbb{E}\[\int_0^T|\widetilde{\mathbb{E}}[(F^{1,\varepsilon}_\theta(t)-(\partial_\nu g_\theta)_1(t,\bar{\Delta}_\theta(t);\widetilde{\bar{\vartheta}_\theta}(t)))\widetilde{\hat{x}_\theta}(t)]|dt\]\\
\leq~& C(L,T,p,u,\bar{u})\big(\bar\omega(8N\varepsilon+C(L,T,u,\bar{u})\varepsilon)
+N^{\frac{2-p}{2p}}\big).
\end{aligned}
\end{equation*}
Letting in the above inequality first $\varepsilon\to 0$ and then $N\to \infty,$ we  get the stated result. The proof is complete
now.
\end{proof}
\subsection{Variational inequality.}
In order to obtain the variational inequality, we first
introduce the following subset of $\mathcal{Q}$ (Recall (H5)): For every $u\in\mathcal{U}[0,T],$  we set
\begin{equation}\label{weak}
\mathcal{Q}^u:=\{ \mathbb{Q}\in\mathcal{Q}\ |J(u)= \displaystyle\int_\Theta m_\theta \mathbb{Q}(d\theta)\}.
\end{equation}

\begin{lemma}\label{le3.5}
Assume that {\rm(H1)}, {\rm(H2)}, {\rm(H4)} and {\rm(H5)} hold. Then, for every $u\in \mathcal{U}[0,T]$, the set $\mathcal{Q}^u\neq\emptyset$ is convex, and weakly compact.
\end{lemma}
\begin{proof}
Let $u\in\mathcal{U}[0,T]$ be arbitrarily fixed. From the definition of $J(u)$ we see that  there exists a sequence $\{\mathbb{Q}^N\}^{\infty}_{N=1}\subset\mathcal{Q}$ such that
\begin{equation*}
J(u)-\frac{1}{N}\le \displaystyle\int_\Theta m_\theta \mathbb{Q}^N(d\theta)\le J(u).
\end{equation*}
Note that $\mathcal{Q}$ is weakly compact. This allows us to find a subsequence $\{\mathbb{Q}^{N_k}\}^{\infty}_{k=1}$ such that $\mathbb{Q}^{N_k}$ converges weakly to some $\mathbb{Q}^u\in\mathcal{Q}$, as $k\to\infty.$ With the help of Lemma \ref{leB.2}, we obtain that
\begin{equation*}
	J(u)\ge\displaystyle\int_\Theta m_\theta \mathbb{Q}^u(d\theta)
	=\lim_{k\rightarrow\infty} \displaystyle\int_\Theta m_\theta \mathbb{Q}^{N_k}(d\theta)\ge\lim_{k\rightarrow\infty}\(J(u)-\frac{1}{N_k}\)
	=J(u),
\end{equation*}
which implies $\mathcal{Q}^u\neq\emptyset.$ On the other hand, by the definition $\mathcal{Q}^u$, we obtain that $\mathcal{Q}^u$ is  a closed subset of $\mathcal{Q}.$ Recall that $\mathcal{Q}$ is weakly compact. Hence, also
$\mathcal{Q}^u$ is weakly compact.
Finally, it is easy to check that $\mathcal{Q}^u$ is convex, which completes the proof.
\end{proof}

\begin{lemma}\label{le3.6}
Assume that {\rm(H1)-(H5)} hold. Then, for all $u\in \mathcal{U}[0,T],$ there exists  $\overline{\mathbb{Q}}^{u}\in \mathcal{Q}^{\bar{u}}$ such that
\begin{equation}\label{lim}
\lim_{\varepsilon\downarrow0}\frac{J(u^\varepsilon)-J(\bar{u})}{\varepsilon}=\sup_{\mathbb{Q}\in\mathcal{Q}^{\bar{u}}}
\displaystyle\int_\Theta \hat{m}_\theta \mathbb{Q}(d\theta)=\displaystyle\int_\Theta \hat{m}_\theta \overline{\mathbb{Q}}^{u}(d\theta).
\end{equation}
\end{lemma}
\begin{proof}
Let $\mathbb{Q}\in \mathcal{Q}^{\bar{u}}$, and $\varepsilon\in[0,1].$ By the definition of $J(u)$,  it follows that
\begin{equation*}
J(u^\varepsilon)=\sup_{\mathbb{Q}\in\mathcal{Q}}
\displaystyle\int_\Theta m^\varepsilon_\theta \mathbb{Q}(d\theta)\ge\displaystyle\int_\Theta m^\varepsilon_\theta \mathbb{Q}(d\theta).
\end{equation*}
On the other hand,
$
J(\bar{u})=\displaystyle\int_\Theta \bar{m}_\theta \mathbb{Q}(d\theta).
$
Thus,
\begin{equation*}
\frac{J(u^\varepsilon)-J(\bar{u})}{\varepsilon}\ge\displaystyle\int_\Theta\frac{ m^\varepsilon_\theta-\bar{m}_\theta}{\varepsilon} {\mathbb{Q}}(d\theta)= \displaystyle\int_\Theta(\breve{m}^\varepsilon_\theta+\hat{m}_\theta) \mathbb{Q}(d\theta).
\end{equation*}
From Lemma \ref{le3.4} we see that
\begin{equation}\label{llim}
             \begin{aligned}
             \underset{\varepsilon \downarrow0}{\lim \inf}\frac{J(u^\varepsilon)-J(\bar{u})}{\varepsilon}
             \ge \displaystyle\int_\Theta \underset{\varepsilon \downarrow0}{\lim \inf}\breve{m}^\varepsilon_\theta \mathbb{Q}(d\theta)+
             \displaystyle\int_\Theta\hat{m}_\theta \mathbb{Q}(d\theta)
             = \displaystyle\int_\Theta\hat{m}_\theta\mathbb{Q}(d\theta),
            \end{aligned}
\end{equation}
for all $\mathbb{Q}\in \mathcal{Q}^{\bar{u}}.$
Next, give any $u\in\mathcal{U}[0,T]$, we let $\varepsilon_k\downarrow0$ and $(u^{\varepsilon_k})_{k\geq 1}\subset\mathcal{U}[0,T]$ be such that
\begin{equation*}
\begin{aligned}
\underset{\varepsilon \downarrow0}{\lim \sup}\frac{J(u^{\varepsilon}
)-J(\bar{u})}{\varepsilon}=\lim_{k\rightarrow \infty}\frac{J(u^{\varepsilon
_{k}})-J(\bar{u})}{\varepsilon_{k}}.
\end{aligned}
 \end{equation*}
Then, as $\mathcal{Q}^{u^{\varepsilon_k}}\neq\emptyset$, we can choose $\mathbb{Q}^k\in\mathcal{Q}^{u^{\varepsilon_k}}$. As $\mathcal{Q}$ is weakly compact, for a suitable subsequence, again denoted by $u^{\varepsilon_k}$ and $\mathbb{Q}^k$, $k\geq 1$, we have the existence of some $\overline{\mathbb{Q}}^u$ such that $\mathbb{Q}^k\rightarrow\overline{\mathbb{Q}}^u$ weakly. Note that, for all $k\geq 1$,
\begin{equation*}
J(u^{\varepsilon_{k}})=\displaystyle\int_\Theta {m}^{\varepsilon_{k}}_\theta \mathbb{Q}^{k}(d\theta)~\text{ and }
J(\bar{u})=\sup_{\mathbb{Q}\in\mathcal{Q}}
\displaystyle\int_\Theta \bar{m}_\theta \mathbb{Q}(d\theta)\ge\displaystyle\int_\Theta \bar{m}_\theta \mathbb{Q}^{k}(d\theta).
\end{equation*}
Hence,
\begin{equation*}
\frac{J(u^{\varepsilon_k})-J(\bar{u})}{\varepsilon_k}\le\displaystyle\int_\Theta\frac{ m^{\varepsilon_k}_\theta-\bar{m}_\theta}{\varepsilon_k} \mathbb{Q}^{k}(d\theta)= \displaystyle\int_\Theta(\breve{m}^{\varepsilon_k}_\theta+\hat{m}_\theta) \mathbb{Q}^{k}(d\theta).
\end{equation*} Thanks to the Lemmas \ref{le3.4} and \ref{leB.4}, we see that
\begin{equation}\label{ulim}
             \begin{aligned}
             \underset{\varepsilon \downarrow0}{\lim \sup}\frac{J(u^\varepsilon)-J(\bar{u})}{\varepsilon}
             \le \lim_{k\to\infty} \bigg(\sup_{\theta\in\Theta}|\breve{m}^{\varepsilon_k}_\theta|
             +\displaystyle\int_\Theta\hat{m}_\theta \mathbb{Q}^{k}(d\theta)\bigg)
             =\displaystyle\int_\Theta\hat{m}_\theta \overline{\mathbb{Q}}^{u}(d\theta).
            \end{aligned}
\end{equation}
We claim that $\overline{\mathbb{Q}}^{u}\in\mathcal{Q}^{\bar{u}}.$ Indeed, as $m^\varepsilon_\theta-\bar{m}_\theta=\varepsilon(\breve{m}^{\varepsilon}_\theta+\hat{m}_\theta),$ we deduce with help of the Lemmas \ref{le3.4} and \ref{leB.4} that
\begin{equation*}
\lim_{\varepsilon\rightarrow0}\sup_{\theta\in\Theta}|m^\varepsilon_\theta-\bar{m}_\theta|
=\lim_{\varepsilon\rightarrow0}\sup_{\theta\in\Theta}\varepsilon|\breve{m}^{\varepsilon}_\theta+\hat{m}_\theta|=0,
\end{equation*}
and
\begin{equation*}
\lim_{k\to\infty}\displaystyle\int_\Theta |m^{\varepsilon_k}_\theta-\bar{m}_\theta| \mathbb{Q}^{k}(d\theta)\le\lim_{k\to\infty}\sup_{\theta\in\Theta}|m^{\varepsilon_k}_\theta-\bar{m}_\theta|=0.
\end{equation*}
Hence, it follows from the definition of
$J(u)$ and Lemma \ref{leB.2} that
\begin{equation*}
             \begin{aligned}
             \lim_{k\to\infty}|J(u^{\varepsilon_k})-J(\bar{u})|
             \le\lim_{k\to\infty}\sup_{\mathbb{Q}\in\mathcal{Q}}\displaystyle\int_\Theta |m^{\varepsilon_k}_\theta-\bar{m}_\theta| \mathbb{Q}(d\theta)
             \le \lim_{k\to\infty}\sup_{\theta\in\Theta}|m^{\varepsilon_k}_\theta-\bar{m}_\theta|=0,
            \end{aligned}
\end{equation*}
and
\begin{equation*}
             \begin{aligned}
             J(\bar{u})=\lim_{k\to\infty}J(u^{\varepsilon_k})=\lim_{k\to\infty}\displaystyle\int_\Theta m^{\varepsilon_k}_\theta \mathbb{Q}^{k}(d\theta)=\lim_{k\to\infty}\displaystyle\int_\Theta \bar{m}_\theta \mathbb{Q}^{k}(d\theta)=\displaystyle\int_\Theta \bar{m}_\theta\overline{\mathbb{Q}}^{u}(d\theta),
            \end{aligned}
\end{equation*}
 which together with the definition of $\mathcal{Q}^{\bar{u}}$ implies  that $\overline{\mathbb{Q}}^{u}\in\mathcal{Q}^{\bar{u}}.$ Thus, from \eqref{ulim} we see that
\begin{equation}\label{ulim-2}
             \begin{aligned}
             \underset{\varepsilon \downarrow0}{\lim \sup}\frac{J(u^\varepsilon)-J(\bar{u})}{\varepsilon}
             \le \displaystyle\int_\Theta\hat{m}_\theta \overline{\mathbb{Q}}^{u}(d\theta)
             \le\sup_{\mathbb{Q}\in\mathcal{Q}^{\bar{u}}}\int_\Theta \hat{m}_\theta \mathbb{Q}(d\theta).
            \end{aligned}
\end{equation}
Consequently, by putting the inequalities \eqref{llim} and \eqref{ulim-2} together, we  get  the stated result.
\end{proof}

\begin{theorem}\label{th3.1}
Assume that {\rm(H1)-(H5)} hold. Then, there exists a probability $\overline{\mathbb{Q}}\in\mathcal{Q}^{\bar{u}}$\ such that
 \begin{equation}\label{var1}
\begin{aligned}
\inf_{\alpha\in \mathcal{U}[0,T]}\displaystyle\int_\Theta \hat{m}^\alpha_\theta\overline{\mathbb{Q}}(d\theta)\ge 0.
\end{aligned}
\end{equation}
\end{theorem}
\begin{proof}
We denote by $(\hat{x}^{\alpha}_\theta,\hat{y}^{\alpha}_\theta,\hat{z}^{\alpha}_\theta,\hat{\zeta}^{\alpha}_\theta)$ the solution to the variational equations \eqref{varsde} and \eqref{varbsde} corresponding to the admissible control $\alpha\in\mathcal{U}[0,T]$.
By Lemma \ref{le3.6} we have
\begin{equation*}
\sup_{\mathbb{Q}\in\mathcal{Q}^{\bar{u}}}
\displaystyle\int_\Theta \hat{m}^{\alpha}_\theta \mathbb{Q}(d\theta)=\lim_{\varepsilon\rightarrow0}\frac{J(u^\varepsilon)-J(\bar{u})}{\varepsilon}\ge 0,
\end{equation*}
for all $\alpha\in\mathcal{U}[0,T],$ which implies that
\begin{equation*}
\inf_{\alpha\in \mathcal{U}[0,T]}\sup_{\mathbb{Q}\in\mathcal{Q}^{\bar{u}}}
\displaystyle\int_\Theta \hat{m}^\alpha_\theta\mathbb{Q}(d\theta)\ge 0.
\end{equation*}
It is easy to check that $\int_\Theta \hat{m}^{\alpha}_\theta\mathbb{Q}(d\theta)$ is  affine in $\mathbb{Q}$ over $\mathcal{Q}^{\bar{u}}$ and affine in $\alpha$ over $\mathcal{U}[0,T].$  Moreover, by using the Theorems \ref{thA.1} and \ref{thA.2}, a direct computation yields
that
\begin{equation*}
             \begin{aligned}
             \mathbb{E}\[ \sup_{0\le t\le T}|\hat{x}_\theta^{\alpha}(t)-\hat{x}_\theta^{\alpha'}(t)|^2 \bigg]
             \le C(L,T,\bar{u})\mathbb{E}\bigg[\displaystyle\int_0^T    |\alpha(t)-\alpha'(t)|^2  dt \],
            \end{aligned}
\end{equation*}
\begin{equation*}
             \begin{aligned}
             &\mathbb{E}\[ \sup_{0\le t\le T}|\hat{y}_\theta^\alpha(t)-\hat{y}_\theta^{\alpha'}(t)|^2+\displaystyle\int_0^T |\hat{z}_\theta^\alpha(t)-\hat{z}_\theta^{\alpha'}(t)|^2 dt+\displaystyle\int_0^T \int_{E_0}|\hat{\zeta}_\theta^\alpha(t,e)-\hat{\zeta}_\theta^{\alpha'}(t,e)|^2\lambda(de)dt\]\\
             \le~& C(L,T,\bar{u})\mathbb{E}\[\displaystyle\int_0^T    |\alpha(t)-\alpha'(t)|^2  dt \],~\alpha,~\alpha'\in\mathcal{U}[0,T],
            \end{aligned}
\end{equation*}
for all $\theta\in\Theta.$
Recalling the definition of $\hat{m}_\theta^\alpha$, we deduce that
\begin{equation*}
             \begin{aligned}
             |\hat{m}_\theta^\alpha-\hat{m}_\theta^{\alpha'}|
             \le C(L,T,\bar{u},x_0)\mathbb{E}\[\displaystyle\int_0^T|\alpha(t)-\alpha'(t)|^2  dt \]^{\frac{1}{2}},
            \end{aligned}
\end{equation*}
for all $\theta\in\Theta,$
which proves that  $\alpha\longrightarrow\int_\Theta \hat{m}_\theta^\alpha \mathbb{Q}(d\theta) $ is continuous. On the other hand, from Lemma \ref{le3.5} we see that $\mathcal{Q}^{\bar{u}}$ is weakly compact and convex. Hence, it follows from  Sion's minimax theorem  that
\begin{equation*}
\sup_{\mathbb{Q}\in\mathcal{Q}^{\bar{u}}}\inf_{\alpha\in \mathcal{U}[0,T]}
\displaystyle\int_\Theta \hat{m}^\alpha_\theta \mathbb{Q}(d\theta)=\inf_{\alpha\in \mathcal{U}[0,T]}\sup_{\mathbb{Q}\in\mathcal{Q}^{\bar{u}}}
\displaystyle\int_\Theta \hat{m}^\alpha_\theta \mathbb{Q}(d\theta)\ge 0.
\end{equation*}
Then, for every $\varepsilon>0,$ there exists a probability $\mathbb{Q}^\varepsilon\in\mathbb{Q}^{\bar{u}}$ such that
$
\inf\limits_{\alpha\in \mathcal{U}[0,T]}
\displaystyle\int_\Theta \hat{m}^\alpha_\theta \mathbb{Q}^\varepsilon(d\theta)\ge-\varepsilon.
$
Thanks to the weak compactness of $\mathcal{Q}^{\bar{u}}$,
we can find a subsequence $\{\mathbb{Q}^{\varepsilon_k}\}$ that converges weakly to some $\overline{\mathbb{Q}}\in\mathcal{Q}^{\bar{u}}$, as $\varepsilon_k\to0.$  Thus, for every $\alpha\in \mathcal{U}[0,T],$
\begin{equation*}
\displaystyle\int_\Theta \hat{m}^\alpha_\theta \overline{\mathbb{Q}}(d\theta)
=\lim_{\varepsilon_k\to 0}\displaystyle\int_\Theta \hat{m}^\alpha_\theta \mathbb{Q}^{\varepsilon_k}(d\theta)
\ge \lim_{\varepsilon_k\to 0}\inf_{\alpha\in \mathcal{U}[0,T]}
\displaystyle\int_\Theta \hat{m}^\alpha_\theta \mathbb{Q}^{\varepsilon_k}(d\theta)\ge0,
\end{equation*}
which completes the proof.
\end{proof}
\subsection{Maximum principle.}
We introduce the  following adjoint equations: for every $\theta\in \Theta,$
\begin{equation}\label{adj-f}
	\left\{
	\begin{aligned}
		{d}K_\theta(t)&=\Big\{\partial_y f_\theta(t,\bar{\Delta}_\theta(t))K_\theta(t)+ \widetilde{\mathbb{E}}[(\partial_{\nu} f_\theta)_2(t,\widetilde{\bar{\Delta}_\theta}(t);\bar\vartheta_{\theta}(t))\widetilde{K_\theta}(t)]
		-\partial_y g_\theta(t,\bar{\Delta}_\theta(t))\\
		&~
		-\widetilde{\mathbb{E}}[(\partial_{\nu} g_\theta)_2(t,\widetilde{\bar{\Delta}_\theta}(t);\bar\vartheta_{\theta}(t))]
		\Big\}dt+\Big\{\partial_z f_\theta(t,\bar{\Delta}_\theta(t))K_\theta(t)-\partial_z g_\theta(t,\bar{\Delta}_\theta(t))\Big\}dW_t\\
		& ~
		+\displaystyle\int_{E_0} r(e)\Big\{\partial_\zeta f_\theta(t,\bar{\Delta}_\theta(t_-))K_\theta(t_-)
		-\partial_\zeta g_\theta(t,\bar{\Delta}_\theta(t_-))
		\Big\}{N_\lambda}(dt,de),~t\in[0,T],\\
		K_\theta(0)&=-\partial_y \phi_\theta(\bar{y}_\theta(0)),
	\end{aligned}
	\right.
\end{equation}
\begin{equation}\label{adj-b}
\left\{
             \begin{aligned}
            d\Psi_\theta(t)&=-\Big\{\partial_x b_\theta(t,\bar{\delta}_\theta(t))\Psi_\theta(t)+\widetilde{\mathbb{E}}[(\partial_{\mu} b_\theta)_1(t,\widetilde{\bar{\delta}_\theta}(t);
            \bar\pi_{\theta}(t))\widetilde{\Psi_\theta}(t)] +\partial_x \sigma_\theta(t,\bar{\delta}_\theta(t))Q_\theta(t)\\
           &~
           +\widetilde{\mathbb{E}}[(\partial_{\mu} \sigma_\theta)_1(t,\widetilde{\bar{\delta}_\theta}(t);\bar\pi_{\theta}(t))\widetilde{Q_\theta}(t)]
            -\widetilde{\mathbb{E}}[(\partial_{\nu} f_\theta)_1(t,\widetilde{\bar{\Delta}_\theta}(t);\bar\vartheta_{\theta}(t))\widetilde{K_\theta}(t)]\\
            & ~
            -\partial_x f_\theta(t,\bar{\Delta}_\theta(t))K_\theta(t)
            +\partial_x g_\theta(t,\bar{\Delta}_\theta(t))+\widetilde{\mathbb{E}}[(\partial_{\nu} g_\theta)_1(t,\widetilde{\bar{\Delta}_\theta}(t);\bar\vartheta_{\theta}(t))]\\
            &~
            +\displaystyle\int_{E_0}
            (\partial_x \gamma_\theta(t,\bar{\delta}_\theta(t),e)R_\theta(t,e)+\widetilde{\mathbb{E}}[(\partial_{\mu} \gamma_\theta)_1(t,\widetilde{\bar{\delta}_\theta}(t),e;
            \bar\pi_{\theta}(t))\widetilde{R}_\theta(t,e)])\lambda(de)
            \Big\}dt\\
            &~
            +Q_\theta(t)dW_t+\displaystyle\int_{E_0}R_\theta(t,e){
            	N_\lambda}(dt,de),~t\in[0,T],\\
             \Psi_\theta(T)&=- \partial_x \varphi_\theta(\bar{x}_\theta(T),\mathbb{P}_{\bar{x}_\theta(T)})K_\theta(T)
            -\widetilde{\mathbb{E}}[\partial_\mu\varphi_\theta(\widetilde{\bar{x}_\theta}(T),
            {\mathbb{P}}_{{\bar{x}}_\theta(T)};
            \bar{x}_\theta(T))\widetilde{K_\theta}(T)]\\
            & ~
            +\partial_x h_\theta(\bar{x}_\theta(T),\mathbb{P}_{\bar{x}_\theta(T)})+\widetilde{\mathbb{E}}[\partial_\mu
            h_\theta(\widetilde{\bar{x}_\theta}(T),
            {\mathbb{P}}_{{\bar{x}}_\theta(T)};\bar{x}_\theta(T))],
            \end{aligned}
 \right.
\end{equation}
where $\bar{\Delta}_\theta(t_-):=(\bar{x}_\theta(t_-),\bar{y}_\theta(t_-),\bar{z}_\theta(t),\bar{\zeta}_\theta(t),\bar{u}_t,\mathbb{P}_{\bar\vartheta_\theta(t)}).$
Under the assumptions {(H1)}{-}{(H2)}, it is easy to check that  adjoint equations \eqref{adj-f}-\eqref{adj-b}  admits a unique solution $(K_\theta,\Psi_\theta,Q_\theta,R_\theta)\in\mathcal{S}_{\mathbb{F}}^{p}(0,T)\times
\mathcal{S}_{\mathbb{F}}^{p}(0,T)
\times\mathcal{H}_{\mathbb{F}}^{p}(0,T) \times\mathcal{K}_{\lambda}^{p}(0,T)$. Moreover, it follows that, for all  $q\in[2,p],~ \theta\in\Theta$,
\begin{equation}\label{adjfbsdelq}
\begin{aligned}
&\mathbb{E}\[\sup_{0\leq t\leq T}( |K_\theta(t)|^q+|\Psi_\theta(t)|^q)+\Big(\displaystyle\int_0^T |Q_\theta(t)|^2 dt\Big)^{\frac{q}{2}}+\Big(\displaystyle\int_0^T\displaystyle\int_{E_0} |R_\theta(t,e)|^2 \lambda(de)dt\Big)^{\frac{q}{2}}\]\\
\leq~& C(L,T,q,\bar{u},x_0).
 \end{aligned}
\end{equation}
By applying now It\^o's formula with jumps to ${\Psi_\theta(t)\hat{x}_\theta(t)}+{K_\theta(t)\hat{y}_\theta(t)}$  and using Fubini's theorem, we deduce that
\begin{equation*}
\begin{aligned}
&\mathbb{E}\[{\Psi_\theta(T)\hat{x}_\theta(T)}+{K_\theta(T)\hat{y}_\theta(T)}
-{K_\theta(0)\hat{y}_\theta(0)}\]\\
=~&\mathbb{E}\[\int_0^T\Big\{\Psi_\theta(t)\big(\partial_u b_\theta(t,\bar\delta_\theta(t)){v}_t+\widetilde{\mathbb{E}} [(\partial_{\mu} b_\theta)_2(t,\bar\delta_\theta(t);\widetilde{\bar\pi_\theta}(t))\widetilde{v}_t]\big)\\
&\quad+{Q}_\theta(t)\big(\partial_u \sigma_\theta(t,\bar\delta_\theta(t)){v}_t+\widetilde{\mathbb{E}}[(\partial_{\mu} \sigma_\theta)_2(t,\bar\delta_\theta(t);\widetilde{\bar\pi_\theta}(t))\widetilde{v}_t]\big)\\
&\quad+\int_{E_0}{R}_\theta(t,e)\big(\partial_u\gamma_\theta(t,\bar\delta_\theta(t),e){v}_t
+\widetilde{\mathbb{E}}[(\partial_{\mu} \gamma_\theta)_2(t,\bar\delta_\theta(t),e;
\widetilde{\bar\pi_\theta}(t))\widetilde{v}_t]\big) \lambda(de)\\
&\quad-{K_\theta(t)}\big(\partial_u f_\theta(t,\bar{\Delta}_\theta(t))v_t+\widetilde{\mathbb{E}}[(\partial_{\nu} f_\theta)_3(t,\bar{\Delta}_\theta(t);\widetilde{\bar{\vartheta}_\theta}(t))
\widetilde{v}_t]\big)-\hat{x}_\theta(t)\partial_x g_\theta(t,\bar{\Delta}_\theta(t))\\
&\quad-\hat{x}_\theta(t)\widetilde{\mathbb{E}}[(\partial_{\nu} g_\theta)_1(t,\widetilde{\bar{\Delta}_\theta}(t);\bar\vartheta_{\theta}(t))]
-\hat{y}_\theta(t)\big(\partial_y g_\theta(t,\bar{\Delta}_\theta(t))+\widetilde{\mathbb{E}}[(\partial_{\nu} g_\theta)_2(t,\widetilde{\bar{\Delta}_\theta}(t);\bar\vartheta_{\theta}(t))]\big)\\
&\quad-\hat{z}_\theta(t)\partial_z g_\theta(t,\bar{\Delta}_\theta(t))
-\int_{E_0}\hat{\zeta}_\theta(t,e){r(e)}\partial_\zeta g_\theta(t,\bar{\Delta}_\theta(t))\lambda(de)\Big\}dt\].
\end{aligned}
\end{equation*}
Combining this with  Fubini's theorem and  the formula for $\hat{m}_\theta$ in the Lemma \ref{le3.4} yields 
 \begin{equation}\label{varcost}
 \begin{aligned}
\hat{m}_\theta&={\mathbb{E}}\[\displaystyle\int_0^T\!
\Big(\Psi_\theta(t)\partial_u b_\theta(t,\bar{\delta}_\theta(t))+Q_\theta(t)\partial_u  \sigma_\theta(t,\bar{\delta}_\theta(t))+\displaystyle\int_{E_0}\!\!R_\theta(t,e)\partial_u \gamma_\theta(t,\bar{\delta}_\theta(t),e)\lambda(de)\\
&\qquad-K_\theta(t)\partial_u f_\theta(t,\bar{\Delta}_\theta(t))+\partial_u g_\theta(t,\bar{\Delta}_\theta(t))
+\widetilde{\mathbb{E}}[\widetilde{\Psi_\theta}(t)(\partial_{\mu} b_\theta)_2(t,\widetilde{\bar{\delta}_\theta}(t);
            \bar{\pi}_\theta(t))]\\
&\qquad+\widetilde{\mathbb{E}}[\widetilde{Q_\theta}(t)(\partial_{\mu} \sigma_\theta)_2(t,\widetilde{\bar{\delta}_\theta}(t);
            \bar{\pi}_\theta(t))]+\displaystyle\int_{E_0}\widetilde{\mathbb{E}}[\widetilde{R}_\theta(t,e)
            (\partial_{\mu} \gamma_\theta)_2(t,\widetilde{\bar{\delta}_\theta}(t),e;
            \bar{\pi}_\theta(t))]\lambda(de)\\
&\qquad-\widetilde{\mathbb{E}}[\widetilde{K_\theta}(t)(\partial_{\nu} f_\theta)_3(t,\widetilde{\bar\Delta_\theta}(t);\bar\vartheta_{\theta}(t))]+\widetilde{\mathbb{E}}[(\partial_{\nu} g_\theta)_3(t,\widetilde{\bar\Delta_\theta}(t);\bar\vartheta_{\theta}(t))]
\Big){v}_t{dt}\].
\end{aligned}
\end{equation}

 Next, we define the Hamiltonian function as follows: for all $t\in [0,T],\ (x,y,z,\zeta,u,\psi,q,k)\in\mathbb{R}^{4}\times\mathbb{R}^{k}\times\mathbb{R}^{3},\ r\in L^2_\lambda(E_0,\mathcal{B}(E_0);\mathbb{R}),\ \nu\in \mathcal{P}_2(\mathbb{R}^{2+k}),\ \theta\in \Theta,$\
\begin{equation}\label{Ham}
\begin{split}
 H_\theta(t,x,y,z,\zeta,u,\nu,\psi,q,r(\cdot),k)&:=
 \psi{b}_\theta(t,x,u,\mu)+{q}\sigma_\theta(t,x,u,\mu)
 +\displaystyle\int_{E_0}{r}(e)\gamma_\theta(t,x,u,\mu,e)\lambda(de)\\
 &\qquad-{k}f_\theta(t,x,y,z,\zeta,u,\nu)+g_\theta(t,x,y,z,\zeta,u,\nu),
 \end{split}
\end{equation}
where $\mu=\nu_{(1,3)}$ denotes the marginal distribution of $\nu$ with respect to its first and third components.
Then, from Theorem \ref{th3.1} and \eqref{varcost},  we conclude that for all $u\in \mathcal{U}[0,T],$
\begin{equation}\label{SMP1}
 \begin{aligned}
\displaystyle\int_\Theta \mathbb{E}\[\displaystyle\int_0^T \Pi_\theta(t)(u_t-\bar{u}_t){dt}\]\overline{\mathbb{Q}}(d\theta)
=\int_\Theta \hat{m}_\theta\overline{\mathbb{Q}}(d\theta)\ge 0,
\end{aligned}
\end{equation}
where
\begin{equation*}
\begin{aligned}
 \Pi_\theta(t)&:= \partial_u H_\theta(t,\bar{x}_\theta(t),\bar{y}_\theta(t),\bar{z}_\theta(t),\bar{\zeta}_\theta(t),\bar{u}_t,\mathbb{P}_{\bar \vartheta_{\theta}(t)},\Psi_\theta(t),Q_\theta(t),R_\theta(t,\cdot),K_\theta(t))\\
&\quad+\widetilde{\mathbb{E}}[(\partial_{\nu}
H_\theta)_3(t,\widetilde{\bar{x}_\theta}(t),\widetilde{\bar{y}_\theta}(t),\widetilde{\bar{z}_\theta}(t),\widetilde{\bar{\zeta}_\theta}(t),\widetilde{\bar{u}}_t,{\mathbb{P}}_{{\bar \vartheta_{\theta}}(t)} ,\widetilde{\Psi_\theta}(t),\widetilde{Q_\theta}(t),\widetilde{R}_\theta(t,\cdot),\widetilde{K_\theta}(t);\bar \vartheta_{\theta}(t))].
\end{aligned}
\end{equation*}
By applying Lemma \ref{leB.6} and Fubini's theorem to inequality \eqref{SMP1}, we see that
\begin{equation*}
\begin{aligned}
\mathbb{E}\[\displaystyle\int_0^T\int_\Theta\Pi_\theta(t)(u_t-\bar{u}_t)\overline{\mathbb{Q}}(d\theta)dt\]\ge0,
\end{aligned}
\end{equation*}
for all ${u}\in \mathcal{U}[0,T],$ which implies that for every $u\in U,$
\begin{equation}\label{SMP2}
 \begin{aligned}
&\displaystyle\int_\Theta\Pi_\theta(t)\overline{\mathbb{Q}}(d\theta)(u-\bar{u}_t)\ge0,~dt\times d\mathbb{P}\mbox{-a.e.}
\end{aligned}
\end{equation}

Summarizing the above computations, we get the main result of the section.
\begin{theorem}\label{th3.2}(Necessary condition)
Assume that {\rm(H1)-(H5)} hold. Let $\bar{u}$ be an optimal control and $(\bar{x}_\theta,\bar{y}_\theta,\bar{z}_\theta,\bar{\zeta}_\theta)$ be the corresponding trajectory. Then, there exists a reference probability\ $\overline{\mathbb{Q}}\in \mathcal{Q}^{\bar{u}}$  such that the inequality \eqref{SMP2} holds.
\end{theorem}
\subsection{ Sufficient conditions  for optimality.}
In this subsection, we give a sufficient condition for optimality. 
Recall Definition \ref{Def2-1},  we make the following assumption:
\begin{itemize}
\item[\bf{(H6)}]
For every $\theta\in\Theta,$ Hamiltonian function $H_\theta(t,x,y,z,\zeta,u,\nu,\psi,q,r(\cdot),k)$ and the function $\varphi_\theta(x,\mu),\ h_\theta(x,\mu),\ \phi_\theta(y)$ satisfy:\\
 (\romannumeral1) $H_\theta$\ is convex with respect to $(x,y,z,\zeta,u,\nu)$;\\
 (\romannumeral2) $-\varphi_\theta K_\theta(T),\ h_\theta$ is convex with respect to $(x,\mu)$ and $\phi_\theta$ is convex with respect to $y$.
\end{itemize}
\begin{remark}\rm
The convexity of $-\varphi_\theta K_\theta(T)$ can be got by supposing, for instance, the convexity of $-\varphi_\theta$ and by taking assumptions on the coefficients of
the adjoint forward SDE \eqref{adj-f} which guarantee that $K_\theta(T)\ge0.$
\end{remark}
\begin{theorem}\label{th3.3}(Sufficient condition)
Assume that {\rm(H1)-(H6)} hold. Let $\bar{u}\in \mathcal{U}[0,T]$ be a control process with associated state process $(\bar{x}_\theta,\bar{y}_\theta,\bar{z}_\theta,\bar{\zeta}_\theta)$
and $\overline{\mathbb{Q}}\in \mathcal{Q}^{\bar{u}}$ such that \eqref{SMP2} holds.
Then, the admissible control $\bar{u}$ is an optimal control.
\end{theorem}
\begin{proof}
For every $u\in \mathcal{U}[0,T]$ and $\theta\in\Theta,$ let $(x_\theta,y_\theta,z_\theta,\zeta_\theta)$ be   the corresponding state processes of \eqref{FBSDE}.
For convenience, we set
\begin{equation*}
\begin{aligned}
&\Xi_\theta(t):=({x}_\theta(t),{y}_\theta(t),{z}_\theta(t),
{\zeta}_\theta(t),{u}_t,
\mathbb{P}_{\vartheta_\theta(t)},\Psi_\theta(t),Q_\theta(t),R_\theta(t,\cdot),K_\theta(t)),\\
&\bar\Xi_\theta(t):=(\bar{x}_\theta(t),\bar{y}_\theta(t),\bar{z}_\theta(t),\bar{\zeta}_\theta(t),\bar{u}_t,
\mathbb{P}_{\bar\vartheta_\theta(t)},\Psi_\theta(t),Q_\theta(t),R_\theta(t,\cdot),K_\theta(t)).
\end{aligned}
\end{equation*}
By applying It\^o's formula with jumps to $\Psi_\theta(t)(x_\theta(t)-\bar{x}_\theta(t))+{K}_\theta(t)(y_\theta(t)-\bar{y}_\theta(t))$  and using Fubini's theorem, we deduce that
\begin{equation*}
 \begin{aligned}
&{\mathbb{E}}[\Psi_\theta(T)\{x_\theta(T)-\bar{x}_\theta(T)\}+K_\theta(T)\{y_\theta(T)-\bar{y}_\theta(T)\}
-{K}_\theta(0)\{y_\theta(0)-\bar{y}_\theta(0)\}]\\
=~&{\mathbb{E}}\[\displaystyle\int_0^T \(H_\theta(t,\Xi_\theta(t))-{H}_\theta(t,\bar\Xi_\theta(t))
-\partial_x{H}_\theta(t,\bar\Xi_\theta(t))\{x_\theta(t)-\bar{x}_\theta(t)\}\\
&\qquad\quad
-\partial_y{H}_\theta(t,\bar\Xi_\theta(t))\{y_\theta(t)-\bar{y}_\theta(t)\}
-\partial_z{H}_\theta(t,\bar\Xi_\theta(t))\{z_\theta(t)-\bar{z}_\theta(t)\}\\
&\qquad\quad
-\partial_\zeta{H}_\theta(t,\bar\Xi_\theta(t))\{\zeta_\theta(t)-\bar{\zeta}_\theta(t)\}
-\widetilde {\mathbb{E}}[(\partial_{\nu} {H}_\theta)_1(t,\bar\Xi_\theta(t);\widetilde{\bar{\vartheta}_\theta}(t))
\{\widetilde{x_\theta}(t)-\widetilde{\bar{x}_\theta}(t)\}]\\
&\qquad\quad
-\widetilde {\mathbb{E}}[(\partial_{\nu} {H}_\theta)_2(t,\bar\Xi_\theta(t); \widetilde{\bar{\vartheta}_\theta}(t))
\{\widetilde{y_\theta}(t)
-\widetilde{\bar{y}_\theta}(t)\}]
-\{g_\theta(t,\Delta_\theta(t))
- g_\theta(t,\bar{\Delta}_\theta(t))\}\)dt\],
\end{aligned}
\end{equation*}
which together with the convexity of $H_\theta$  implies that
\begin{equation*}
 \begin{aligned}
&{\mathbb{E}}[\Psi_\theta(T)\{x_\theta(T)-\bar{x}_\theta(T)\}+K_\theta(T)\{y_\theta(T)-\bar{y}_\theta(T)\}
-{K}_\theta(0)\{y_\theta(0)-\bar{y}_\theta(0)\}]\\
\ge~ &{\mathbb{E}}\[\displaystyle\int_0^T \(\partial_u{H}_\theta(t,\bar\Xi_\theta(t))\{{u}_t-\bar{u}_t\}+\widetilde {\mathbb{E}}[(\partial_{\nu} {H}_\theta)_3(t,\bar\Xi_\theta(t); \widetilde{\bar{\vartheta}_\theta}(t))
\{\widetilde{u}_t-\widetilde{\bar u}_t\}]\)dt\]\\
&-{\mathbb{E}}\[\displaystyle\int_0^T\{g_\theta(t,\Delta_\theta(t))
- g_\theta(t,\bar{\Delta}_\theta(t))\}dt\].
\end{aligned}
\end{equation*}
By reusing Fubini's theorem, we obtain
\begin{equation}\label{convex1}
 \begin{aligned}
&{\mathbb{E}}[\Psi_\theta(T)\{x_\theta(T)-\bar{x}_\theta(T)\}+K_\theta(T)\{y_\theta(T)-\bar{y}_\theta(T)\}
-{K}_\theta(0)\{y_\theta(0)-\bar{y}_\theta(0)\}]\\
\ge~&{\mathbb{E}}\[\displaystyle\int_0^T \{\partial_u{H}_\theta(t,\bar\Xi_\theta(t))+\widetilde {\mathbb{E}}[(\partial_{\nu} {H}_\theta)_3(t,\widetilde{\bar\Xi_\theta}(t); {\bar{\vartheta}_\theta}(t))]\}\{{u}_t-\bar{u}_t\}dt\] \\
&-{\mathbb{E}}\[\displaystyle\int_0^T\{g_\theta(t,\Delta_\theta(t))
- g_\theta(t,\bar{\Delta}_\theta(t))\}dt\]\\
=~&{\mathbb{E}}\[\displaystyle\int_0^T \Pi_\theta(t)({u}_t-\bar{u}_t)dt\]
-{\mathbb{E}}\[\displaystyle\int_0^T\{g_\theta(t,\Delta_\theta(t))
- g_\theta(t,\bar{\Delta}_\theta(t))\}dt\].
\end{aligned}
\end{equation}
On the other hand, it follows from  Fubini's theorem and the convexity of $-\varphi_\theta K_\theta(T)$ that
\begin{equation}\label{convex2}
 \begin{aligned}
&{\mathbb{E}}[\Psi_\theta(T)\{x_\theta(T)-\bar{x}_\theta(T)\}+K_\theta(T)\{y_\theta(T)-\bar{y}_\theta(T)\}
-{K}_\theta(0)\{y_\theta(0)-\bar{y}_\theta(0)\}]\\
=~&{\mathbb{E}}[{K}_\theta(T)\{\varphi_\theta(x_\theta(T),\mathbb{P}_{x_\theta(T)})
-\varphi_\theta(\bar{x}_\theta(T),\mathbb{P}_{\bar{x}_\theta(T)})- \partial_x \varphi_\theta(\bar{x}_\theta(T),\mathbb{P}_{\bar{x}_\theta(T)})(x_\theta(T)-\bar{x}_\theta(T))\\
&
-\widetilde{\mathbb{E}}[\partial_\mu\varphi_\theta({\bar{x}_\theta}(T),
            {\mathbb{P}}_{{\bar{x}}_\theta(T)};
            \widetilde{\bar{x}_\theta}(T))(\widetilde{x_\theta}(T)\!-\!\widetilde{\bar{x}_\theta}(T))]\}
\!+\!\partial_x h_\theta(\bar{x}_\theta(T),\mathbb{P}_{\bar{x}_\theta(T)})\{x_\theta(T)\!-\!\bar{x}_\theta(T)\}\\
&
+\widetilde{\mathbb{E}}[\partial_\mu
            h_\theta({\bar{x}_\theta}(T),
            {\mathbb{P}}_{{\bar{x}}_\theta(T)};\widetilde{\bar{x}_\theta}(T))
            \{\widetilde{x_\theta}(T)-\widetilde{\bar{x}_\theta}(T)\}]
+\partial_y \phi_\theta(\bar{y}_\theta(0))\{y_\theta(0)-\bar{y}_\theta(0)\}]\\
\le\ &{\mathbb{E}}[\partial_x h_\theta(\bar{x}_\theta(T),\mathbb{P}_{\bar{x}_\theta(T)})\{x_\theta(T)\!-\!\bar{x}_\theta(T)\}
\!+\!\widetilde{\mathbb{E}}[\partial_\mu
            h_\theta({\bar{x}_\theta}(T),
            {\mathbb{P}}_{{\bar{x}}_\theta(T)};\widetilde{\bar{x}_\theta}(T))
            \{\widetilde{x_\theta}(T)\!-\!\widetilde{\bar{x}_\theta}(T)\}]\\
&+\partial_y \phi_\theta(\bar{y}_\theta(0))\{y_\theta(0)-\bar{y}_\theta(0)\}].
\end{aligned}
\end{equation}
Consequently,  by the convexity of $h_\theta,\ \phi_\theta$ and the inequalities \eqref{SMP2}-\eqref{convex2},  we  deduce that
\begin{equation*}
 \begin{aligned}
&J(u)-J(\bar{u})=\sup\limits_{\mathbb{Q}\in\mathcal{Q}}\displaystyle\int_{\Theta}m^u_\theta \mathbb{Q}(d\theta)-\sup\limits_{\mathbb{Q}\in\mathcal{Q}}\displaystyle\int_{\Theta}\bar{m}_\theta \mathbb{Q}(d\theta)
\ge\int_{\Theta}(m^u_\theta-\bar{m}_\theta) \mathbb{\overline{Q}}(d\theta)\\
\ge~& \displaystyle\int_\Theta {\mathbb{E}}\[\displaystyle\int_0^T \{g_\theta(t,\Delta_\theta(t))- g_\theta(t,\bar{\Delta}_\theta(t))\}dt+h_\theta(x_\theta(T),\mathbb{P}_{x_\theta(T)})-h_\theta(\bar{x}_\theta(T),
\mathbb{P}_{\bar{x}_\theta(T)})\\
&+\phi_\theta(y_\theta(0))-\phi_\theta(\bar y_\theta(0))\] \overline{\mathbb{Q}}(d\theta)\\
\ge~& \displaystyle\int_\Theta \({\mathbb{E}}\[\displaystyle\int_0^T \Pi_\theta(t)({u}_t-\bar{u}_t)dt
+h_\theta(x_\theta(T),\mathbb{P}_{x_\theta(T)})-h_\theta(\bar{x}_\theta(T),
\mathbb{P}_{\bar{x}_\theta(T)})+\phi_\theta(y_\theta(0))-\phi_\theta(\bar y_\theta(0))\]\\
&
-{\mathbb{E}}[\Psi_\theta(T)\{x_\theta(T)-\bar{x}_\theta(T)\}+K_\theta(T)\{y_\theta(T)-\bar{y}_\theta(T)\}
-{K}_\theta(0)\{y_\theta(0)-\bar{y}_\theta(0)\}]\) \overline{\mathbb{Q}}(d\theta)\\
\ge~& \displaystyle\int_\Theta \({\mathbb{E}}\[\displaystyle\int_0^T \Pi_\theta(t)({u}_t-\bar{u}_t)dt\]
+\mathbb{E}\[h_\theta(x_\theta(T),\mathbb{P}_{x_\theta(T)})-h_\theta(\bar{x}_\theta(T),
\mathbb{P}_{\bar{x}_\theta(T)})\\
&-\partial_x h_\theta(\bar{x}_\theta(T),\mathbb{P}_{\bar{x}_\theta(T)})\{x_\theta(T)-\bar{x}_\theta(T)\}
-\widetilde{\mathbb{E}}[\partial_\mu
            h_\theta({\bar{x}_\theta}(T),
            {\mathbb{P}}_{{\bar{x}}_\theta(T)};\widetilde{\bar{x}_\theta}(T))
            \{\widetilde{x_\theta}(T)-\widetilde{\bar{x}_\theta}(T)\}]\\
&+\phi_\theta(y_\theta(0))-\phi_\theta(\bar y_\theta(0))-\partial_y \phi_\theta(\bar{y}_\theta(0))\{y_\theta(0)-\bar{y}_\theta(0)\}\]\)\overline{\mathbb{Q}}(d\theta)\\
\ge\ & \int_\Theta {\mathbb{E}}\[\displaystyle\int_0^T \Pi_\theta(t)({u}_t-\bar{u}_t)dt\]\overline{\mathbb{Q}}(d\theta)
=\mathbb{E}\[\displaystyle\int_0^T\int_\Theta\Pi_\theta(t)(u_t-\bar{u}_t)\overline{\mathbb{Q}}(d\theta)dt\]
\ge 0,
\end{aligned}
\end{equation*}
for all $u\in\mathcal{U}[0,T].$
Thus, $\bar{u}$ is an optimal control.
\end{proof}
\section{A linear quadratic robust control problem.}
In this section, we shall apply our maximum principle to study a linear quadratic robust control problem.
Assume that ${U}=\mathbb{R}$, $\Theta=\{1,2\}$ is a discrete space and $ \mathcal{Q}=\{\mathbb{Q}^\ell:\ell\in[0,1]\},$ where $\mathbb{Q}^\ell(\{1\})=\ell,~\mathbb{Q}^\ell(\{2\})=1-\ell.$ We consider the following linear-quadratic control problem, where the state equation
is given by
\begin{equation}\label{state}
\left\{
             \begin{aligned}
            {d}x_\theta(t)&=\{A^1_\theta(t)x_\theta(t)+A^2_\theta(t)\mathbb{E}[x_\theta(t)]+B_\theta(t)u_t\}dt +\{C^1_\theta(t)x_\theta(t)+C^2_\theta(t)\mathbb{E}[x_\theta(t)]\\
            & ~
             +D_\theta(t)u_t\}dW_t+\!\displaystyle\int_{E_0}\!\!\{E^1_\theta(e)x_\theta(t_-)
             \!+\!E^2_\theta(e)\mathbb{E}[x_\theta(t)]
             +F_\theta(e)u_t\}{N_\lambda}(dt,de),~ t\in[0,T],\\
            {d}y_\theta(t)&=-\{L^1_\theta(t)x_\theta(t)+L^2_\theta(t)\mathbb{E}[x_\theta(t)]
            +H^1_\theta(t)y_\theta(t)+H^2_\theta(t)\mathbb{E}[y_\theta(t)]+M_\theta(t)u_t\}dt
            \\
            & ~
            +z_\theta(t)dW_t+\displaystyle\int_{E_0}
            \zeta_\theta(t,e){N_\lambda}(dt,de),~ t\in[0,T],\\
            x_\theta(0)&=x_0,\ y_\theta(T)=G^1_\theta{x}_\theta(T)+G^2_\theta \mathbb{E}[x_\theta(T)],
            \end{aligned}
 \right.
\end{equation}
where  $\theta\in \Theta,~G^1_\theta,~G^2_\theta\in\mathbb{R},~A^1_\theta,~A^2_\theta,~B_\theta,~C^1_\theta,~C^2_\theta,~D_\theta,~ H^1_\theta,~H^2_\theta,~L^1_\theta,~L^2_\theta,$ $M_\theta$ are deterministic measurable functions on $[0,T]$, and $E^1_\theta,~E^2_\theta,~F_\theta$ are deterministic measurable functions on
$E_0$ satisfying
\begin{itemize}
\item[\bf{(H7)}]
$A^1_\theta,~A^2_\theta,~B_\theta,~C^1_\theta,$
$C^2_\theta,~H^1_\theta,~H^2_\theta,~L^1_\theta,~ L^2_\theta,~M_\theta\in\mathcal{M}_{\mathbb{F}}^\infty(0,T;\mathbb{R}),~D_\theta\in C(0,T;\mathbb{R}).$
 \item[\bf{(H8)}] There exists a constant $L>0$  such that
$|E^1_\theta(e)|\vee|E^2_\theta(e)|\vee|F_\theta(e)|\le L(1\wedge|e|)$  for all $t\in[0,T],~ e\in E_0,~\theta\in\Theta$.
\end{itemize}
In this case, the cost function is given by
\begin{equation*}
J(u)=\sup_{\mathbb{Q}^\ell\in \mathcal{Q}}\displaystyle\int_\Theta m_\theta \mathbb{Q}^\ell(d\theta)=\sup_{\ell\in [0,1]} \{\ell m_1+(1-\ell)m_2\}=\max\{m_1,m_2\},
\end{equation*}
where
\begin{equation*}
\begin{aligned}
    m_\theta:=\frac{1}{2}\mathbb{E}\[\displaystyle\int_0^T&
\Big(A^3_\theta(t)(x_\theta(t))^2+2H^3_\theta(t)y_\theta(t)+A^4_\theta(t) (\mathbb{E}[x_\theta(t)])^2+2H^4_\theta(t)\mathbb{E}[y_\theta(t)]+I_\theta(t)(u_t)^2\Big)dt\\
&+A^5_\theta(x_\theta(T))^2+A^6_\theta (\mathbb{E}[x_\theta(T)])^2+2H^5_\theta y_\theta(0)\],
\end{aligned}
 \end{equation*}
and  $A^5_\theta,~A^6_\theta,~H^5_\theta\in\mathbb{R},~A^3_\theta,~A^4_\theta,~ H^3_\theta,~H^4_\theta,~I_\theta$ are deterministic functions on $[0,T]$  satisfying
\begin{itemize}
\item[\bf{(H9)}]
$A^3_\theta,~A^4_\theta,~ H^3_\theta,~H^4_\theta\in\mathcal{M}_{\mathbb{F}}^\infty(0,T;\mathbb{R})$, $I_\theta\in C(0,T;\mathbb{R}),$ $A^3_\theta(t)\ge0,~A^4_\theta(t)\ge0,~A^5_\theta\ge0,~H^3_\theta(t)\le0,~H^4_\theta(t)\le0,~ H^5_\theta\le0.$ Moreover, there exists some constant $\delta>0$  such that $I_\theta(t)\ge\delta$  for all $t\in[0,T],~ \theta\in\Theta$.
\end{itemize}
Now, we characterize the explicit form of optimal control through our maximum
principle.
For convenience, we set $I^{\bar{\ell}}:=\bar{\ell}I_1+(1-\bar{\ell})I_2$,
\begin{equation*}
 \begin{aligned}
 &\bar{x}:=
\left[
 \begin{array}{ccc}
     \bar{x}_1   \\
     \bar{x}_2
 \end{array}
 \right],\
 B:=
\left[
 \begin{array}{ccc}
     B_1   \\
     B_2
 \end{array}
 \right],\
 D:=
\left[
 \begin{array}{ccc}
     D_1   \\
     D_2
 \end{array}
 \right],\
 \Psi:=
\left[
 \begin{array}{ccc}
     \Psi_1   \\
     \Psi_2
 \end{array}
 \right],\
 Q:=
\left[
 \begin{array}{ccc}
     Q_1   \\
     Q_2
 \end{array}
 \right],\
 K:=
\left[
 \begin{array}{ccc}
     K_1   \\
     K_2
 \end{array}
 \right],\\
 &
 F:=
\left[
 \begin{array}{ccc}
     F_1   \\
     F_2
 \end{array}
 \right],\
 R:=
\left[
 \begin{array}{ccc}
     R_1   \\
     R_2
 \end{array}
 \right],\
 H^3:=
\left[
 \begin{array}{ccc}
     H_1^3   \\
     H_2^3
 \end{array}
 \right],\
  H^4:=
\left[
 \begin{array}{ccc}
     H_1^4  \\
     H_2^4
 \end{array}
 \right],\
  H^5:=
\left[
 \begin{array}{ccc}
     H_1^5  \\
     H_2^5
 \end{array}
 \right],\
 M:=
\left[
 \begin{array}{ccc}
     M_1   \\
     M_2
 \end{array}
 \right],\\
 &
{A}^j:=
\left[
 \begin{array}{ccc}
     A_1^j  & 0 \\
     0  & A_2^j
 \end{array}
 \right],~j=1,\cdots,6,~
 {E}^i:=
\left[
 \begin{array}{ccc}
     E_1^i  & 0 \\
     0  & E_2^i
 \end{array}
 \right],\
 {H}^i:=
\left[
 \begin{array}{ccc}
     H_1^i  & 0 \\
     0  & H_2^i
 \end{array}
 \right],\
 C^i:=
\left[
 \begin{array}{ccc}
     C_1^i  & 0 \\
     0  & C_2^i
 \end{array}
 \right],
 \end{aligned}
\end{equation*}
\begin{equation*}
 \begin{aligned}
 {L}^i:=
\left[
 \begin{array}{ccc}
    L_1^i  & 0 \\
     0  & L_2^i
 \end{array}
 \right],\
 {G}^i:=
\left[
 \begin{array}{ccc}
     G_1^i  & 0 \\
     0  & G_2^i
 \end{array}
 \right],~i=1,2,~
  \bar{\mathcal{L}}:=
\left[
 \begin{array}{ccc}
     \bar{\ell}  & 0 \\
     0  & 1-\bar{\ell}
 \end{array}
 \right],
\end{aligned}
\end{equation*}
where $(K_\theta,\Psi_\theta,Q_\theta,R_\theta),$ $\theta=1,2,$ are the corresponding adjoint processes.
Let $\bar{u}$ be an optimal control. By Theorem \ref{th3.2}  we get that there exists a probability
 $\mathbb{Q}^{\bar{\ell}}\in\mathcal{Q}$ such that
\begin{equation}\label{lqsmp}
\left\{
             \begin{array}{l}
            \max\{\bar{m}_1,\bar{m}_2\}=\bar{\ell}\bar{m}_1+(1-\bar{\ell})\bar{m}_2,\\
            B^T_t\bar{\mathcal{L}}\Psi_t+D^T_t\bar{\mathcal{L}}Q_t+\displaystyle\int_{E_0}F^T_e\bar{\mathcal{L}}
            R_{t,e}\lambda(de)
            -M^T_t\bar{\mathcal{L}}K_t
            +I^{\bar{\ell}}_t\bar{u}_t=0,
            \end{array}
 \right.
\end{equation}
where
\begin{equation}\label{lqadj}
\left\{
             \begin{aligned}
            dK_t&=\{H^1_tK_t+H^2_t\mathbb{E}[K_t]-H^3_t-H^4_t\}dt,~ t\in[0,T],\\
            {d}\Psi_t&=-\Big\{A^1_t\Psi_t+A^2_t\mathbb{E}[\Psi_t]
            +C^1_tQ_t+C^2_t\mathbb{E}[Q_t]
            +\displaystyle\int_{E_0}(E^1_eR_{t,e}+E^2_e\mathbb{E}[R_{t,e}])\lambda(de)\\
            &\quad
             -L^1_tK_t
            -L^2_t\mathbb{E}[K_t]+A^3_t\bar{x}_t+A^4_t\mathbb{E}[\bar{x}_t]\Big\}dt+Q_tdW_t+\displaystyle\int_{E_0}R_{t,e} N_\lambda(dt,de),~ t\in[0,T],\\
            K_0&=-H^5,~\Psi_T=-G^1K_T-G^2\mathbb{E}[K_T]+A^5\bar{x}_T+A^6\mathbb{E}[\bar{x}_T].
            \end{aligned}
 \right.
\end{equation}
Indeed, from \eqref{SMP2} and $U=\mathbb{R}$ we see that
\begin{equation*}
\begin{aligned}
0&=\int_{\Theta}\Pi_\theta(t)\mathbb{Q}^{\bar{\ell}}(d\theta)=\bar{\ell}\Pi_1(t)+(1-\bar{\ell})\Pi_2(t)\\
&=\bar{\ell}\Big\{\Psi_1(t)B_1(t)+Q_1(t)D_1(t)+\int_{E_0}R_1(t,e)F_1(e)\lambda(de)-K_1(t)M_1(t)+I_1\bar{u}_t\Big\}\\
&\quad+(1-\bar{\ell})\Big\{\Psi_2(t)B_2(t)+Q_2(t)D_2(t)+\int_{E_0}R_2(t,e)F_2(e)\lambda(de)-K_2(t)M_2(t)+I_2\bar{u}_t\Big\}\\
&=B^T_t\bar{\mathcal{L}}\Psi_t+D^T_t\bar{\mathcal{L}}Q_t+\displaystyle\int_{E_0}F^T_e\bar{\mathcal{L}}
            R_{t,e}\lambda(de)
            -M^T_t\bar{\mathcal{L}}K_t
            +I^{\bar{\ell}}_t\bar{u}_t.
\end{aligned}
\end{equation*}
Obviously, $K$ is a deterministic function. Moreover, from (H9) we obtain that $K_t\ge0,$ $t\in[0,T],$ i.e., $K_\theta(t)\ge0,$ $t\in[0,T]$, $\theta\in\Theta.$
Next, we assume that
\begin{equation}\label{ass}
\begin{aligned}
\bar{\mathcal{L}}\Psi_t=P^1_t\bar{x}_t+P^2_t\mathbb{E}[\bar{x}_t]+P^3_t,
\end{aligned}
\end{equation}
where $P^1,~P^2\in{C}^1(0,T;\mathbb{S}_2)$ ($\mathbb{S}_2$ denotes
the set of all the $2 \times 2$ symmetric matrices) and $ P^3\in{C}^1(0,T;\mathbb{R}^2).$  
Recall that
\begin{equation}\label{SDE}
 \begin{aligned}
d\bar{x}_t=&\{A^1_t\bar{x}_t+A^2_t\mathbb{E}[\bar x_t]+B_t\bar u_t\}dt
            +\{C^1_t\bar{x}_t+C^2_t\mathbb{E}[\bar x_t]+D_t\bar u_t\}dW_t,\\
            &
             +\displaystyle\int_{E_0}\{E^1_e\bar x_{t_-}+E^2_e\mathbb{E}[\bar x_t]
             +F_e\bar u_t\}{N_\lambda}(dt,de),~t\in[0,T].
\end{aligned}
\end{equation}
Applying It\^o's formula with jumps to $P^1_t\bar{x}_t+P^2_t\mathbb{E}[\bar{x}_t]+P^3_t$, we deduce from \eqref{lqadj} and \eqref{ass} that
\begin{equation}\label{Q}
\begin{aligned}
\bar{\mathcal{L}}Q_t=P^1_t(C^1_t\bar{x}_t+C^2_t\mathbb{E}[\bar x_t]+D_t\bar u_t).
\end{aligned}
\end{equation}
\begin{equation}\label{R}
\begin{aligned}
\bar{\mathcal{L}}R_{t,e}=P^1_t(E^1_e\bar x_{t_-}+E^2_e\mathbb{E}[\bar x_t]
             +F_e\bar u_t).
\end{aligned}
\end{equation}
Application of \eqref{ass}, \eqref{Q} and \eqref{R} to  the second equation of \eqref{lqsmp} yields that
\begin{equation}\label{u}
\begin{aligned}
\bar{u}_t&=-\Big(I^{\bar{\ell}}_t+D^T_tP^1_tD_t+\displaystyle\int_{E_0}F^T_eP^1_tF_e\lambda(de)\Big)^{-1}
\Big(B^T_t(P^1_t\bar{x}_{t_-}
+P^2_t\mathbb{E}[\bar{x}_t]+P^3_t)\\
&~+D^T_tP^1_t\big(C^1_t\bar{x}_{t_-}+C^2_t\mathbb{E}[\bar x_t]\big)+\!\displaystyle\int_{E_0}\!\!F^T_eP^1_t\big(E^1_e\bar x_{t_-}+E^2_e\mathbb{E}[\bar x_t]
             \big)\lambda(de)
            -M^T_t\bar{\mathcal{L}}K_t\Big),
\end{aligned}
\end{equation}
where $(P^1_t,P^2_t,P^3_t)$ satisfies
\begin{equation}\label{P1}
\left\{
             \begin{array}{l}
            \dot{P}^1_t+{A^1}^T_tP^1_t+P^1_tA^1_t+{C^1_t}^TP^1_tC^1_t+
            \displaystyle\int_{E_0}{E^1_e}^TP^1_tE^1_e\lambda(de)+\bar{\mathcal{L}}A^3_t\\
            -\(P^1_tB_t+{C^1_t}^TP^1_tD_t+
            \displaystyle\int_{E_0}{E^1_e}^TP^1_tF_e\lambda(de)\)
            \Big(I^{\bar{\ell}}_t+D^T_tP^1_tD_t+\displaystyle\int_{E_0}F^T_eP^1_tF_e\lambda(de)\Big)^{-1}\\ \times\(B^T_tP^1_t+D^T_tP^1_tC^1_t+
            \displaystyle\int_{E_0}F^T_eP^1_tE^1_e\lambda(de)\)=0,~t\in[0,T],\\
            P^1_T=\bar{\mathcal{L}}A^5,
            \end{array}
 \right.
\end{equation}
\begin{equation}\label{P2}
\left\{
             \begin{array}{l}
            \dot{P}^2_t+\Gamma_t^TP^2_t+P^2_t\Gamma_t-(B^T_tP^2_t)^T\Pi^{-1}_tB^T_tP^2_t
            +\widetilde{\Gamma}_t=0,~t\in[0,T],\\
            P^2(T)=\bar{\mathcal{L}}A^6,
            \end{array}
 \right.
\end{equation}
\begin{equation}\label{P3}
\left\{
             \begin{array}{l}
            \dot{P}^3_t+(A^1_t+A^2_t)P^3_t
            -({\Gamma^1_t}+{\Gamma^2_t})^T\Pi^{-1}_t(B^T_tP^3_t-M^T_t\bar{\mathcal{L}}K_t)
            -\bar{\mathcal{L}}(L^1_t+L^2_t)K_t=0,~t\in[0,T],\\
            P^3_T=-\bar{\mathcal{L}}(G^1+G^2)K_T.
            \end{array}
 \right.
\end{equation}
Here we have used the notations:
\begin{equation*}
\begin{aligned}
&\Pi_t:=I^{\bar{\ell}}_t+D^T_tP^1_tD_t+\displaystyle\int_{E_0}F^T_eP^1_t
F_e\lambda(de),\\
&\Gamma^1_t:=B^T_tP^1_t+{D}^T_tP^1_tC^1_t
            +\displaystyle\int_{E_0}F^T_eP^1_tE^1_e\lambda(de),~
\Gamma^2_t:=B^T_tP^2_t+{D}^T_tP^1_tC^2_t
            +\displaystyle\int_{E_0}F^T_eP^1_tE^2_e\lambda(de),\\
&\Gamma_t:=A^1_t+A^2_t-B_t\Pi^{-1}_t({D}^T_tP^1_tC^2_t
            +\displaystyle\int_{E_0}F^T_eP^1_tE^2_e\lambda(de)+{\Gamma^1_t}),\\
&\widetilde{\Gamma}_t:=P^1_tA^2_t+A^2_tP^1_t
            +{C^1_t}^TP^1_tC^2_t+{C^2_t}^TP^1_t(C^1_t+C^2_t)+\!\displaystyle\int_{E_0}\!\!\!\big({E^1_e}^TP^1_tE^2_e
            +{E^2_e}^TP^1_t(E^1_e+E^2_e)\big)\lambda(de)\\
&\qquad+\bar{\mathcal{L}}A^4_t-{\Gamma^1_t}^T\Pi^{-1}_t\({D}^T_tP^1_tC^2_t
            +\displaystyle\int_{E_0}F^T_eP^1_tE^2_e\lambda(de)\)\\
&\qquad-\({D}^T_tP^1_tC^2_t
            +\displaystyle\int_{E_0}F^T_eP^1_tE^2_e\lambda(de)\)^T\Pi^{-1}_t\({D}^T_tP^1_tC^2_t
            +\displaystyle\int_{E_0}F^T_eP^1_tE^2_e\lambda(de)+\Gamma^1_t\).
\end{aligned}
\end{equation*}
From the assumptions (H7)-(H9) and  Theorem 7.2 in Chapter 6 of  \cite{YZ1999} we see that the Riccati equation \eqref{P1} admits a unique solution  $P^1\ge 0.$ Next, in order to ensure the well-posedness of the Riccati equation \eqref{P2}, we make the following assumption:
\begin{itemize}
\item[\bf{(H10)}]
$A^6\ge0,$ and $\widetilde{\Gamma}_t\ge0$ for all $\ell\in[0,1]$ and $t\in[0,T].$
\end{itemize}
Under the assumptions (H7)-(H10), it follows from Theorem 7.2 in Chapter 6 of  \cite{YZ1999} that the Riccati equation \eqref{P2} admits a unique solution  $P^2\ge 0.$ Then, we also have that ODE \eqref{P3} admits a unique solution $P^3.$ In particular, it is easy to check that $\bar{u}$ is an admissible control.

Finally, we will prove that $\bar{u}$ is an optimal control. In fact, by Theorem \ref{th3.3} and the above computations, we only need to discuss the existence of a
solution to \eqref{lqsmp}.
\begin{theorem}\label{th4.1}
Assume that the assumptions {\rm(H7)-(H10)} hold. Then, there exist
a constant $\bar\ell={\bar\ell}^*\in [0, 1]$ and an admissible control $\bar{u}\in \mathcal{U}[0, T]$ satisfying \eqref{lqsmp}-\eqref{P3}.
Moreover, $\bar{u}$ is an optimal control.
\end{theorem}
\begin{proof}
For every $\bar\ell\in[0,1],$
we define $P^{1,\bar\ell}$, $P^{2,\bar\ell}$ and $P^{3,\bar\ell}$ as the solution that respectively satisfy equations \eqref{P1}, \eqref{P2} and \eqref{P3}. Similarly, we
can also define $\bar{u}^{\bar\ell},$ $\bar{x}_\theta^{\bar\ell},\ \bar{y}_\theta^{\bar\ell},\ \bar{z}_\theta^{\bar\ell},\ \bar{\zeta}_\theta^{\bar\ell},\ \bar{m}_\theta^{\bar\ell}.$ From the construction of the  equations \eqref{P1}-\eqref{P3}, we see that the second equality of \eqref{lqsmp} holds for any $(\bar{x}_\theta^{\bar\ell},\bar{u}^{\bar\ell}),\ \bar\ell\in[0,1].$ Thus, we only need to find a
constant ${\bar\ell}^*\in[0,1]$ such that the first equality of \eqref{lqsmp} holds for $m^{\bar{\ell}^*}$. The following proof is divided into two cases.

\noindent\textbf{Case 1.} $(\bar{m}^0_1\le\bar{m}^0_2\ \mbox{or}\ \bar{m}^1_1\ge\bar{m}^1_2).$
In this case, we set
\begin{equation*}
({\bar\ell}^*,\bar{u}):=
\left\{
             \begin{array}{l}
            (0,\bar{u}^0),\ \bar{m}^0_1\le\bar{m}^0_2,\\
            (1,\bar{u}^1),\ \bar{m}^1_1\ge\bar{m}^1_2.
            \end{array}
 \right.
\end{equation*}
Indeed,
\begin{equation*}
\left\{
             \begin{array}{l}
             \max\{\bar{m}^0_1,\bar{m}^0_2\}=\bar{m}^0_2
             =0\bar{m}^0_1+(1-0)\bar{m}^0_2,\ \bar{m}^0_1\le\bar{m}^0_2,\\
            \max\{\bar{m}^1_1,\bar{m}^1_2\}=\bar{m}^1_1
             =1\bar{m}^1_1+(1-1)\bar{m}^1_2,\ \bar{m}^1_1\ge\bar{m}^1_2.
            \end{array}
 \right.
\end{equation*}
\noindent\textbf{Case 2.} $(\bar{m}^0_1>\bar{m}^0_2\ \mbox{and}\ \bar{m}^1_1<\bar{m}^1_2).$
We remark that all coefficients are uniformly
bounded, and so, it is easy to check that $P^{1,\bar{\ell}}_t$, $P^{2,\bar{\ell}}_t$ and $P^{3,\bar{\ell}}_t$ are
uniformly bounded with respect to $t$ and $\ell.$ Set $\widehat{P}^j:=P^{j,\bar{\ell}}-P^{j,\bar{\ell}'},$ $j=1,2,3.$
Then $\widehat{P}^1$ satisfies the following linear ODE:
\begin{equation}\label{P-P}
\left\{
             \begin{array}{l}
            \frac{d\widehat{P}^1_t}{dt}+A^1_t\widehat{P}^1_t+\widehat{P}^1_tA^1_t
            +{C^1_t}^T\widehat{P}^1_tC^1_t+
            \displaystyle\int_{E_0}{E^1_e}^T\widehat{P}^1_tE^1_e\lambda(de)+A^3_t(\bar{\mathcal{L}}-{\bar{\mathcal{L}}}')\\
            -\(\widehat{P}^1_tB_t\!+\!{C^1_t}^T\widehat{P}^1_tD_t+\displaystyle\int_{E_0}{E^1_e}^T\widehat{P}^1_tF_e\lambda(de)\) (\Pi_t^{\bar{\ell}})^{-1}
            \Gamma^{1,\bar{\ell}}_t\\
            +(\Gamma^{1,\bar{\ell}'}_t)^T
            (\Pi_t^{\bar{\ell}})^{-1}
             \(I^{\bar{\ell}}_t-I^{\bar{\ell}'}_t+{D}^T_t\widehat{P}^1_tD_t
            +\displaystyle\int_{E_0}\!\!\!{F}^T_e\widehat{P}^1_tF_e\lambda(de)\)
           (\Pi_t^{\bar{\ell}'})^{-1}\Gamma^{1,\bar{\ell}}_t\\
            -(\Gamma^{1,\bar{\ell}'}_t)^T(\Pi_t^{\bar{\ell}'})^{-1}
             \(B^T_t\widehat{P}^1_t\!+\!{D}^T_t\widehat{P}^1_tC^1_t
            \!+\!\displaystyle\int_{E_0}\!\!{F}^T_e\widehat{P}^1_tE^1_e\lambda(de)\)
            =0,~t\in[0,T],\\
            \widehat{P}^1_T=(\bar{\mathcal{L}}-{\bar{\mathcal{L}}}')A^5,
            \end{array}
 \right.
\end{equation}
where
\begin{equation*}
\begin{aligned}
&\Pi_t^{\bar{\ell}}:=I^{\bar{\ell}}_t+D^T_tP^{1,\bar{\ell}}_tD_t
+\displaystyle\int_{E_0}F^T_eP^{1,\bar{\ell}}_tF_e\lambda(de),
~\Gamma^{1,\bar{\ell}}_t:=B^T_tP^{1,\bar{\ell}}_t+{D}^T_tP^{1,\bar{\ell}}_tC^1_t
            +\displaystyle\int_{E_0}F^T_eP^{1,\bar{\ell}}_tE^1_e\lambda(de),\\
&\Pi_t^{\bar{\ell}'}\!:=I^{\bar{\ell}'}_t+D^T_tP^{1,\bar{\ell}'}_tD_t
+\!\displaystyle\int_{E_0}\!\!\!F^T_eP^{1,\bar{\ell}'}_tF_e\lambda(de),
~\Gamma^{1,\bar{\ell}'}_t\!:=B^T_tP^{1,\bar{\ell}'}_t+{D}^T_tP^{1,\bar{\ell}'}_tC^1_t
            +\!\displaystyle\int_{E_0}\!\!\!F^T_eP^{1,\bar{\ell}'}_tE^1_e\lambda(de).
\end{aligned}
\end{equation*}
From  (H7)-(H9) we get that $(\Pi_t^{\bar{\ell}})^{-1}$ and $(\Pi_t^{\bar{\ell}'})^{-1}$ are uniformly bounded. Then, by using
Gronwall's inequality, we  deduce that
\begin{equation}\label{P-P1}
\begin{aligned}
|\widehat{P}^1_t|\le C(T,\delta,l^*_1)|\bar{\ell}-\bar\ell'|,\ t\in[0,T],
\end{aligned}
\end{equation}
where $l_1^*=(A^1,A^3,A^5,B,C^1,D,E^1,F,I_1,I_2).$
By a similar argument, we also obtain that
\begin{equation}\label{P-P23}
\begin{aligned}
|\widehat{P}^2_t|\le C(T,\delta,l_2^*)|\bar{\ell}-\bar\ell'|,~
|\widehat{P}^3_t|\le C(T,\delta,l_3^*)|\bar{\ell}-\bar\ell'|,~ t\in[0,T],
\end{aligned}
\end{equation}
where $l_2^*=(l_1^*,A^2,A^4,A^6,C^2,E^2),$ $l_3^*=(l_2^*,G^1,G^2,H^1,H^2,H^3,H^4,H^5,L^1,L^2,M).$
From  \eqref{SDE}, \eqref{u} and Theorems \ref{thA.1}-\ref{thA.2},  it is easy to check that
\begin{equation*}
\begin{split}
\mathbb{E}\[\sup\limits_{0\leq t \leq T}|\bar{x}^{\bar{\ell}}(t)-\bar{x}^{\bar{\ell}'}(t)|^2
+\sup\limits_{0\leq t \leq T}|\bar{u}^{\bar{\ell}}(t)-\bar{u}^{\bar{\ell}'}(t)|^2\]
\le C(T,\delta,l_3^*,x_0)|\bar{\ell}-\bar\ell'|^2,
\end{split}
\end{equation*}
\begin{equation*}
\begin{split}
&\mathbb{E}\[\sup\limits_{0\leq t \leq T}|\bar{y}^{\bar{\ell}}(t)-\bar{y}^{\bar{\ell}'}(t)|^2
+\int_0^T|\bar{z}^{\bar{\ell}}(t)-\bar{z}^{\bar{\ell}'}(t)|^2dt
+\int_0^T\int_{E_0}|\bar{\zeta}^{\bar{\ell}}(t,e)-\bar{\zeta}^{\bar{\ell}'}(t,e)|^2\lambda(de)dt\]\\
\le\ & C(T,\delta,l_3^*,x_0)|\bar{\ell}-\bar\ell'|^2.
\end{split}
\end{equation*}
This together with  the definition of $m_\theta$ shows that
\begin{equation*}
\begin{split}
& |\bar{m}^{\bar\ell}_1-\bar{m}^{\bar\ell'}_1|+|\bar{m}^{\bar\ell}_2-\bar{m}^{\bar\ell'}_2| \le C(T,\delta,l_3^*,x_0)|\bar{\ell}-\bar\ell'|.
\end{split}
\end{equation*}
Thus, we obtain that $\bar{m}^{\bar\ell}_1-\bar{m}^{\bar\ell}_2$ is continuous in $\bar\ell.$
Recall that $\bar{m}^0_1>\bar{m}^0_2\ \mbox{and}\ \bar{m}^1_1<\bar{m}^1_2.$ Then there exists a constant $\bar{\ell}^*\in[0,1]$
 such that $\bar{m}^{\bar\ell^*}_1=\bar{m}^{\bar\ell^*}_2,$ and so we have
\begin{equation*}
\begin{split}
\max\{\bar{m}^{\bar\ell^*}_1,\bar{m}^{\bar\ell^*}_2\}
=\bar{\ell}^*\bar{m}^{\bar\ell^*}_1+(1-\bar{\ell}^*)\bar{m}_2^{\bar\ell^*}.
\end{split}
\end{equation*}
The proof is complete now
\end{proof}
\begin{appendix}
\section*{Appendix A. Mean-field SDEs with jumps and mean-field BSDEs with jumps.}

\setcounter{theorem}{0}
\renewcommand{\thetheorem}{A.\arabic{theorem}}
For the sake of convenience for the readers, we state here some basic
results about mean-field SDEs and mean-field BSDEs, both with jumps.
First, we focus on the following  mean-field SDEs with jumps:
\begin{equation}\label{MFSDEJ}\tag{A.1}
\left\{
             \begin{split}
           dx_t&=b(t,x_t,\mathbb{P}_{(x_t,\xi_t)})dt+\sigma(t,x_t,\mathbb{P}_{(x_t,\xi_t)})dW_t
           +\int_{E_0}\gamma(t,x(t_{-}),\mathbb{P}_{(x_t,\xi_t)},e){N_\lambda}(dt,de),\ t\in[0,T],\\
           x_0&=x\in\mathbb{R}^n,
             \end{split}
\right.
\end{equation}
where $\xi=(\xi_t)\in \mathcal{M}^p_{\mathbb{F}}(0,T;\mathbb{R}^k)$ for some $p\ge2$, and the given functions $b:\Omega\times[0,T]\times\mathbb{R}^n\times\mathcal{P}_2(\mathbb{R}^{n+k})\rightarrow \mathbb{R}^n$, $\sigma:\Omega\times[0,T]\times\mathbb{R}^n\times\mathcal{P}_2(\mathbb{R}^{n+k})\rightarrow \mathbb{R}^{n\times d}$, $\gamma:\Omega\times[0,T]\times\mathbb{R}^n\times\mathcal{P}_2(\mathbb{R}^{n+k})\times E_0\rightarrow \mathbb{R}^{n}$ are supposed to satisfy the following assumptions:
\begin{itemize}
\item[\bf{(A1)}]
 For all $x\in \mathbb{R}^n,$ $ \mu\in\mathcal{P}_2(\mathbb{R}^{n+k}),$
 $ b(\cdot,x,\mu)\in \mathcal{H}_{\mathbb{F}}^{p}(0,T;\mathbb{R}^{n}),$
 $\sigma(\cdot,x,\mu)\in \mathcal{H}_{\mathbb{F}}^{p}(0,T;\mathbb{R}^{n\times d}),$
  and $\gamma(\cdot,x,\mu,\cdot)$ is $\mathbb{F}$-predictable  satisfying
  $$
  \mathbb{E}\[\Big(\displaystyle\int_0^T \int_{E_0} |\gamma(t,0,\delta^{n+k}_0,e)|^2N(dt,de)\Big)^{\frac{p}{2}}\]<+\infty.
  $$
\item[\bf{(A2)}] There exists some positive constant $L$ such that
\begin{equation*}
\begin{aligned}
&|b(t,x,\mu)-b(t,x',\mu')|+|\sigma(t,x,\mu)-\sigma(t,x',\mu')|\leq L(|x-x'|+W_2(\mu,\mu')),\\
&|\gamma(t,x,\mu,e)-\gamma(t,x',\mu',e)|\leq L(1\wedge|e|)(|x-x'|+W_2(\mu,\mu')),
\end{aligned}
\end{equation*}
for all $t\in [0,T],\ x,\ x'\in \mathbb{R}^n,\ \mu,\ \mu'\in$ $\mathcal{P}_2(\mathbb{R}^{n+k}),\ e\in {E_0}.$
\end{itemize}
\begin{theorem}[\!\!\cite{HL2016}]\label{thA.1}
Suppose that {\rm{(A1)}} and {\rm{(A2)}} hold. Then, the  mean-field SDEs \eqref{MFSDEJ} with jumps has a
unique solution $x(\cdot)\in \mathcal{S}_{\mathbb{F}}^{p}(0,T;\mathbb{R}^n).$ Moreover, it holds
\begin{equation}\label{eq2}\tag{A.2}
\begin{split}
\mathbb{E}\[\sup\limits_{0\leq t \leq T}|x_t|^p\]
\le C(L,T,p)\mathbb{E}\[&|x_0|^p+\Big(\displaystyle\int_0^T |b(t,0,\delta^{n+k}_0)| dt\Big)^p+\Big(\displaystyle\int_0^T |\sigma(t,0,\delta^{n+k}_0)|^2dt\Big)^{\frac{p}{2}}\\
&+\displaystyle\int_0^T |\xi_t|^p dt+\Big(\displaystyle\int_0^T \int_{E_0} |\gamma(t,0,\delta^{n+k}_0,e)|^2N(dt,de)\Big)^{\frac{p}{2}}\],
\end{split}
\end{equation}
where $\delta^{n+k}_0$ is the Dirac measure at $\boldsymbol0\in\mathbb{R}^{n+k}$.
\end{theorem}

Next, we consider the following  mean-field BSDEs with jumps:
\begin{equation}\label{MFBSDEJ}\tag{A.3}
\left\{
             \begin{split}
           dy_t&=-f(t,y_t,z_t,\zeta_t,\mathbb{P}_{(y_t,z_t,\zeta_t,\eta_t)})dt+z_tdW_t
           +\int_{E_0}\zeta_{t,e}{N_\lambda}(dt,de),~t\in[0,T],\\
            y_T&=\xi_T,
             \end{split}
\right.
\end{equation}
where $\eta=(\eta_t)\in \mathcal{M}^p_{\mathbb{F}}(0,T;\mathbb{R}^k)$ for some $p\ge2$, $\zeta_t:=\int_{E_0}\zeta_{t,e}r_e \lambda(de)$ and $f:\Omega\times[0,T]\times\mathbb{R}\times\mathbb{R}^{1\times d}\times \mathbb{R}
\times\mathcal{P}_2(\mathbb{R}\times\mathbb{R}^{1\times d}\times \mathbb{R}\times\mathbb{R}^k)\rightarrow \mathbb{R},\ r:E_{0}\rightarrow \mathbb{R}$  are measurable coefficients satisfying the following assumptions:
\begin{itemize}
\item[\bf{(A3)}]
 For all $(y,z,\zeta)\in \mathbb{R}\times\mathbb{R}^{ 1\times d}\times \mathbb{R},\ \nu\in \mathcal{P}_2(\mathbb{R}\times\mathbb{R}^{1\times d}\times \mathbb{R}\times\mathbb{R}^k),$
$f(\cdot,y,z,\zeta,\nu)\in \mathcal{H}_{\mathbb{F}}^{p}(0,T;\mathbb{R})$.

\item[\bf{(A4)}]
There exists some positive constant $L$ such that
\begin{center}
$|f(t,y,z,\zeta,\nu)-f(t,y',z',\zeta',\nu')|\leq L(|y-y'|+|z-z'|+|\zeta-\zeta'|+W_2(\nu,\nu')),$
\end{center}
for all $t\in [0,T],\ (y,z,\zeta),\ (y',z',\zeta') \in$
 $\mathbb{R}\times\mathbb{R}^{1\times d}\times\mathbb{R},\
\nu,\ \nu'\in\mathcal{P}_2(\mathbb{R}\times\mathbb{R}^{1\times d}\times \mathbb{R}\times\mathbb{R}^k).$
 Moreover, $\xi_T \in {L^p}(\mathcal{F}_T;\mathbb{R}),~|r_e|\le L(1\wedge|e|).$
\end{itemize}
\begin{theorem}[\!\!\cite{L2018}]\label{thA.2}
Suppose that {\rm{(A3)}} and {\rm{(A4)}} hold. Then, the mean-field BSDEs \eqref{MFBSDEJ} with jumps  has a
unique solution $(y(\cdot),z(\cdot),\zeta(\cdot,\cdot))\in \mathcal{S}_{\mathbb{F}}^{p}(0,T;\mathbb{R})\times \mathcal{H}_{\mathbb{F}}^{p}(0,T;\mathbb{R}^{1\times d})\times \mathcal{K}^{p}_{\lambda}(0,T;E_0;\mathbb{R})$ for $p\ge2$. Moreover, it holds 
\begin{equation}\label{eq 4}\tag{A.4}
\begin{split}
&\mathbb{E}\[\sup\limits_{0\leq t \leq T}|y_t|^p+\Big(\displaystyle\int_0^T |z_t|^2 dt\Big)^{\frac{p}{2}}+
\Big(\displaystyle\int_0^T \int_{E_0} |\zeta_{t,e}|^2 \lambda(de)dt\Big)^{\frac{p}{2}}\]\\
\le\  &C(L,T,p)\mathbb{E}\[|\xi_T|^p+\displaystyle\int_0^T |\eta_t|^p dt+\Big(\displaystyle\int_0^T |f(t,0,0,0,\delta^{1+1\times d+1+k}_0)| dt\Big)^p\],
\end{split}
\end{equation}
where $\delta^{1+1\times d+1+k}_0$ is the Dirac measure at $\boldsymbol0\in\mathbb{R}^{1+1\times d+1+k}$.
\end{theorem}
\section*{Appendix B. The complement proofs.}
\setcounter{theorem}{0}
\renewcommand{\thetheorem}{B.\arabic{theorem}}
\begin{lemma}\label{leB.1}
Assume that {\rm{(H1)}},  {\rm{(H2)}} and {\rm{(H4)}} hold. Then,
\begin{equation*}
	\begin{aligned}
	\lim_{\varepsilon\rightarrow0}\sup\limits_{\rho(\theta,\theta')\le \varepsilon}\mathbb{E}\[&\sup\limits_{0\le t\le T}|x_\theta(t)-x_{\theta'}(t)|^2+\sup\limits_{0\le t\le T}|y_\theta(t)-y_{\theta'}(t)|^2\\
	&
	+\displaystyle\int_0^T|z_\theta(t)-z_{\theta'}(t)|^2 dt+\displaystyle\int_0^T\displaystyle\int_{E_0} |{\zeta}_\theta(t,e)-{\zeta}_{\theta'}(t,e)|^2\lambda(de)dt\]=0.
	\end{aligned}
\end{equation*}
\end{lemma}
\begin{proof}
For any $\theta,\ \theta'\in\Theta,$ we set $(\alpha,\beta,\eta,\kappa):=(x_\theta-x_{\theta'},y_\theta-y_{\theta'},z_\theta-z_{\theta'},
{\zeta}_\theta-{\zeta}_{\theta'}).$ First, from the definition of $\alpha$ we obtain that
\begin{equation*}
             \begin{aligned}
             \alpha(t)=&
             \displaystyle\int_0^t \{A(s)\alpha(s)+\widetilde {\mathbb{E}}[D(s)\widetilde{\alpha}(s)]+G(s)\}ds
             +\displaystyle\int_0^t \{B(s)\alpha(s)+\widetilde {\mathbb{E}}[E(s)\widetilde\alpha(s)]+H(s)\}dW_s\\
             &+\displaystyle\int_0^t\displaystyle\int_{E_0}\{C(s_-,e)\alpha(s_-)+\widetilde {\mathbb{E}}[F(s_-,e)\widetilde{\alpha}(s)]+I(s_-,e)\} {N_\lambda}(ds,de),~t\in[0,T],
            \end{aligned}
\end{equation*}
where $A(t):=\displaystyle\int_0^1 \partial_x b_{\theta'}(t,\delta^\ell_{\theta,\theta'}(t))d\ell,~
             B(t):=\displaystyle\int_0^1 \partial_x \sigma_{\theta'}(t,\delta^\ell_{\theta,\theta'}(t))d\ell,$
\begin{equation*}
             \begin{aligned}
             &D(t):=\displaystyle\int_0^1 (\partial_{\mu} b_{\theta'})_1(t,\delta^\ell_{\theta,\theta'}(t);
             \widetilde{x^\ell_{\theta,\theta'}}(t),
             \widetilde{u}_t)d\ell,\ G(t):=b_\theta(t,\delta_\theta(t))-
             b_{\theta'}(t,\delta_\theta(t)),\\
             &E(t):=\displaystyle\int_0^1 (\partial_{\mu} \sigma_{\theta'})_1(t,\delta^\ell_{\theta,\theta'}(t);
             \widetilde{x^\ell_{\theta,\theta'}}(t),
             \widetilde{u}_t)d\ell,\  H(t):=\sigma_\theta(t,\delta_\theta(t))-
             \sigma_{\theta'}(t,\delta_\theta(t)),\\
             &F(t_-,e):=\displaystyle\int_0^1 (\partial_{\mu} \gamma_{\theta'})_1(t,\delta^\ell_{\theta,\theta'}(t_-),e;
             \widetilde{x^\ell_{\theta,\theta'}}(t),\widetilde{u}_t)d\ell,~\delta^\ell_{\theta,\theta'}(t_-):=(x^\ell_{\theta,\theta'}(t_-),u_t,\mathbb{P}_{(x^\ell_{\theta,\theta'}(t),u_t)}),\\
             &
             I(t_-,e):=\gamma_\theta(t,\delta_\theta(t_-),e)-
             \gamma_{\theta'}(t,\delta_\theta(t_-),e),~C(t_-,e):=\displaystyle\int_0^1 \partial_x \gamma_{\theta'}(t,\delta^\ell_{\theta,\theta'}(t_-),e)d\ell.
            \end{aligned}
\end{equation*}
By applying Theorem \ref{thA.1}, we deduce that
\begin{equation*}
          {\mathbb{E}}\[ \sup_{0\le t\le T}|\alpha(t)|^2 \]\le C(L,T)  {\mathbb{E}}\[\displaystyle\int_0^T  \Big(|G(t)|^2+|H(t)|^2+\displaystyle\int_{E_0}|I(t,e)|^2\lambda(de)\Big)dt\],
\end{equation*}
where $I(t,e):=\gamma_\theta(t,\delta_\theta(t),e)-\gamma_{\theta'}(t,\delta_\theta(t),e).$
Note that
$$
W_2(\mathbb{P}_{\pi_\theta(t)},\delta_0^{1+k})=W_2(\mathbb{P}_{(x_\theta(t),u_t)},\delta_0^{1+k})\leq(\mathbb{E}[|x_\theta(t)|^2+|u_t|^2])^\frac{1}{2}
\leq{C(L,T,u,x_0)}.
$$
Then, for every $N>C(L,T,u),$ when $|x_\theta(t)|\leq N$ and $|u_t|\leq N$, we deduce from (H4) that
\begin{equation*}
             \begin{aligned}
             |I(t,e)|
             \le (1\wedge|e|)\bar{\omega}_N(\rho(\theta,\theta'))
             +2L(1\wedge|e|)\Lambda_\theta(t)
             (\mathbb{I}_{\{|x_\theta(t)|\ge N \}}+\mathbb{I}_{\{|u_t|\ge N \}}),
            \end{aligned}
\end{equation*}
where $\Lambda_\theta(t):=1+|x_\theta(t)|+|u_t|+\{{\mathbb{E}}[|x_\theta(t)|^2
+|u_t|^2]\}^{\frac{1}{2}}.$
This implies that
\begin{equation*}
\begin{aligned}
&\sup_{\rho(\theta,\theta')\le \varepsilon}{\mathbb{E}}\[\displaystyle\int_0^T\int_{E_0}  |I(t,e)|^2\lambda(de)dt\]\\
\le~&C(T)\sup_{\rho(\theta,\theta')\le \varepsilon}(\bar{\omega}_N(\rho(\theta,\theta')))^2
+C(L)\sup_{\rho(\theta,\theta')\le \varepsilon}{\mathbb{E}}\[\displaystyle\int_0^T|\Lambda_\theta(t)|^2
(\mathbb{I}_{\{|x_\theta(t)|\ge N \}}+\mathbb{I}_{\{|u_t|\ge N \}})dt\]\\
\le~&C(T)\!\sup_{\rho(\theta,\theta')\le \varepsilon}(\bar{\omega}_N(\rho(\theta,\theta')))^2
\!+\!\sup_{\rho(\theta,\theta')\le \varepsilon}\!{C}(L,T,p,x_0,u)\({\mathbb{E}}\[\displaystyle\int_0^T\!
(\mathbb{I}_{\{|x_\theta(t)|\ge N \}}\!+\!\mathbb{I}_{\{|u_t|\ge N \}})dt\]\)^\frac{p-2}{p}\\
\le~&{C}(L,T,p,x_0,u)\(\sup_{\rho(\theta,\theta')\le \varepsilon}(\bar{\omega}_N(\rho(\theta,\theta')))^2+N^{\frac{2-p}{p}}\).
\end{aligned}
\end{equation*}
Sending in the above inequality first $\varepsilon\to 0$ and then $N\to \infty,$  we  obtain 
\begin{equation*}
	\lim_{\varepsilon\rightarrow0}\sup_{\rho(\theta,\theta')\le \varepsilon}{\mathbb{E}}\[\displaystyle\int_0^T\int_{E_0}  |I(t,e)|^2\lambda(de)dt\]=0.
\end{equation*}
By a similar argument  we  get that
\begin{equation}\label{B.1-1}\tag{B.1}
	\lim_{\varepsilon\rightarrow0}\sup_{\rho(\theta,\theta')\le \varepsilon}{\mathbb{E}}\[ \sup_{0\le t\le T}|\alpha(t)|^2 \]=0.
\end{equation}
On the other hand, by the definition of $(\alpha,\beta,\eta,\kappa)$ we obtain that
\begin{equation*}
             \begin{aligned}
             \beta(t)&=J^1+J^2+
             \displaystyle\int_t^T \Big(L^1(s)\alpha(s)+L^2(s) \beta(s)+L^3(s) \eta(s)+L^4(s)\kappa(s)
             +\widetilde {\mathbb{E}}[M^1(s)\widetilde \alpha(s)]\\
             &\quad+\widetilde {\mathbb{E}}[M^2(s)\widetilde \beta(s)]+R(s)\Big)ds-
              \displaystyle\int_t^T \eta(s) dW_s-\displaystyle\int_t^T\int_{E_0}\kappa(s,e) N_\lambda(ds,de),~t\in[0,T],
            \end{aligned}
\end{equation*}
where $J^1:= \varphi_{\theta'}(x_\theta(T),\mathbb{P}_{x_\theta(T)})- \varphi_{\theta'}(x_{\theta'}(T),\mathbb{P}_{x_{\theta'}(T)}),~
             J^2:= \varphi_{\theta}(x_\theta(T),\mathbb{P}_{x_\theta(T)})- \varphi_{\theta'}(x_{\theta}(T),\mathbb{P}_{x_{\theta}(T)}),$
\begin{equation*}
             \begin{aligned}
             &L^1(t):=\displaystyle\int_0^1 \partial_x f_{\theta'}(t,\Delta^\ell_{\theta,\theta'}(t))d\ell,~
            L^2(t):=\displaystyle\int_0^1 \partial_y f_{\theta'}(t,\Delta^\ell_{\theta,\theta'}(t))d\ell,\,
            L^3(t):=\displaystyle\int_0^1 \partial_z f_{\theta'}(t,\Delta^\ell_{\theta,\theta'}(t))d\ell,\\
            &L^4(t):=\displaystyle\int_0^1 \partial_\zeta f_{\theta'}(t,\Delta^\ell_{\theta,\theta'}(t))d\ell,\,
            M^j(t):=\displaystyle\int_0^1 (\partial_{\nu} f_{\theta'})_j(t,\Delta^\ell_{\theta,\theta'}(t);
            \widetilde{\vartheta^\ell_{\theta,\theta'}}(t))d\ell,~ j=1,2,\\
            &R(t):= f_{\theta}(t,\Delta_{\theta}(t))-f_{\theta'}(t,\Delta_{\theta}(t)
            ).
            \end{aligned}
\end{equation*}
Thanks to Theorem \ref{thA.2}, we obtain that
\begin{equation*}
\begin{aligned}
          &{\mathbb{E}}\[ \sup_{0\le t\le T}|\beta(t)|^2+\displaystyle\int_0^T|\eta(t)|^2 dt+\displaystyle\int_0^T\displaystyle\int_{E_0}|\kappa(t,e)|^2\lambda(de) dt \]\\
          \le\ & C(L,T)  {\mathbb{E}}\[|J^1+J^2|^2+\Big(\displaystyle\int_0^T  |L^1(t)\alpha(t)
          +\widetilde {\mathbb{E}}[M^1(t)\widetilde \alpha(t)]+R(t)|dt\Big)^2\].
\end{aligned}
\end{equation*}
With the help of the assumptions {(H1)}-{(H2)} and \eqref{B.1-1}, we deduce that
\begin{equation*}
             \begin{aligned}
             \lim_{\varepsilon\rightarrow0}\sup_{\rho(\theta,\theta')\le \varepsilon}
             \mathbb{E}\[|J^1|^2+\Big(\displaystyle\int_0^T  |L^1(t)\alpha(t)
          +\widetilde {\mathbb{E}}[M^1(t)\widetilde \alpha(t)]|dt\Big)^2\]=0.
            \end{aligned}
\end{equation*}
On the other hand, by a  similar argument as  that used for the proof of \eqref{B.1-1}, we  get that
\begin{equation*}
\lim_{\varepsilon\rightarrow0}\sup_{\rho(\theta,\theta')\le \varepsilon}
             {\mathbb{E}}\[|J^2|^2+\Big(\displaystyle\int_0^T  |R(t)|dt\Big)^2\]=0,
\end{equation*}
which completes the proof.
\end{proof}
\begin{lemma}\label{leB.2}
Assume that {\rm{(H1)}},  {\rm{(H2)}} and {\rm{(H4)}} hold. Then, $\theta\longrightarrow m_\theta$ is continuous and bounded.
\end{lemma}
\begin{proof}
First, from the assumptions {(H1)}-{(H2)}, \eqref{LP} and the definition of $m_\theta$,
we get that
\begin{equation*}
\begin{aligned}
|m_\theta|
    &\le C(L,T)\(1+{\mathbb{E}}\Big[\displaystyle\int_0^T \!\! (|x_\theta(t)|^2+|y_\theta(t)|^2+|z_\theta(t)|^2+|\zeta_\theta(t)|^2+|u_t|^2)dt+|x_\theta(T)|^2
           +|y_\theta(0)|^2\Big]\)\\
           &\le C(L,T,x_0,u),
\end{aligned}
\end{equation*}
for all $\theta\in\Theta,$ and so $m_\theta$ is bounded.
Note that
\begin{equation*}
\begin{split}
   |g_\theta(t,\Delta_{\theta}(t))
-g_{\theta'}(t,\Delta_{\theta'}(t))|
\le|g_\theta(t,\Delta_{\theta}(t))
-g_{\theta'}(t,\Delta_{\theta}(t))|
+|g_{\theta'}(t,\Delta_{\theta}(t))
-g_{\theta'}(t,\Delta_{\theta'}(t))|.
\end{split}
 \end{equation*}
It follows from (H1), H\"older's inequality and Lemma \ref{leB.1} that
\begin{equation*}
\begin{split}
   \lim_{\varepsilon\rightarrow0}\sup_{\rho(\theta,\theta')\le \varepsilon}{\mathbb{E}}\[\displaystyle\int_0^T
|g_{\theta'}(t,\Delta_{\theta}(t))
-g_{\theta'}(t,\Delta_{\theta'}(t))|dt\]
=0.
\end{split}
 \end{equation*}
 On the other hand, by a similar argument as  that used for the proof of Lemma \ref{leB.1}, we  deduce 
\begin{equation*}
\begin{split}
    \lim_{\varepsilon\rightarrow0}\sup_{\rho(\theta,\theta')\le \varepsilon}{\mathbb{E}}\[\displaystyle\int_0^T
|g_{\theta}(t,\Delta_{\theta}(t))
-g_{\theta'}(t,\Delta_{\theta}(t))|dt\]=0.
\end{split}
 \end{equation*}
Thus, we have
\begin{equation*}
\begin{split}
    \lim_{\varepsilon\rightarrow0}\sup_{\rho(\theta,\theta')\le \varepsilon}{\mathbb{E}}\[\displaystyle\int_0^T
|g_{\theta}(t,\Delta_{\theta}(t))
-g_{\theta'}(t,\Delta_{\theta'}(t))|dt\]=0.
\end{split}
 \end{equation*}
Similarly,  we  also get that
\begin{equation*}
\begin{split}
    \lim_{\varepsilon\rightarrow0}\sup_{\rho(\theta,\theta')\le \varepsilon}|{m}_\theta-{m}_{\theta'}|=0.
\end{split}
 \end{equation*}
The proof is complete now.
\end{proof}

\begin{lemma}\label{leB.3}
Assume that {\rm(H1)-(H4)} hold. Then,
\begin{equation*}
	\begin{aligned}
	\lim_{\varepsilon\rightarrow0}\sup_{\rho(\theta,\theta')\le \varepsilon}\mathbb{E}\[&\sup_{0\le t\le T}|\hat{x}_\theta(t)-\hat{x}_{\theta'}(t)|^2
	+\sup_{0\le t\le T}|\hat{y}_\theta(t)-\hat{y}_{\theta'}(t)|^2\\
	&+\displaystyle\int_0^T|\hat{z}_\theta(t)-\hat{z}_{\theta'}(t)|^2 dt+\displaystyle\int_0^T\displaystyle\int_{E_0} |\hat{\zeta}_\theta(t,e)-\hat{\zeta}_{\theta'}(t,e)|^2\lambda(de)dt\]=0.
	\end{aligned}
\end{equation*}
\end{lemma}
\begin{proof}
For any $\theta,~\theta'\in\Theta$, we set $(\hat\alpha,\hat\beta,\hat\eta,\hat\kappa):=(\hat{x}_{\theta}-\hat{x}_{\theta'},\hat{y}_\theta-\hat{y}_{\theta'},
\hat{z}_\theta-\hat{z}_{\theta'},\hat{\zeta}_\theta-\hat{\zeta}_{\theta'}).$
 By the definition of $\hat\alpha$ we obtain that
\begin{equation*}
             \begin{aligned}
             \hat\alpha(t)=&
             \displaystyle\int_0^t \Big(\hat{A}(s)\hat\alpha(s)+\widetilde {\mathbb{E}}[\hat{D}(s)\widetilde{\hat\alpha}(s)]+\hat{G}(s)\Big)ds+
             \displaystyle\int_0^t \Big(\hat{B}(s)\hat\alpha(s)+\widetilde {\mathbb{E}}[\hat{E}(s)\widetilde{\hat\alpha}(s)]+\hat{H}(s)\Big)dW_s\\
             &+\displaystyle\int_0^t\displaystyle\int_{E_0}
             \Big(\hat{C}(s_-,e)\hat\alpha(s_-)+\widetilde {\mathbb{E}}[\hat{F}(s_-,e)\widetilde{\hat\alpha}(s)]+\hat{I}(s_-,e)\Big)N_\lambda(ds,de),~t\in[0,T],
            \end{aligned}
\end{equation*}
where $\hat{A}(t):=\partial_x b_{\theta'}(t,\bar\delta_{\theta'}(t)),~\hat{B}(t):=\partial_x \sigma_{\theta'}(t,\bar\delta_{\theta'}(t)),$ $\hat{C}(t_-,e):=\partial_x \gamma_{\theta'}(t,\bar\delta_{\theta'}(t_-),e),$
\begin{equation*}
             \begin{aligned}
             &
             \hat{D}(t):=(\partial_{\mu} b_{\theta'})_1(t,\bar\delta_{\theta'}(t)
             ;\widetilde{\bar{x}_{\theta'}}(t),\widetilde{\bar{u}}(t)),~\bar\delta_{\theta'}(t_-):=(\bar{x}_{\theta'}(t_-),\bar{u}_t,\mathbb{P}_{(\bar{x}_{\theta'}(t_-),\bar{u}_t)}),\\
             &\hat{E}(t):=(\partial_{\mu} \sigma_{\theta'})_1(t,\bar\delta_{\theta'}(t)
             ;\widetilde{\bar{x}_{\theta'}}(t),\widetilde{\bar{u}}(t)),~
             \hat{F}(t_-,e):=(\partial_{\mu} \gamma_{\theta'})_1(t,\bar\delta_{\theta'}(t_-)
             ,e;\widetilde{\bar{x}_{\theta'}}(t),\widetilde{\bar{u}}(t)),\\
             &\hat{G}(t):=(\partial_x b_{\theta}(t,\bar\delta_{\theta}(t))-\hat{A}(t))\hat{x}_\theta(t)
             +\widetilde {\mathbb{E}}[((\partial_{\mu} b_{\theta})_1(t,\bar\delta_{\theta}(t);
             \widetilde{\bar{x}_{\theta}}(t),\widetilde{\bar{u}}(t))-\hat{D}(t))\widetilde{\hat{x}_\theta}(t)]\\
             &\qquad\qquad
             +\widetilde {\mathbb{E}}[((\partial_{\mu} b_{\theta})_2(t,\bar\delta_{\theta}(t);
             \widetilde{\bar{x}_{\theta}}(t),\widetilde{\bar{u}}(t))-(\partial_{\mu} b_{\theta'})_2(t,\bar\delta_{\theta'}(t);
             \widetilde{\bar{x}_{\theta'}}(t),\widetilde{\bar{u}}(t)))\widetilde{v}_t]\\
             &\qquad\qquad
             +(\partial_u b_{\theta}(t,\bar\delta_{\theta}(t))-\partial_u b_{\theta'}(t,\bar\delta_{\theta'}(t))){v}_t,\\
             &\hat H(t):=(\partial_x \sigma_{\theta}(t,\bar\delta_{\theta}(t))-\hat{B}(t))\hat{x}_\theta(t)
             +\widetilde {\mathbb{E}}[((\partial_{\mu} \sigma_{\theta})_1(t,\bar\delta_{\theta}(t);
             \widetilde{\bar{x}_{\theta}}(t),\widetilde{\bar{u}}(t))-\hat{E}(t))\widetilde{\hat{x}_\theta}(t)]\\
             &\qquad\qquad
             +\widetilde {\mathbb{E}}[((\partial_{\mu} \sigma_{\theta})_2(t,\bar\delta_{\theta}(t);
             \widetilde{\bar{x}_{\theta}}(t),\widetilde{\bar{u}}(t))-(\partial_{\mu} \sigma_{\theta'})_2(t,\bar\delta_{\theta'}(t);
             \widetilde{\bar{x}_{\theta'}}(t),\widetilde{\bar{u}}(t)))\widetilde{v}_t]\\
             &\qquad\qquad
             +(\partial_u \sigma_{\theta}(t,\bar\delta_{\theta}(t))-\partial_u \sigma_{\theta'}(t,\bar\delta_{\theta'}(t))){v}_t,\\
             &\hat I(t_-,e):=(\partial_x \gamma_{\theta}(t,\bar\delta_{\theta}(t_-),e)-\hat{C}(t_-,e))\hat{x}_\theta(t_-)
             +\widetilde {\mathbb{E}}[((\partial_{\mu} \gamma_{\theta})_1(t,\bar\delta_{\theta}(t_-),e;
             \widetilde{\bar{x}_{\theta}}(t),\widetilde{\bar{u}}(t))\\
             &\qquad\qquad
             -\hat{F}(t_-,e))\widetilde{\hat{x}_\theta}(t_-)]+(\partial_u \gamma_{\theta}(t,\bar\delta_{\theta}(t_-),e)-\partial_u \gamma_{\theta'}(t,\bar\delta_{\theta'}(t_-),e)){v}_t\\
             &\qquad\qquad
             +\widetilde {\mathbb{E}}[((\partial_{\mu} \gamma_{\theta})_2(t,\bar\delta_{\theta}(t_-),e;
             \widetilde{\bar{x}_{\theta}}(t),\widetilde{\bar{u}}(t))-(\partial_{\mu} \gamma_{\theta'})_2(t,\bar\delta_{\theta'}(t_-),e;
             \widetilde{\bar{x}_{\theta'}}(t_-),\widetilde{\bar{u}}(t)))\widetilde{v}_t].
            \end{aligned}
\end{equation*}
Applying Theorem \ref{thA.1} yields that
\begin{equation*}
          {\mathbb{E}}\[ \sup_{0\le t\le T}|\hat\alpha(t)|^2 \]\le C(L,T)  {\mathbb{E}}\[\displaystyle\int_0^T  \Big(|\hat{G}(t)|^2+|\hat{H}(t)|^2+\displaystyle\int_{E_0}|\hat{I}(t,e)|^2\lambda(de)\Big)dt\],
\end{equation*}
where $\hat{I}(t,e)$ is defined like $\hat{I}(t_-,e)$, but with $t$ instead of $t_-.$
We remark that
\begin{equation*}
             \begin{aligned}
             &|\widetilde {\mathbb{E}}[((\partial_{\mu} \gamma_{\theta})_1(t,\bar\delta_{\theta}(t),e;
             \widetilde{\bar{x}_{\theta}}(t),\widetilde{\bar{u}}(t))
             -\hat{F}(t,e))\widetilde{\hat{x}_\theta}(t)]|\\
             =~&|\widetilde {\mathbb{E}}[((\partial_{\mu} \gamma_{\theta})_1(t,\bar\delta_{\theta}(t),e;
             \widetilde{\bar{x}_{\theta}}(t),\widetilde{\bar{u}}(t))
             -(\partial_{\mu} \gamma_{\theta'})_1(t,\bar\delta_{\theta'}(t)
             ,e;\widetilde{\bar{x}_{\theta'}}(t),\widetilde{\bar{u}}(t)))\widetilde{\hat{x}_\theta}(t)]|\\
             \le~&\widetilde {\mathbb{E}}[|(\partial_{\mu} \gamma_{\theta})_1(t,\bar\delta_{\theta}(t),e;
             \widetilde{\bar{x}_{\theta}}(t),\widetilde{\bar{u}}(t))
             -(\partial_{\mu} \gamma_{\theta'})_1(t,\bar\delta_{\theta}(t)
             ,e;\widetilde{\bar{x}_{\theta}}(t),\widetilde{\bar{u}}(t))|
             |\widetilde{\hat{x}_\theta}(t)|]\\
             &+\widetilde {\mathbb{E}}[|(\partial_{\mu} \gamma_{\theta'})_1(t,\bar\delta_{\theta}(t),e;
             \widetilde{\bar{x}_{\theta}}(t),\widetilde{\bar{u}}(t))
             -(\partial_{\mu} \gamma_{\theta'})_1(t,\bar\delta_{\theta'}(t)
             ,e;\widetilde{\bar{x}_{\theta'}}(t),\widetilde{\bar{u}}(t))|
             |\widetilde{\hat{x}_\theta}(t)|],
            \end{aligned}
\end{equation*}
and $W_2(\mathbb{P}_{\bar\pi_\theta(t)},\delta_0^{1+k})\leq(\mathbb{E}[|\bar{x}_\theta(t)|^2+|\bar{u}_t|^2])^\frac{1}{2}\leq {C(L,T,\bar{u})}.$
Then, for every $N>{C(L,T,\bar{u})},$ when $|\bar{x}_\theta(t)|\leq N$,
$|\widetilde{\bar{x}_{\theta}}(t)|\le{N}$, $|\bar{u}_t|\leq N$ and $|\widetilde{\bar{u}}(t)|\le{N}$, we deduce from (H2) and (H4) that
\begin{equation*}
\begin{aligned}
&|(\partial_{\mu} \gamma_{\theta})_1(t,\bar\delta_{\theta}(t),e;
\widetilde{\bar{x}_{\theta}}(t),\widetilde{\bar{u}}(t))
-(\partial_{\mu} \gamma_{\theta'})_1(t,\bar\delta_{\theta}(t)
,e;\widetilde{\bar{x}_{\theta}}(t),\widetilde{\bar{u}}(t))|\\
\le~&(1\wedge|e|)\bar{\omega}_N(\rho(\theta,\theta'))
+2L(1\wedge|e|)
(\mathbb{I}_{\{|\bar{x}_\theta(t)|\ge N \}}+\mathbb{I}_{\{|\bar{u}(t)|\ge N \}}
+\mathbb{I}_{\{|\widetilde{\bar{x}_\theta}(t)|\ge N \}}+\mathbb{I}_{\{|\widetilde{\bar{u}}(t)|\ge N \}}).
\end{aligned}
\end{equation*}
Hence,
\begin{equation*}
\begin{aligned}
&{\mathbb{E}}\[ \displaystyle\int_0^T\int_{E_0} \widetilde {\mathbb{E}}[|(\partial_{\mu} \gamma_{\theta})_1(t,\bar\delta_{\theta}(t),e;
\widetilde{\bar{x}_{\theta}}(t),\widetilde{\bar{u}}(t))
-(\partial_{\mu} \gamma_{\theta'})_1(t,\bar\delta_{\theta}(t)
,e;\widetilde{\bar{x}_{\theta}}(t),\widetilde{\bar{u}}(t))|^2
|\widetilde{\hat{x}_\theta}(t)|^2] \lambda(de) dt \]\\
\le~&C(L,T,u,\bar{u})(\bar{\omega}_N(\rho(\theta,\theta')))^2\\
&
+C(L){\mathbb{E}}\[ \displaystyle\int_0^T \widetilde {\mathbb{E}}[
|\widetilde{\hat{x}_\theta}(t)|^2(\mathbb{I}_{\{|\bar{x}_\theta(t)|\ge N \}}+\mathbb{I}_{\{|\bar{u}(t)|\ge N \}}
+\mathbb{I}_{\{|\widetilde{\bar{x}_\theta}(t)|\ge N \}}+\mathbb{I}_{\{|\widetilde{\bar{u}}(t)|\ge N \}})]  dt \bigg]\\
\le~&C(L,T,u,\bar{u})(\bar{\omega}_N(\rho(\theta,\theta')))^2
+C(L){\mathbb{E}}\[ \displaystyle\int_0^T {\mathbb{E}}[
|{\hat{x}_\theta}(t)|^2](\mathbb{I}_{\{|\bar{x}_\theta(t)|\ge N \}}+\mathbb{I}_{\{|\bar{u}(t)|\ge N \}}
)  dt \]\\
&+C(L){\mathbb{E}}\[ \displaystyle\int_0^T  
|{\hat{x}_\theta}(t)|^2(\mathbb{I}_{\{|\bar{x}_\theta(t)|\ge N \}}+\mathbb{I}_{\{|\bar{u}(t)|\ge N \}}
)  dt \]\\
\le~&C(L,T,u,\bar{u})(\bar{\omega}_N(\rho(\theta,\theta')))^2
+C(L,p)\({\mathbb{E}}\[ \displaystyle\int_0^T\{ {\mathbb{E}}[
|{\hat{x}_\theta}(t)|^p]+|{\hat{x}_\theta}(t)|^p \}dt\]\)^{\frac{2}{p}}\\
&\cdot\({\mathbb{E}}\[ \displaystyle\int_0^T(\mathbb{I}_{\{|\bar{x}_\theta(t)|\ge N \}}+\mathbb{I}_{\{|\bar{u}(t)|\ge N \}}
) dt\]\)^{\frac{p-2}{p}}\\
\le~&C(L,T,p,u,\bar{u})\{(\bar{\omega}_N(\rho(\theta,\theta')))^2+N^{\frac{2-p}{p}}\}.
\end{aligned}
\end{equation*}
From here we see that
\begin{equation}\label{B.3-1}\tag{B.2}
\begin{aligned}
\lim_{\varepsilon\rightarrow0}\sup_{\rho(\theta,\theta')\le \varepsilon}{\mathbb{E}}\bigg[ \displaystyle\int_0^T\int_{E_0} \widetilde {\mathbb{E}}[|&(\partial_{\mu} \gamma_{\theta})_1(t,\bar\delta_{\theta}(t),e;
\widetilde{\bar{x}_{\theta}}(t),\widetilde{\bar{u}}(t))\\
&
-(\partial_{\mu} \gamma_{\theta'})_1(t,\bar\delta_{\theta}(t)
,e;\widetilde{\bar{x}_{\theta}}(t),\widetilde{\bar{u}}(t))|^2
|\widetilde{\hat{x}_\theta}(t)|^2] \lambda(de) dt \bigg]=0.
\end{aligned}
\end{equation}
On the other hand, when $|\bar{x}_{\theta}(t)-\bar{x}_{\theta'}(t)|\leq\varepsilon'$ and $|\widetilde{\bar{x}_{\theta}}(t)-\widetilde{\bar{x}_{\theta'}}(t)
|\leq\varepsilon'$, it follows from {(H3)} that 
\begin{equation*}
	\begin{aligned}
		&|(\partial_{\mu} \gamma_{\theta'})_1(t,\bar\delta_{\theta}(t),e;
		\widetilde{\bar{x}_{\theta}}(t),\widetilde{\bar{u}}(t))
		-(\partial_{\mu} \gamma_{\theta'})_1(t,\bar\delta_{\theta'}(t)
		,e;\widetilde{\bar{x}_{\theta'}}(t),\widetilde{\bar{u}}(t))|\\
		\le~&(1\wedge|e|)\bar{\omega}(|\bar{x}_{\theta}(t)-\bar{x}_{\theta'}(t)|
		+(\mathbb{E}[|\bar{x}_{\theta}(t)-\bar{x}_{\theta'}(t)|^2])^\frac{1}{2}
		+|\widetilde{\bar{x}_{\theta}}(t)-\widetilde{\bar{x}_{\theta'}}(t)|)
		\le(1\wedge|e|)\bar{\omega}(2\varepsilon'+\pi_{\theta,\theta'}),
	\end{aligned}
\end{equation*}
where $\pi_{\theta,\theta'}:=(\mathbb{E}[\sup\limits_{0\le t\le T}|\bar{x}_{\theta}(t)-\bar{x}_{\theta'}(t)|^2])^\frac{1}{2}.$
This together with H\"older's inequality implies that
\begin{equation*}
	\begin{aligned}
		&{\mathbb{E}}\[ \displaystyle\int_0^T\int_{E_0} \widetilde {\mathbb{E}}[|(\partial_{\mu} \gamma_{\theta'})_1(t,\bar\delta_{\theta}(t),e;
		\widetilde{\bar{x}_{\theta}}(t),\widetilde{\bar{u}}_t)
		-(\partial_{\mu} \gamma_{\theta'})_1(t,\bar\delta_{\theta'}(t)
		,e;\widetilde{\bar{x}_{\theta'}}(t),\widetilde{\bar{u}}_t)|^2
		|\widetilde{\hat{x}_\theta}(t)|^2] \lambda(de) dt \]\\
		\le~&C(L,T,u,\bar{u})(\bar{\omega}(2\varepsilon'\!+\!\pi_{\theta,\theta'}))^2
		\!+\!C(L){\mathbb{E}}\[ \displaystyle\int_0^T\!\!\widetilde {\mathbb{E}}[|\widetilde{\hat{x}_\theta}(t)|^2(\mathbb{I}_{\{|\bar{x}_{\theta}(t)-\bar{x}_{\theta'}(t)|\ge\varepsilon'\}}
		\!+\!\mathbb{I}_{\{|\widetilde{\bar{x}_{\theta}}(t)-\widetilde{\bar{x}_{\theta'}}(t)|\geq\varepsilon'\}})] dt \]\\
		\le~&C(L,T,u,\bar{u})(\bar{\omega}(2\varepsilon'+\pi_{\theta,\theta'}))^2
		+C(L){\mathbb{E}}\[ \displaystyle\int_0^T\{ {\mathbb{E}}[
		|{\hat{x}_\theta}(t)|^2]+|{\hat{x}_\theta}(t)|^2\}\mathbb{I}_{\{|{\bar{x}_{\theta}}(t)-{\bar{x}_{\theta'}}(t)|\geq\varepsilon' \}}  dt \]\\
		\le~&C(L,T,u,\bar{u})(\bar{\omega}(2\varepsilon'+\pi_{\theta,\theta'}))^2\\
		&+C(L)\({\mathbb{E}}\[ \displaystyle\int_0^T\{ {\mathbb{E}}[
		|{\hat{x}_\theta}(t)|^2]+|{\hat{x}_\theta}(t)|^2 \}^{\frac{p}{2}}dt\]\)^{\frac{2}{p}}
		\({\mathbb{E}}\[ \displaystyle\int_0^T\mathbb{I}_{\{|{\bar{x}_{\theta}}(t)-{\bar{x}_{\theta'}}(t)|\geq\varepsilon' \}}dt\]\)^{\frac{p-2}{p}}\\
		\le~ & C(L,T,p,u,\bar{u})\((\bar{\omega}(2\varepsilon'+\pi_{\theta,\theta'}))^2+|\varepsilon'|^{\frac{2-p}{p}} {\mathbb{E}}[\sup_{0\le t\le T}|\bar{x}_{\theta}(t)-\bar{x}_{\theta'}(t)|]^{\frac{p-2}{p}}\).
	\end{aligned}
\end{equation*}
By using Lemma \ref{leB.1} we obtain that
\begin{equation*}
\begin{aligned}
          \lim_{\varepsilon\rightarrow0}\sup_{\rho(\theta,\theta')\le \varepsilon}
{\mathbb{E}}\[ \displaystyle\int_0^T\int_{E_0} \widetilde {\mathbb{E}}[&|(\partial_{\mu} \gamma_{\theta'})_1(t,\bar\delta_{\theta}(t),e;
\widetilde{\bar{x}_{\theta}}(t),\widetilde{\bar{u}}(t))\\
&
-(\partial_{\mu} \gamma_{\theta'})_1(t,\bar\delta_{\theta'}(t)
,e;\widetilde{\bar{x}_{\theta'}}(t),\widetilde{\bar{u}}(t))|^2
|\widetilde{\hat{x}_\theta}(t)|^2] \lambda(de) dt \]=0.
\end{aligned}
\end{equation*}
Combining this with \eqref{B.3-1}, we see that
\begin{equation*}
          \lim_{\varepsilon\rightarrow0}\sup_{\rho(\theta,\theta')\le \varepsilon}
{\mathbb{E}}\[ \displaystyle\int_0^T \int_{E_0}|\widetilde {\mathbb{E}}[((\partial_{\mu} \gamma_{\theta})_1(t,\bar\delta_{\theta}(t),e;
\widetilde{\bar{x}_{\theta}}(t),\widetilde{\bar{u}}(t))
-\hat{F}(t,e))\widetilde{\hat{x}_\theta}(t)]|^2\lambda(de)  dt \]=0.
\end{equation*}
By using a similar argument, we get
\begin{equation*}
          \lim_{\varepsilon\rightarrow0}\sup_{\rho(\theta,\theta')\le \varepsilon}
 {\mathbb{E}}\[\displaystyle\int_0^T  \Big(|\hat{G}(t)|^2+|\hat{H}(t)|^2+\displaystyle\int_{E_0}|\hat{I}(t,e)|^2\lambda(de)\Big)dt\]=0,
\end{equation*}
and so
\begin{equation}\label{B.3-2}\tag{B.3}
	\lim_{\varepsilon\rightarrow0}\sup_{\rho(\theta,\theta')\le \varepsilon}
	{\mathbb{E}}\[ \sup_{0\le t\le T}|\hat\alpha(t)|^2 \]=0.
\end{equation}
On the other hand,  from the definition of $(\hat\alpha,\hat\beta,\hat\eta,\hat\kappa)$ we obtain
\begin{equation*}
             \begin{aligned}
             \hat\beta(t)=\ &\hat{J}^1+\hat{J}^2+
             \displaystyle\int_t^T \Big(\hat{L}^1(s)\hat\alpha(s)+\hat{L}^2(s) \hat\beta(s)+\hat{L}^3(s) \hat\eta(s)+\hat{L}^4(s) \hat\kappa(s)+\widetilde {\mathbb{E}}[\hat{M}^1(s)\widetilde {\hat\alpha}(s)]\\
             &+\widetilde{\mathbb{E}}[\hat{M}^2(s)\widetilde {\hat\beta}(s)]+\hat{R}(s)\Big)ds-\displaystyle\int_t^T \hat\eta(s) dW_s-\displaystyle\int_t^T\int_{E_0}\hat\kappa(s,e)  N_\lambda(ds,de),~t\in[0,T],
            \end{aligned}
\end{equation*}
where $\hat{J}^1:=\partial_x \varphi_{\theta'}(\bar{x}_{\theta'}(T),\mathbb{P}_{\bar{x}_{\theta'}(T)})\hat\alpha(T)+\widetilde {\mathbb{E}}[\partial_\mu \varphi_{\theta'}(\bar{x}_{\theta'}(T),\mathbb{P}_{\bar{x}_{\theta'}(T)};\widetilde {\bar{x}_{\theta'}}(T) )\widetilde{\hat\alpha}(T)],$
\begin{equation*}
             \begin{aligned}
             &\hat{J}^2:=(\partial_x \varphi_{\theta}(\bar{x}_{\theta}(T),\mathbb{P}_{\bar{x}_{\theta}(T)})-\partial_x \varphi_{\theta'}(\bar{x}_{\theta'}(T),\mathbb{P}_{\bar{x}_{\theta'}(T)}))\hat{x}_\theta(T)\\
             &\ \ \ \ \ \
             +\widetilde {\mathbb{E}}[(\partial_\mu \varphi_{\theta}(\bar{x}_{\theta}(T),\mathbb{P}_{\bar{x}_{\theta}(T)};\widetilde {\bar{x}_{\theta}}(T) )-\partial_\mu \varphi_{\theta'}(\bar{x}_{\theta'}(T),\mathbb{P}_{\bar{x}_{\theta'}(T)};\widetilde {\bar{x}_{\theta'}}(T) ))\widetilde {\hat{x}_\theta}(T)],\\
             &\hat{L}^1(t):=\partial_x f_{\theta'}(t,\bar\Delta_{\theta'}(t)),\
             \hat{L}^2(t):=\partial_y f_{\theta'}(t,\bar\Delta_{\theta'}(t)),\
             \hat{L}^3(t):=\partial_z f_{\theta'}(t,\bar\Delta_{\theta'}(t)),\\
             &\hat{L}^4(t):=\partial_\zeta f_{\theta'}(t,\bar\Delta_{\theta'}(t)),\
             \hat{M}^j(t):=(\partial_{\nu} f_{\theta'})_j(t,\bar\Delta_{\theta'}(t);
             \widetilde{\bar\vartheta}_{\theta'}(t)),\, j=1,2,3,
 \end{aligned}
\end{equation*}
\begin{equation*}
             \begin{aligned}
             &\hat{R}(t):=
             (\partial_x f_{\theta}(t,\bar\Delta_{\theta}(t))-\hat{L}^1(t))\hat{x}_\theta(t)
             +\widetilde {\mathbb{E}}[((\partial_{\nu} f_{\theta})_1(t,\bar\Delta_{\theta}(t);
             \widetilde{\bar\vartheta}_{\theta}(t))-\hat{M}^1(t))\widetilde{\hat{x}_\theta}(t)]\\
             &\qquad\quad
             +(\partial_y f_{\theta}(t,\bar\Delta_{\theta}(t))-\hat{L}^2(t))\hat{y}_\theta(t)
             +\widetilde {\mathbb{E}}[((\partial_{\nu} f_{\theta})_2(t,\bar\Delta_{\theta}(t);
             \widetilde{\bar\vartheta}_{\theta}(t))-\hat{M}^2(t))\widetilde{\hat{y}_\theta}(t)]
             \\
             &\qquad\quad
             +(\partial_z f_{\theta}(t,\bar\Delta_{\theta}(t))-
             \hat{L}^3(t))\hat{z}_\theta(t)+(\partial_\zeta f_{\theta}(t,\bar\Delta_{\theta}(t))-
             \hat{L}^4(t))\hat{\zeta}_\theta(t)\\
             &\qquad\quad
             +(\partial_u f_{\theta}(t,\bar\Delta_{\theta}(t))-\partial_u f_{\theta'}(t,\bar\Delta_{\theta'}(t))){v}_t
             +\widetilde {\mathbb{E}}[((\partial_{\nu} f_{\theta})_3(t,\bar\Delta_{\theta}(t);
             \widetilde{\bar\vartheta}_{\theta}(t))-\hat{M}^3(t))\widetilde{v}_t].
            \end{aligned}
\end{equation*}
Then, by using  Theorem \ref{thA.2}, we deduce that
\begin{equation*}
\begin{aligned}
          &{\mathbb{E}}\[ \sup_{0\le t\le T}|\hat\beta(t)|^2+\displaystyle\int_0^T|\hat\eta(t)|^2dt+\displaystyle\int_0^T\displaystyle\int_{E_0}  |\hat\kappa(t,e)|^2\lambda(de)dt \]\\
          \le\ & C(L,T)  {\mathbb{E}}\[|\hat{J}^1+\hat{J}^2|^2+\Big(\displaystyle\int_0^T  |\hat{L}^1(t)\hat\alpha(t)
          +\widetilde {\mathbb{E}}[\hat{M}^1(t)\widetilde {\hat\alpha}(t)]+\hat{R}(t)|dt\Big)^2\].
\end{aligned}
\end{equation*}
Thanks to the assumptions {(H1)}-{(H2)}, H\"older's inequality and \eqref{B.3-2}, we  get that
\begin{equation*}
\begin{aligned}
             \lim_{\varepsilon\rightarrow0}\sup_{\rho(\theta,\theta')\le \varepsilon}
             {\mathbb{E}}\[|\hat{J}^1|^2+\Big(\displaystyle\int_0^T  |\hat{L}^1(t)\hat\alpha(t)
          +\widetilde {\mathbb{E}}[\hat{M}^1(t)\widetilde {\hat\alpha}(t)]|dt\Big)^2\]
          =0.
\end{aligned}
\end{equation*}
Next, we prove that
\begin{equation*}
	\lim_{\varepsilon\rightarrow0}\sup_{\rho(\theta,\theta')\le \varepsilon}
	{\mathbb{E}}\[|\hat{J}^2|^2+\Big(\displaystyle\int_0^T  |\hat{R}(t)|dt\Big)^2\]=0.
\end{equation*}
By the definition of $\hat{J}^2$ and $\hat{R}(t),$  it suffices to show that
\begin{equation}\label{B.3-3}\tag{B.4}
	\lim_{\varepsilon\rightarrow0}\sup_{\rho(\theta,\theta')\le \varepsilon} \mathbb{E}\[
	\Big( \displaystyle\int_0^T |\widetilde {\mathbb{E}}[((\partial_{\nu} f_{\theta})_1(t,\bar\Delta_{\theta}(t);
	\widetilde{\bar\vartheta}_{\theta}(t))-\hat{M}^1(t))\widetilde{\hat{x}_\theta}(t)]|dt\Big)^{2}\]=0,
\end{equation}
since the proof for the other terms are similar.
Note that
$$
W_2(\mathbb{P}_{\bar\vartheta_\theta(t)},\delta_0^{2+k})\leq(\mathbb{E}[|\bar{x}_\theta(t)|^2+|\bar{y}_\theta(t)|^2+|\bar{u}_t|^2])^\frac{1}{2}\leq {C(L,T,\bar{u})}.
$$
Hence, for every $N>{C(L,T,\bar{u})},$ 
 we deduce from (H2)-(H4) that
\begin{equation*}
	\begin{aligned}
		|(\partial_{\nu} f_{\theta})_1(t,\bar{\Delta}_\theta(t);
		\widetilde{\bar\vartheta}_{\theta}(t))-(\partial_{\nu} f_{\theta'})_1(t,\bar{\Delta}_{\theta}(t);
		\widetilde{\bar\vartheta}_{\theta}(t))|
		\le\bar{\omega}_N(\rho(\theta,\theta'))
		+2L
		(\mathbb{I}^N(t)+\widetilde{\mathbb{J}}^N(t)),
	\end{aligned}
\end{equation*}
and
\begin{equation*}
	\begin{aligned}
		&|(\partial_{\nu} f_{\theta'})_1(t,\bar{\Delta}_\theta(t);
		\widetilde{\bar\vartheta}_{\theta}(t))-(\partial_{\nu} f_{\theta'})_1(t,\bar{\Delta}_{\theta'}(t);
		\widetilde{\bar\vartheta}_{\theta'}(t))|
		\le\bar{\omega}(8\varepsilon'+\pi^y_{\theta,\theta'})
		+2L(\mathbb{I}^{\varepsilon'}(t)+\widetilde{\mathbb{J}}^{\varepsilon'}(t)),
	\end{aligned}
\end{equation*}
where $\pi^y_{\theta,\theta'}:=(\mathbb{E}[\sup\limits_{0\le t\le T}(|\bar{x}_\theta(t)-\bar{x}_{\theta'}(t)|^2+|\bar{y}_\theta(t)-\bar{y}_{\theta'}(t)|^2)])^\frac{1}{2},$ and
\begin{equation*}
	\begin{aligned}
		&\mathbb{J}^N(t):=\mathbb{I}_{\{|\bar{x}_\theta(t)|\ge N \}}+\mathbb{I}_{\{|\bar{y}_\theta(t)|\ge N \}}+\mathbb{I}_{\{|\bar{u}(t)|\ge N \}},~\mathbb{J}^{\varepsilon'}(t):=\mathbb{I}_{\{|{\bar{x}_{\theta}}(t)-{\bar{x}_{\theta'}}(t)|\geq\varepsilon' \}}
		+\mathbb{I}_{\{|{\bar{y}_{\theta}}(t)-{\bar{y}_{\theta'}}(t)|\geq\varepsilon' \}},\\
		&\mathbb{I}^N(t):=\mathbb{I}_{\{|\bar{x}_\theta(t)|\ge N \}}+\mathbb{I}_{\{|\bar{y}_\theta(t)|\ge N \}}+\mathbb{I}_{\{|\bar{z}_\theta(t)|\ge N \}}+\mathbb{I}_{\{|\bar{\zeta}_\theta(t)|\ge N \}}+\mathbb{I}_{\{|\bar{u}(t)|\ge N \}},\\
		&\mathbb{I}^{\varepsilon'}(t):=\mathbb{I}_{\{|{\bar{x}_{\theta}}(t)-{\bar{x}_{\theta'}}(t)|\geq\varepsilon' \}}
		+\mathbb{I}_{\{|{\bar{y}_{\theta}}(t)-{\bar{y}_{\theta'}}(t)|\geq\varepsilon' \}}
		+\mathbb{I}_{\{|{\bar{z}_{\theta}}(t)-{\bar{z}_{\theta'}}(t)|\geq\varepsilon' \}}
		+\mathbb{I}_{\{|{\bar{\zeta}_{\theta}}(t)-{\bar{\zeta}_{\theta'}}(t)|\geq\varepsilon' \}}.
	\end{aligned}
\end{equation*}
Thus, by a similar argument as that used for the proof of \eqref{B.3-2}, we have
\begin{equation*}
	\begin{aligned}
		&\mathbb{E}\[
		\Big( \displaystyle\int_0^T |\widetilde{\mathbb{E}}[((\partial_{\nu} f_{\theta})_1(t,\bar\Delta_{\theta}(t);
		\widetilde{\bar\vartheta}_{\theta}(t))-\hat{M}^1(t))\widetilde{
			\hat{x}_\theta}(t)]|dt\Big)^{2}\]\\
		\leq~&\mathbb{E}\[
		\Big( \displaystyle\int_0^T \widetilde{\mathbb{E}}[|(\partial_{\nu} f_{\theta})_1(t,\bar{\Delta}_\theta(t);
		\widetilde{\bar\vartheta}_{\theta}(t))-(\partial_{\nu} f_{\theta'})_1(t,\bar{\Delta}_{\theta'}(t);
		\widetilde{\bar\vartheta}_{\theta'}(t))||\widetilde{\hat{x}_\theta}(t)|] dt\Big)^{2}\]\\
		\leq~&C\mathbb{E}\[
		\Big( \displaystyle\int_0^T \widetilde{\mathbb{E}}[|(\partial_{\nu} f_{\theta})_1(t,\bar{\Delta}_\theta(t);
		\widetilde{\bar\vartheta}_{\theta}(t))-(\partial_{\nu} f_{\theta'})_1(t,\bar{\Delta}_{\theta}(t);
		\widetilde{\bar\vartheta}_{\theta}(t))||\widetilde{\hat{x}_\theta}(t)|] dt\Big)^{2}\]\\
		&+C\mathbb{E}\[
		\Big( \displaystyle\int_0^T \widetilde{\mathbb{E}}[|(\partial_{\nu} f_{\theta'})_1(t,\bar{\Delta}_\theta(t);
		\widetilde{\bar\vartheta}_{\theta}(t))-(\partial_{\nu} f_{\theta'})_1(t,\bar{\Delta}_{\theta'}(t);
		\widetilde{\bar\vartheta}_{\theta'}(t))||\widetilde{\hat{x}_\theta}(t)|] dt\Big)^{2}\]\\
		\le~&C(L,T,u,\bar{u})(\bar{\omega}_N(\rho(\theta,\theta')))^2+C(L)\mathbb{E}\[
		\Big( \displaystyle\int_0^T\widetilde{\mathbb{E}}[|\widetilde{\hat{x}_\theta}(t)|(\mathbb{I}_\theta^N(t)+\widetilde{\mathbb{J}}_\theta^N(t))] dt\Big)^{2}\]\\
		&+C(L,T,u,\bar{u})(\bar{\omega}(8\varepsilon'+\pi^y_{\theta,\theta'}))^2
		+C(L)\mathbb{E}\[
		\Big( \displaystyle\int_0^T\widetilde{\mathbb{E}}[|\widetilde{\hat{x}_\theta}(t)|(\mathbb{I}_\theta^{\varepsilon'}(t)+\widetilde{\mathbb{J}}_\theta^{\varepsilon'}(t))] dt\Big)^{2}\]
	\end{aligned}
\end{equation*}
		\begin{equation*}
			\begin{aligned}
		\le~&C(L,T,u,\bar{u})(\bar{\omega}_N(\rho(\theta,\theta')))^2
		+C(L,T)\mathbb{E}\[\(
		\displaystyle\int_0^T{\mathbb{E}}[|{\hat{x}_\theta}(t)|]\mathbb{I}_\theta^N(t)dt\)^2\]\\
		&
		+C(L,T)\(
		 \displaystyle\int_0^T\mathbb{E}[|{\hat{x}_\theta}(t)|{\mathbb{J}}_\theta^N(t)] dt\)^2+C(L,T,u,\bar{u})(\bar{\omega}(8\varepsilon'+\pi^y_{\theta,\theta'}))^2\\
		&+C(L,T)\mathbb{E}\[\(
		\displaystyle\int_0^T{\mathbb{E}}[|{\hat{x}_\theta}(t)|]\mathbb{I}_\theta^{\varepsilon'}(t)dt\)^2\]
		+C(L,T)\(
		\displaystyle\int_0^T\mathbb{E}[|{\hat{x}_\theta}(t)|{\mathbb{J}}_\theta^{\varepsilon'}(t) ]dt\)^2\\
		\le~&C(L,T,u,\bar{u})(\bar{\omega}_N(\rho(\theta,\theta')))^2
		+C(L,T,p,u,\bar{u})\({\mathbb{E}}\[ \displaystyle\int_0^T({\mathbb{I}}_\theta^N(t)+{\mathbb{J}}_\theta^N(t))dt\]\)^{\frac{p-2}{p}}\\
		&+C(L,T,u,\bar{u})(\bar{\omega}(8\varepsilon'+\pi^y_{\theta,\theta'}))^2
		+C(L,T,p,u,\bar{u})\({\mathbb{E}}\[ \displaystyle\int_0^T({\mathbb{I}}_\theta^{\varepsilon'}(t)+{\mathbb{J}}_\theta^{\varepsilon'}(t))dt\]\)^{\frac{p-2}{p}}\\
		\le~&C(L,T,p,u,\bar{u})\Big\{(\bar{\omega}_N(\rho(\theta,\theta')))^2
		+N^{\frac{2-p}{p}}+(\bar{\omega}(8\varepsilon'+\pi^y_{\theta,\theta'}))^2\\
		&+|\varepsilon'|^{\frac{2-p}{p}} {\mathbb{E}}\[\int_0^T\!\!\{ |\bar{x}_{\theta}(t)\!-\!\bar{x}_{\theta'}(t)|
		+|\bar{y}_{\theta}(t)\!-\!\bar{y}_{\theta'}(t)|
		+|\bar{z}_{\theta}(t)\!-\!\bar{z}_{\theta'}(t)|
		+|\bar{\zeta}_{\theta}(t)\!-\!\bar{\zeta}_{\theta'}(t)|\}dt\]^{\frac{p-2}{p}}\Big\},
	\end{aligned}
\end{equation*}
which together with Lemma \ref{leB.1} implies the stated result.
The proof is complete now.
\end{proof}
\begin{lemma}\label{leB.4}
Assume that {\rm(H1)-(H4)} hold. Then, $\theta\longrightarrow \hat{m}_\theta$\ is continuous
and bounded.
\end{lemma}
\begin{proof}
 From  {(H2)}, the inequalities \eqref{varsdelq}, \eqref{varbsdelq}, Lemma \ref{le3.1} and  the definition of $\hat{m}_\theta$, we have
\begin{equation*}
\begin{aligned}
    |\hat{m}_\theta|
    &\le C(L)\Big\{1+{\mathbb{E}}\[\displaystyle\int_0^T \Big(1+
    |\bar{x}_\theta(t)|^2+|\bar{y}_\theta(t)|^2+|\bar{u}_t|^2
    +|\hat{x}_\theta(t)|^2+|\hat{y}_\theta(t)|^2+|u_t-\bar{u}_t|^2\\
    &\qquad\qquad\qquad+|\hat{z}_\theta(t)|^2
    +|\hat{\zeta}_\theta(t)|^2\Big)
    dt+|\bar{x}_\theta(T)|^2+|\hat{x}_\theta(T)|^2+|\bar{y}_\theta(0)|^2+|\hat{y}_\theta(0)|^2\]\Big\}\\
           &\le C(L,T,x_0,u,\bar{u}),\mbox{ for all }\theta\in\Theta.
\end{aligned}
\end{equation*}
We remark that
\begin{equation*}
\begin{aligned}
&|\widetilde{\mathbb{E}}[(\partial_{\nu} g_\theta)_1(t,\bar{\Delta}_\theta(t);\widetilde{\bar{\vartheta}_\theta}(t))
\widetilde{\hat{x}_\theta}(t)]-\widetilde{\mathbb{E}}[(\partial_{\nu} g_{\theta'})_1(t,\bar{\Delta}_{\theta'}(t);\widetilde{\bar{\vartheta}_{\theta'}}(t))
\widetilde{\hat{x}_{\theta'}}(t)]|\\
\le~&|\widetilde{\mathbb{E}}[\{(\partial_{\nu} g_\theta)_1(t,\bar{\Delta}_\theta(t);\widetilde{\bar{\vartheta}_\theta}(t))-(\partial_{\nu} g_{\theta'})_1(t,\bar{\Delta}_{\theta'}(t);\widetilde{\bar{\vartheta}_{\theta'}}(t))\}
\widetilde{\hat{x}_\theta}(t)]|\\
&+|\widetilde{\mathbb{E}}[(\partial_{\nu} g_{\theta'})_1(t,\bar{\Delta}_{\theta'}(t);\widetilde{\bar{\vartheta}_{\theta'}}(t))
\{\widetilde{\hat{x}_\theta}(t)-\widetilde{\hat{x}_{\theta'}}(t)\}]|.
\end{aligned}
\end{equation*}
First, it follows from {(H2)}, H\"older's inequality and Lemma \ref{leB.3} that
\begin{equation*}
\begin{split}
   &\lim_{\varepsilon\rightarrow0}\sup_{\rho(\theta,\theta')\le \varepsilon}{\mathbb{E}}\[\displaystyle\int_0^T
|\widetilde{\mathbb{E}}[(\partial_{\nu} g_{\theta'})_1(t,\bar{\Delta}_{\theta'}(t);\widetilde{\bar{\vartheta}_{\theta'}}(t))
\{\widetilde{\hat{x}_\theta}(t)-\widetilde{\hat{x}_{\theta'}}(t)\}]|dt\]=0.
\end{split}
 \end{equation*}
 On the other hand,  by a similar argument as  that used for the proof of \eqref{B.3-3}, we obtain that
\begin{equation*}
	\begin{aligned}
		&\mathbb{E}\[
		 \displaystyle\int_0^T |\widetilde{\mathbb{E}}[\{(\partial_{\nu} g_\theta)_1(t,\bar{\Delta}_\theta(t);\widetilde{\bar{\vartheta}_\theta}(t))-(\partial_{\nu} g_{\theta'})_1(t,\bar{\Delta}_{\theta'}(t);\widetilde{\bar{\vartheta}_{\theta'}}(t))\}
		 \widetilde{\hat{x}_\theta}(t)]|dt\]\\
		\leq~&\mathbb{E}\[
		 \displaystyle\int_0^T \widetilde{\mathbb{E}}[|(\partial_{\nu} g_{\theta})_1(t,\bar{\Delta}_\theta(t);
		\widetilde{\bar\vartheta}_{\theta}(t))-(\partial_{\nu} g_{\theta'})_1(t,\bar{\Delta}_{\theta}(t);
		\widetilde{\bar\vartheta}_{\theta}(t))||\widetilde{\hat{x}_\theta}(t)|]dt\]\\
		&+\mathbb{E}\[
		 \displaystyle\int_0^T \widetilde{\mathbb{E}}[|(\partial_{\nu} g_{\theta'})_1(t,\bar{\Delta}_\theta(t);
		\widetilde{\bar\vartheta}_{\theta}(t))-(\partial_{\nu} g_{\theta'})_1(t,\bar{\Delta}_{\theta'}(t);
		\widetilde{\bar\vartheta}_{\theta'}(t))||\widetilde{\hat{x}_\theta}(t)|] dt\]\\
		\le~&C(L,T,u,\bar{u})\bar{\omega}_N(\rho(\theta,\theta'))+C(L)\mathbb{E}\[\int_0^T\{\mathbb{E}[|{\hat{x}_\theta}(t)|]\hat{\Lambda}_\theta(t)\mathbb{I}_\theta^N(t)+\mathbb{E}[|{\hat{x}_\theta}(t)|\mathbb{J}_\theta^N(t)]
		\hat{\Lambda}_\theta(t)\}dt\]\\
		&+C(L,T,u,\bar{u})\bar{\omega}(8\varepsilon'\!+\!\pi^y_{\theta,\theta'})
		\!+\!C(L)\mathbb{E}\[\int_0^T\!\!\!\{\mathbb{E}[|{\hat{x}_\theta}(t)|]\mathbb{I}_\theta^{\varepsilon'}(t)\!+\!\mathbb{E}[|{\hat{x}_\theta}(t)|\mathbb{J}_\theta^{\varepsilon'}(t)]\}\{\hat{\Lambda}_\theta(t)\!+\!\hat{\Lambda}_{\theta'}(t)\}dt\]
\end{aligned}
\end{equation*}
\begin{equation*}
	\begin{aligned}
		\le~&C(L,T,p,u,\bar{u})\Big\{\bar{\omega}_N(\rho(\theta,\theta'))
		+N^{\frac{2-p}{2p}}+\bar{\omega}(8\varepsilon'+\pi^y_{\theta,\theta'})\\
		&+|\varepsilon'|^{\frac{2-p}{2p}} {\mathbb{E}}\[\int_0^T\!\!\{ |\bar{x}_{\theta}(t)\!-\!\bar{x}_{\theta'}(t)|
		+|\bar{y}_{\theta}(t)\!-\!\bar{y}_{\theta'}(t)|
		+|\bar{z}_{\theta}(t)\!-\!\bar{z}_{\theta'}(t)|
		+|\bar{\zeta}_{\theta}(t)\!-\!\bar{\zeta}_{\theta'}(t)|\}dt\]^{\frac{p-2}{2p}}\Big\},
	\end{aligned}
\end{equation*}
where $\mathbb{I}_\theta^N(t)$, $\mathbb{J}_\theta^N(t)$, $\mathbb{I}_\theta^{\varepsilon'}(t)$ and $\mathbb{J}_\theta^{\varepsilon'}(t)$ are defined in Lemma \ref{leB.3} and
$$
\hat{\Lambda}_\theta(t):=1+|\bar{x}_\theta(t)|+|\bar{y}_\theta(t)|+|\bar{u}_t|
+(\mathbb{E}[|\bar{x}_\theta(t)|^2+|\bar{y}_\theta(t)|^2+|\bar{u}_t|^2])^{\frac{1}{2}}.
$$
Thanks to Lemma \ref{leB.1}, we obtain that
\begin{equation*}
          \lim_{\varepsilon\rightarrow0}\sup_{\rho(\theta,\theta')\le \varepsilon}
\mathbb{E}\[
\displaystyle\int_0^T |\widetilde{\mathbb{E}}[\{(\partial_{\nu} g_\theta)_1(t,\bar{\Delta}_\theta(t);\widetilde{\bar{\vartheta}_\theta}(t))-(\partial_{\nu} g_{\theta'})_1(t,\bar{\Delta}_{\theta'}(t);\widetilde{\bar{\vartheta}_{\theta'}}(t))\}
\widetilde{\hat{x}_\theta}(t)]|dt\]=0.
\end{equation*}
Summarizing the above computations, we see that
\begin{equation*}
          \lim_{\varepsilon\rightarrow0}\sup_{\rho(\theta,\theta')\le \varepsilon}
{\mathbb{E}}\[ \displaystyle\int_0^T |\widetilde{\mathbb{E}}[(\partial_{\nu} g_\theta)_1(t,\bar{\Delta}_\theta(t);\widetilde{\bar{\vartheta}_\theta}(t))
\widetilde{\hat{x}_\theta}(t)]-\widetilde{\mathbb{E}}[(\partial_{\nu} g_{\theta'})_1(t,\bar{\Delta}_{\theta'}(t);\widetilde{\bar{\vartheta}_{\theta'}}(t))
\widetilde{\hat{x}_{\theta'}}(t)]| dt \]=0.
\end{equation*}
Using the same method, we also deduce that
\begin{equation*}
\begin{split}
    \lim_{\varepsilon\rightarrow0}\sup_{\rho(\theta,\theta')\le \varepsilon}|\hat{m}_\theta-\hat{m}_{\theta'}|=0.
\end{split}
 \end{equation*}
The proof is complete now.
\end{proof}

\begin{lemma}\label{leB.5}
Assume that {\rm(H1)-(H4)} hold. Then,
 \begin{equation*}
\begin{aligned}
\lim_{\varepsilon\rightarrow0}\sup_{\rho(\theta,\theta')\le \varepsilon}\mathbb{E}\[ \displaystyle\int_0^T|\Pi_\theta(t)-\Pi_{\theta'}(t)| dt \]=0,
\end{aligned}
\end{equation*}
where
\begin{equation*}
\begin{aligned}
\Pi_\theta(t)&:=\Psi_\theta(t)\partial_u b_\theta(t,\bar{\delta}_\theta(t))+Q_\theta(t)\partial_u  \sigma_\theta(t,\bar{\delta}_\theta(t))+\displaystyle\int_{E_0}R_\theta(t,e)\partial_u \gamma_\theta(t,\bar{\delta}_\theta(t),e)\lambda(de)\\
&\quad-K_\theta(t)\partial_u f_\theta(t,\bar{\Delta}_\theta(t))+\partial_u g_\theta(t,\bar{\Delta}_\theta(t))
+\widetilde{\mathbb{E}}[\widetilde{\Psi_\theta}(t)(\partial_{\mu} b_\theta)_2(t,\widetilde{\bar{\delta}_\theta}(t);
            \bar{\pi}_\theta(t))]\\
&\quad+\widetilde{\mathbb{E}}[\widetilde{Q_\theta}(t)(\partial_{\mu} \sigma_\theta)_2(t,\widetilde{\bar{\delta}_\theta}(t);
            \bar{\pi}_\theta(t))]+\displaystyle\int_{E_0}\widetilde{\mathbb{E}}[\widetilde{R}_\theta(t,e)
            (\partial_{\mu} \gamma_\theta)_2(t,\widetilde{\bar{\delta}_\theta}(t),e;
            \bar{\pi}_\theta(t))]\lambda(de)\\
&\quad-\widetilde{\mathbb{E}}[\widetilde{K_\theta}(t)(\partial_{\nu} f_\theta)_3(t,\widetilde{\bar\Delta_\theta}(t);\bar\vartheta_{\theta}(t))]+\widetilde{\mathbb{E}}[(\partial_{\nu} g_\theta)_3(t,\widetilde{\bar\Delta_\theta}(t);\bar\vartheta_{\theta}(t))].
\end{aligned}
\end{equation*}
\end{lemma}
\begin{proof}
First, by a similar argument as  that used for the proof of Lemma \ref{leB.3}, we  get that
\begin{equation*}
\begin{aligned}
\lim_{\varepsilon\rightarrow0}\sup_{\rho(\theta,\theta')\le \varepsilon}\mathbb{E}\[& \sup_{0\le t\le T}(|K_\theta(t)-K_{\theta'}(t)|^2+|\Psi_\theta(t)-\Psi_{\theta'}(t)|^2)+\displaystyle\int_0^T|Q_\theta(t)
-Q_{\theta'}(t)|^2 dt \\
&+\displaystyle\int_0^T\displaystyle\int_{E_0}|R_\theta(t,e)-R_{\theta'}(t,e)|^2 \lambda(de) dt\]=0.
\end{aligned}
\end{equation*}
Then, by the definition of $\Pi_\theta(t)$ and  a similar argument as  that used for the proof of Lemma \ref{leB.4}, we obtain  the stated result.
\end{proof}

\begin{lemma}\label{leB.6}
Assume that {\rm(H1)-(H5)} hold. Then, the mapping $(\theta,t,\omega)\longrightarrow \Pi_\theta(t,\omega)$ 
admits a jointly progressively measurable version.
\end{lemma}
Similar results are available in Hu and Wang \cite{HW2020}. For the sake of the reader, we present the following proof. 
\begin{proof}
Recall $\mathcal{Q}\subset\mathcal{P}(\Theta)$ is weakly compact, and so $\mathcal{Q}$ is relatively compact. Moreover, $\Theta$ is a Polish space.  Thus, using the Prokhorov theorem yields that $\mathcal{Q}$ is tight. This implies that  for any $N>1,$ we can choose a compact subset $K^N\subset \Theta$ satisfying  $\overline{\mathbb{Q}}(\{\theta\notin K^N\})\le \frac{1}{N}$. Thus, we can find a finite sequence of open neighborhoods $\{B(\theta_l,\frac{1}{2N})\}_{l=1}^{L_N}$ in $\Theta$ such that $K^N\subseteq \bigcup_{l=1}^{L_N}B(\theta_l,\frac{1}{2N}).$ On the other hand,
since $\Theta$ is locally compact, by using the partitions of unity theorem (see \cite{W2006}),
we get that there is a sequence of continuous functions $\eta_l:\Theta\longrightarrow [0,1]$ such that
$\eta_l(\theta)=0,\ \theta\notin B(\theta_l,\frac{1}{2N}),\ l=1,\dots,L_N$ and $\sum_{l=1}^{L_N}\eta_l(\theta)=1,\ \theta\in K^N.$ Now, we choose some $\theta_l^*$ such that $\eta_l(\theta_l^*)>0$ and set $\Pi^N_\theta(t):=\sum_{l=1}^{L_N}\Pi_{\theta_l^*}(t)\eta_l(\theta)\mathbb{I}_{\{\theta\in K^N\}}$.
From {(H1)-(H2)} we have
\begin{equation*}
\begin{aligned}
|\Pi_\theta(t)|&\le L\(|\Psi_\theta(t)|+|Q_\theta(t)|+\displaystyle\int_{E_0}(1\wedge|e|)|R_\theta(t,e)|\lambda(de)+|K_\theta(t)|
+1+|\bar{x}_\theta(t)|+|\bar{y}_\theta(t)|+|\bar{u}(t)|\\
&\qquad+(\mathbb{E}[|\bar{x}_\theta(t)|^2+|\bar{y}_\theta(t)|^2+|\bar{u}(t)|^2])^{\frac{1}{2}}
+\mathbb{E}\Big[|\Psi_\theta(t)|+|Q_\theta(t)|+\displaystyle\int_{E_0}(1\wedge|e|)|R_\theta(t,e)|\lambda(de)\\
&\qquad+|K_\theta(t)|+|\bar{x}_\theta(t)|+|\bar{y}_\theta(t)|+|\bar{u}(t)|+
(\mathbb{E}[|\bar{x}_\theta(t)|^2+|\bar{y}_\theta(t)|^2+|\bar{u}(t)|^2])^{\frac{1}{2}}\Big]\),
\end{aligned}
\end{equation*}
which together with  \eqref{LP} and \eqref{adjfbsdelq} implies that
\begin{equation*}
\begin{aligned}
\sup_{\theta\in\Theta}\mathbb{E}\[  \displaystyle\int_0^T |\Pi_\theta(t)|   dt  \]
\le C(L,T,x_0,\bar{u}).
\end{aligned}
\end{equation*}
We remark that $\eta_l(\theta)=0$ whenever $\rho(\theta,\theta_l)\ge \frac{1}{2N}.$  Thus, $\rho(\theta,\theta_l^*)\le \rho(\theta,\theta_l)+\rho(\theta_l,\theta_l^*)<\frac{1}{N}$ whenever $\eta_l(\theta)\ne0.$ It follows that
\begin{equation*}
\begin{aligned}
\mathbb{E}\[  \displaystyle\int_0^T |\Pi_\theta^N(t)-\Pi_\theta(t)|   dt  \]
\le\ &\sum_{l=1}^{L_N}\mathbb{E}\[  \displaystyle\int_0^T  |\Pi_{\theta_l^*}(t)-\Pi_\theta(t)|dt \]\eta_l(\theta)\mathbb{I}_{\{\theta\in K^N\}}+\mathbb{E}\[  \displaystyle\int_0^T |\Pi_\theta(t)|   dt \]\mathbb{I}_{\{ \theta\notin K^N \}}\\
\le\ & \sup_{\rho(\theta,\theta')\le\frac{1}{N} }\mathbb{E}\[  \displaystyle\int_0^T  |\Pi_{\theta}(t)-\Pi_{\theta'}(t)|dt \]+C(L,T,x_0,\bar{u})\mathbb{I}_{\{ \theta\notin K^N \}}.
\end{aligned}
\end{equation*}
Then, we get that
\begin{equation*}
\begin{aligned}
\displaystyle\int_\Theta  \mathbb{E}\[  \displaystyle\int_0^T |\Pi_\theta^N(t)-\Pi_\theta(t)|   dt  \]     \overline{\mathbb{Q}}(d\theta)\le\sup_{\rho(\theta,\theta')\le\frac{1}{N} }\mathbb{E}\[  \displaystyle\int_0^T  |\Pi_{\theta'}(t)-\Pi_\theta(t)|dt \]+\frac{C(L,T,x_0,\bar{u})}{N}.
\end{aligned}
\end{equation*}
Thanks to  Lemma \ref{leB.5}, we obtain
\begin{equation*}
\begin{aligned}
\lim_{N\to\infty}\displaystyle\int_\Theta  \mathbb{E}\[  \displaystyle\int_0^T |\Pi_\theta^N(t)-\Pi_\theta(t)|   dt  \]     \overline{\mathbb{Q}}(d\theta)=0.
\end{aligned}
\end{equation*}
Since the mappings $(\theta,t,\omega)\mapsto\Pi^{N}_{\theta}(t,\omega)$
are jointly
progressively measurable, by passing to a suitable subsequence, we conclude that
$\Pi_{\theta}(t)$
admits a jointly progressively measurable version with respect to
$\overline{\mathbb{Q}}(d\theta)dtd\mathbb{P}$.
The proof is complete now.
\end{proof}
\end{appendix}


\end{document}